\documentclass[pdflatex]{sn-jnl}
\usepackage[numbers,sort&compress]{natbib}

\makeatletter\def\bibfont{\reset@font\fontfamily{\rmdefault}\normalsize\selectfont}\makeatother

\usepackage{amsmath,amssymb,amsfonts}
\usepackage{amsthm}
\usepackage{algorithm}
\usepackage[noend]{algpseudocode}
\usepackage{enumitem}
\usepackage{booktabs}
\usepackage{tikz}
\usepackage{float}
\hypersetup{colorlinks=true,urlcolor=blue,linkcolor=blue,citecolor=blue}

\newcommand{\burl}[1]{\url{#1}}

\theoremstyle{thmstyleone}
\newtheorem{theorem}{Theorem}[section]
\newtheorem{lemma}[theorem]{Lemma}
\newtheorem{proposition}[theorem]{Proposition}

\theoremstyle{thmstylethree}
\newtheorem{definition}[theorem]{Definition}
\newtheorem{assumption}[theorem]{Assumption}
\newtheorem{example}[theorem]{Example}
\theoremstyle{thmstyletwo}
\newtheorem{remark}[theorem]{Remark}
\newif\ifenddone
\newcommand{\exenddiamond}{\nobreak\hfill\nobreak$\diamond$\global\enddonetrue}
\AtBeginEnvironment{remark}{\global\enddonefalse}
\AtBeginEnvironment{example}{\global\enddonefalse}
\AtEndEnvironment{remark}{\ifenddone\else\hfill$\diamond$\fi}
\AtEndEnvironment{example}{\ifenddone\else\hfill$\diamond$\fi}

\newcommand{\Z}{\mathbb{Z}}

\newcommand{\R}{\mathbb{R}}
\newcommand{\lexl}{\prec}
\newcommand{\lexle}{\preceq}
\newcommand{\fr}[1]{\{#1\}}
\newcommand{\fl}[1]{\lfloor #1\rfloor}
\newcommand{\G}{\mathcal{G}}
\newcommand{\D}{\mathrm{D}}

\makeatletter
\renewcommand*{\top}{%
  {\mathpalette\@transpose{}}%
}
\newcommand*{\@transpose}[2]{%
  \raisebox{\depth}{$\m@th#1\scriptscriptstyle\mathsf{T}$}%
}
\makeatother

\makeatletter
\usepackage{etoolbox}
\usepackage{placeins}
\patchcmd{\@maketitle}{Corresponding author(s). E-mail(s): }{E-mail: }{}{\PackageWarning{jogo}{title patch failed}}
\def\email#1{\global\advance\emailcnt by 1\relax\g@addto@macro\corrauthemail{\textcolor{blue}{#1}; ORCID: \href{https://orcid.org/0000-0002-8190-1091}{\textcolor{blue}{0000-0002-8190-1091}}}}
\let\orig@printabstract\printabstract
\renewcommand{\printabstract}{{\addressfont\itshape In fond memory of Pietro\par}\vskip18pt\orig@printabstract}
\makeatother

\begin{document}
\nocite{BFZ,BFZ12,Belotti4OR,BBM,Couenne,BCMS,BLSWZ,BlandOM,Bland,Charnes,CCZ,CDFG,CIN,Dantzig,DOW,Dixon82,EiflerGleixner,Fukuda,FukudaTerlaky,MIPLIB2017,GSW,GomoryMixed,Gomory63,HarrisDevex,HeLee,HiGHS,IllesNagy,Jensen,LasVergnas,LeeBook,LeeWiegele,Lemke,Lenstra,LovaszScarf,Mandel,MarkowitzManne,Meyer,SNDlib,Schrijver,Terlaky,FLINT,Todd84,Todd,Wolfe,ZFB}

\title[Pivot-rule-agnostic finite Gomory methods]{Pivot-rule-agnostic finite Gomory methods for pure- and mixed-integer linear optimization}

\author*{\fnm{Jon} \sur{Lee}}\email{jonxlee@umich.edu}

\affil{\orgname{University of Michigan}, \orgaddress{\city{Ann Arbor}, \state{MI}, \country{USA}}}

\abstract{Gomory's finite cutting-plane methods order the solutions of a mixed- or pure-integer linear
program lexicographically, and solve a sequence of linear programs with the lexicographic rule for
choosing the leaving variable, which orders the basic solutions totally (thus preventing cycling), by the same order.
Bland-type pivoting rules also prevent cycling, but they order the basic solutions only
partially, and it is natural to seek a finite Gomory method that uses them. In Gomory's
method, the lexicographic order amounts to perturbing the linear programs with a fixed sequence
of vectors, one for each variable. We make the sequence \emph{adaptive}, which decouples the
lexicographic ordering of the integer solutions from the prevention of cycling. A new vector is
added only when the current ones are all integral at the optimal solution, and the later
vectors are removed when the optimal value of an earlier objective changes. Each perturbed linear program
may then be solved by any LP algorithm that finds an optimal basis, for example, the primal
simplex algorithm with Bland's rule. We prove finiteness for pure- and mixed-integer programs,
in the mixed-integer case without assuming integral data, and give a family of examples in
fixed dimension on which every fixed order of the coordinates needs exponentially many cuts,
while the adaptive perturbation needs at most two. Our experiments, in exact arithmetic and
with provably finite pivoting rules (not meant to compete with state-of-the-art mixed-integer solvers), measure what adaptive perturbations gain.}

\keywords{pure-integer linear programming, mixed-integer linear programming, cutting-plane methods,
Gomory cuts, column generation, lexicographic perturbation, degeneracy, simplex algorithms,
Bland's rule}

\pacs[MSC Classification]{90C10, 90C11, 90C05, 90C57, 90C49}

\maketitle

\section{Introduction}

We consider the mixed-integer linear program of the ``dual form''
\begin{equation}\label{eq:DI}
  z:=\max\{\,y^{\top}b:\ y^{\top}A\le c^{\top},\ y_i\in\Z\ \text{for } i\in\mathcal{I}\,\},\tag{$\mathrm{D}_{\mathcal{I}}$}
\end{equation}
where $A\in\R^{m\times n}$, $b\in\R^m$, and $c\in\R^n$ (see the paragraph on data below), and
$\emptyset\neq\mathcal{I}\subseteq\{1,\dots,m\}$. For $\mathcal{I}=\{1,\dots,m\}$, this
is the form of the pure-integer linear program considered by He and Lee in \cite{HeLee}. They derive
Gomory fractional cuts for it as new columns of the standard-form linear program
\begin{equation}\label{eq:P}
  \min\{\,c^{\top}x:\ Ax=b,\ x\ge\mathbf{0}\,\},\tag{P}
\end{equation}
which is the linear-programming dual of the relaxation $\D$ of \ref{eq:DI}\,. In this way,
re-optimization after a cut is ordinary column generation with the primal simplex algorithm,
rather than the dual simplex algorithm (see \cite{Lemke}), which is what is used when cuts are added as rows. For finiteness, they perturb the right-hand side of \ref{eq:P}, in effect
to $b+\varepsilon \mathbf{e}_1+\dots+\varepsilon^m\mathbf{e}_m\,$, where $\varepsilon$ is a
positive infinitesimal. Formally, one computes in the ordered ring $\R[\varepsilon]$ of
polynomials in $\varepsilon$, in which a nonzero polynomial is positive when its
lowest-degree nonzero coefficient is positive. In \cite{HeLee}, the lexicographic primal
simplex algorithm is used. We call $(b,\mathbf{e}_1\,,\dots,\mathbf{e}_m)$ the \emph{standard
fixed (Gomory) stack}. This perturbation is the classical
$\varepsilon$-perturbation (or lexicographic) method for resolving degeneracy (see
\cite{Charnes,DOW} and \cite[Ch.~10]{Dantzig}), and it makes the dual solution the
lexicographic maximum of $(y^{\top}b,y_1\,,\dots,y_m)$. A textbook account of this algorithm,
together with the linear-optimization background that we use, can be found in \cite{LeeBook}.
In \cite{LeeWiegele}, Lee and Wiegele carry the same column-generation approach over to Gomory
mixed-integer (GMI) cuts. We call He and Lee's column version of Gomory fractional cuts simply
\emph{Gomory fractional cuts}, and Lee and Wiegele's column version of GMI cuts simply
\emph{GMI cuts}.

We follow this ``primal approach'', in which the integer program is written in
dual form, so that the linear program dual to its relaxation is in standard
form, and cuts become columns. Gomory already noted this option, because new columns
rather than new rows are then added, which was easier in the simplex codes of the time (see
\cite[p.~285]{Gomory63}, and see also \cite[p.~92]{MarkowitzManne}). However, his finiteness
proofs work with cuts as rows. He and Lee \cite{HeLee}, for the pure case, and Lee and
Wiegele \cite{LeeWiegele}, for the mixed case, adapt Gomory's finiteness proofs to methods
that add cuts as columns.
Mathematically, the choice is a matter of taste,
and similar results to ours hold with cuts as rows, with the
roles of rows and columns, and of right-hand sides and objectives, exchanged.

Our motivation is a long-open question of the author of this article: can a finite Gomory cutting-plane method use
Bland's least-index pivot rule (see \cite{Bland}) 
in place of the lexicographic rule? In Gomory's finiteness proofs (see
\cite{Gomory63} for the pure case and \cite{GomoryMixed} for the mixed case, and also
\cite{CCZ,Schrijver} for textbook treatments), the lexicographic order does two separate jobs: (i) it prevents cycling within each linear program, and (ii) it selects a particular
optimal point, the lexicographic maximum, whose monotone behavior across cuts drives the
argument. The two jobs are perfectly matched. For the second job, Gomory orders the solutions of the integer
program totally, by a lexicographic order;
and for the first job, the lexicographic rule for breaking ties in the
choice of the leaving variable for the simplex method orders the solutions of the perturbed linear programs totally, by
the same order, so that the order on bases that guides the pivoting is the order on solutions
that the cuts decrease. Bland-type rules do the first job but not the second. Their finiteness
rests on a combinatorial argument, which shows only that no basis recurs, so it puts only a
partial order on the bases visited. Our method decouples the two jobs. We leave the first
job to an arbitrary finite pivoting rule, and we do the second by an adaptive perturbation,
which selects a lexicographically optimal point without fixing the lexicographic order in
advance.

The second job cannot simply be dropped. To see this, we can run the method with no
perturbation at all, so that the right-hand side of \ref{eq:P} is $b$. A Gomory fractional
cut taken from a fractional value $\bar y^{\top}b$ forces that value down to at most its
floor, and $\bar y^{\top}b$ is bounded below on the bounded region $\D$. So, in any infinite
run, the optimal value of \ref{eq:P} eventually stays at a fixed integer. A primal simplex
pivot changes the objective value by the product of the entering reduced cost and the step
length, and the entering reduced cost is negative. Hence, from that point on, every pivot is
primal degenerate, and the cost vector $b$ no longer guides the run. In this situation, we
say that the objective has \emph{frozen}. Nothing in a finite pivoting rule then prevents the
run from cutting forever while the objective value stays fixed.

Our method supplies a new objective for $\D$ only when the current one freezes. It keeps a ``stack''
of objectives, in order of priority. It pushes a new objective onto the stack at a
freeze, and when the optimal value of an objective changes, it pops the objectives that come
after it: they were chosen to select among the optimal solutions of the objectives before them,
and that set of optimal solutions has changed.

Concretely, the stack is a list $(g_0\,,g_1\,,\dots,g_d)$ of integral vectors with $g_0=b$. Its
$p$-th entry stands for the objective $y^{\top}g_p$ on $\D$, and the list orders these
objectives lexicographically: first maximize $y^{\top}b$, then $y^{\top}g_1$\,, and so on. In
\ref{eq:P}, the stack determines the current perturbation: the right-hand side $b$ is
replaced by $b+\varepsilon g_1+\varepsilon^2g_2+\dots+\varepsilon^dg_d\,$, so the $p$-th entry receives the weight $\varepsilon^p$, and the most recently pushed entry
is the least significant. A push appends a new vector $g_{d+1}$\,, with weight
$\varepsilon^{d+1}$; it must be integral and not a linear combination of the vectors already
on the stack, and otherwise it may be chosen freely. A pop deletes entries from the end of the list, together with
their terms. After a push, we find an optimal basis of the perturbed problem again. We call a
push \emph{free} if the current basis remains optimal after it, so that no pivot is needed.
Free pushes are always available when a basic variable is degenerate with respect to the
current perturbation: for the current basis $\beta$, we take $g$ to be the column
$A_{\beta_k}$ of such a variable. Because $A_\beta^{-1}A_{\beta_k}=\mathbf{e}_k\,$, this push only
adds the positive term $\varepsilon^{d+1}$ to that degenerate basic variable, so the current
basis stays optimal. This adaptive perturbation of degenerate rows is reminiscent of the ad
hoc treatment of degeneracy in \cite{Wolfe}, and free pushes are all that the finiteness proof needs.
With free pushes only, the method stays purely primal, as with the standard fixed stack. The
freedom in the choice of push also matters in practice: pushing the coordinate whose range is
smallest over the points that lexicographically maximize the current stack objectives reduces the number of cuts substantially in our experiments.

The linear-programming layer is a black box throughout. The method requires only an LP
algorithm that finds an optimal basis of each perturbed problem that arises.
These problems have a real constraint matrix and real costs, and
a right-hand side whose entries lie in a lexicographically ordered vector space over $\R$.
The primal simplex algorithm with any finite pivoting rule qualifies (Bland's rule being the
natural example), and so do the dual simplex algorithm, criss-cross methods, and
interior-point methods followed by crossover to a basis. With any of them, the method needs
no lexicographic pivoting rule against cycling: the selection of a lexicographically optimal
point is done entirely by the perturbation, and the only lexicographic comparisons left are
those that such a right-hand side forces on a ratio test.

Fixing the lexicographic order in advance can be costly. Balas, Fischetti, and Zanette
\cite{BFZ} found this in experiments, and they built the lexicographic order at run time,
to mimic a sound branching strategy; their dynamic variant did better than the static one on
most of their instances. We call a list $(b,s_1\mathbf{e}_{\pi(1)}\,,\dots,s_m\mathbf{e}_{\pi(m)})$, for a
permutation $\pi$ and signs $s_i\in\{\pm1\}$, a \emph{standard fixed stack}; the standard fixed (Gomory) stack is
one of them. There is a family of
examples with
three variables and a parameter $k$, on which a standard fixed stack
adds at least $k$ cuts (a number that is exponential in the encoding length) for every order
of its secondary objectives $y_1\,,y_2\,,y_3\,$, each maximized or minimized. Every such choice
selects a fractional vertex of the set of optimal solutions of the first linear program, and the
method must then cut that set down in a direction that has nothing to do with the objective. With suitable pushes, the adaptive
stack needs at most two cuts on these examples, or none at all, whichever LP algorithm it
uses. With Bland's rule, it makes five pivots in all (or four when a \emph{standard push}, that is, a push
of some $\pm\mathbf{e}_i\,$, is followed by a dual simplex pivot), while the standard fixed stack, with the order
$(y_1\,,y_2\,,y_3)$, makes $2k$ cuts and $4k+1$ pivots.

The method extends to mixed-integer programs, in which only some of the variables $y_i$ are required to be integers. Two things change:
(i) cuts are GMI columns, strengthened where slacks are integers, and (ii) only integral
objectives supported on the integer variables may be pushed. So the columns of degenerate
basic variables are no longer always available as free pushes, and a push may require a new
optimal basis. The data $A$ and $c$ need not be integral, or even rational, which matters because the mixed-integer cut
columns, as derived, do not preserve integrality; this also removes the integrality
assumption of \cite{LeeWiegele}. On the family above, the adaptive
stack still needs at most three cuts with the
strengthened cuts, and none, whatever the cuts, when its second push is a standard one, while every standard fixed stack needs at least $k/3$ GMI
cuts, and a number that grows at least logarithmically in $k$ with the strengthened cuts.

Our computational experiments are inspired by the work of Zanette, Fischetti, and Balas
\cite{ZFB} on making Gomory's method work numerically (see also \cite{BFZ12},
on a hard instance of Knuth made easy by lexicography), by the work of Gleixner, Steffy, and
Wolter \cite{GSW} on the exact solution of linear programs, and by the work of Eifler and
Gleixner \cite{EiflerGleixner} on the exact solution of mixed-integer programs. Our goal is
not to compete with state-of-the-art mixed-integer solvers, in floating-point or in exact
arithmetic. Rather, it is to see how much the adaptive perturbation gains over the standard
fixed one, within the guard rails of exact arithmetic and of provably finite LP pivoting
methods. We compare the two on instances from MIPLIB and of a network-design
model of Belotti, Brunetta, and Malucelli \cite{BBM}. With every entering rule that we
tried, the adaptive stack needed fewer cuts than the standard fixed stack on most instances,
and with Bland's rule, to which Gomory's finiteness argument does not apply, it solved
every MIPLIB instance that either stack solves with our default rules.

\medskip
\noindent\textbf{Data.} Linear programming is naturally stated over the reals, and pivoting
algorithms, such as the primal and dual simplex algorithms and criss-cross methods, work over
any ordered field, and, more generally, in oriented-matroid programming, where only signs
matter (see \S\ref{sec:om}). In the
pure-integer case (\S\S\ref{sec:setting}--\ref{sec:example}), $A$, $b$, and $c$ are
integral (Assumption~\ref{ass}), as the Gomory fractional cut of Lemma~\ref{lem:cut} requires;
rational data can be brought to this form by scaling, and with GMI cuts, \S\ref{sec:mixed}
also covers pure-integer programs with real $A$ and $c$. In the mixed-integer case
(\S\ref{sec:mixed}), $A$ and $c$ may be real (Assumption~\ref{ass:mixed}). The vector $b$
is different: in both cases it must be integral, or $\mathcal{I}$-integral, because the objective is the
first entry of the perturbation, and the cuts taken from it rely, as does the integer variable $y_0$
of \cite{HeLee} (Remark~\ref{rem:objective}), on the objective value being an integer at
feasible points. Rational $b$ can be scaled to be integral; we do not know whether a finite
method of this kind exists for irrational $b$. Section~\ref{sec:lp}, on the LP layer, is
stated for real data.

\medskip
\noindent\textbf{Notation.} We write $\mathbf{0}$ for a zero vector and $\mathbf{e}_i$ for the
$i$th standard unit vector, of the dimension that the context requires. For a real number $t$,
$\fl{t}$ is its floor and $\fr{t}:=t-\fl{t}\in[0,1)$ its fractional part; for vectors, both are
taken componentwise. For a matrix $A$ and an ordered list $\beta$ of column indices, $A_\beta$
is the submatrix with columns $\beta$, and $A_j$ is column $j$. Vectors are columns, and
$\top$ denotes transpose.

\medskip
\noindent\textbf{Organization.} In \S\ref{sec:setting}, we fix the setting and derive the cut. In
\S\ref{sec:lp}, we define the adaptive perturbation and state what we require of the
LP algorithm. In \S\ref{sec:alg}, we give the algorithm, and in
\S\ref{sec:finite}, we prove that it is finite. In \S\ref{sec:discussion}, we
relate the method to lexicographic optimization, to fixed stacks, and to oriented matroids.
In \S\ref{sec:example}, we give a family of examples on which the two methods differ
by an arbitrarily large number of cuts. In \S\ref{sec:mixed}, we treat the
mixed-integer case. In \S\ref{sec:comp}, we report on computational experiments, and
in \S\ref{sec:conclusions}, we make some concluding remarks. In a postscript,
\S\ref{sec:dnndp}, we test our method on instances of a network-design model from
Pietro Belotti's work.

\section{Setting and Gomory fractional cuts}\label{sec:setting}

In this section, we fix our notation and derive the cut on which the pure-integer method
rests. Through \S\ref{sec:example}, we have $\mathcal{I}=\{1,\dots,m\}$, so that
\ref{eq:DI} is a pure-integer program.

\begin{assumption}\label{ass}
$A\in\Z^{m\times n}$ has full row rank, $b\in\Z^m$, $c\in\Z^n$, and the continuous relaxation
$\D:=\{y: y^{\top}A\le c^{\top}\}$ of the feasible region of \ref{eq:DI}\,, which is the feasible
region of the dual of \ref{eq:P}, is nonempty and bounded. (The rank condition follows
from the others, as shown in \S\ref{sec:lp}.)
\end{assumption}

After $\ell$ cuts, the matrix $A$ and cost vector $c$ have been extended by $\ell$ integral
columns and costs. We write $A,c$ for the current data and $Y_\ell\subseteq \D$ for the current
dual region, so that $Y_0=\D$. The \emph{dual slacks} are $s_j(y):=c_j-y^{\top}A_j\,$, which are integers when
$y\in\Z^m$. For a basis $\beta$ (an ordered list of $m$ column indices with $A_\beta$
nonsingular), the dual basic solution is $\bar y^{\top}:=c_\beta^{\top}A_\beta^{-1}$.

For $g\in\R^m$, we let
$h^g:=A_\beta^{-1}g$. Then, for \emph{every} $y\in\R^m$, because
$y^{\top}A_\beta=c_\beta^{\top}-s_\beta(y)^{\top}$,
\begin{equation}\label{eq:ident}
  y^{\top}g=\bar y^{\top}g-\sum_{k=1}^m h^g_k\,s_{\beta_k}(y).
\end{equation}

\begin{lemma}[Gomory fractional cut for a general integral vector]\label{lem:cut}
Let $g\in\Z^m$ with $\bar y^{\top}g\notin\Z$. Let $\rho:=-\fl{h^g}$, taken componentwise, and
\[
  \tilde b:=g+A_\beta \rho\in\Z^m,\qquad \tilde c:=\fl{\bar y^{\top}\tilde b}.
\]
Then $y^{\top}\tilde b\le\tilde c$ holds for every $y\in Y_\ell\cap\Z^m$, hence, by
induction on $\ell$, for every feasible $y$ of \ref{eq:DI}\,, and it is violated by $\bar y$. As an inequality on $y$, it is equivalent to the Gomory fractional cut
\begin{equation}\label{eq:gfc}
  \sum_{k=1}^m\fr{h^g_k}\,s_{\beta_k}(y)\ \ge\ \fr{\bar y^{\top}g}.
\end{equation}
The new column $\tilde b$ with cost $\tilde c$ has
reduced cost $\tilde c-\bar y^{\top}\tilde b<0$ at $\beta$, and the data stay integral.
\end{lemma}
\begin{proof}
Using \eqref{eq:ident} and $y^{\top}A_\beta \rho=c_\beta^{\top}\rho-s_\beta(y)^{\top}\rho$, we have
\[
  y^{\top}\tilde b=\bar y^{\top}g+c_\beta^{\top}\rho-\sum_k(h^g_k+\rho_k)s_{\beta_k}(y)
  =\bar y^{\top}\tilde b-\sum_k\fr{h^g_k}s_{\beta_k}(y),
\]
because $\bar y^{\top}A_\beta \rho=c_\beta^{\top}\rho$. As $c_\beta^{\top}\rho\in\Z$, we have
$\fr{\bar y^{\top}\tilde b}=\fr{\bar y^{\top}g}$, and so $y^{\top}\tilde b\le\tilde c$ is
equivalent to \eqref{eq:gfc}. For validity, \eqref{eq:gfc} reads
$\sigma:=\sum_k\fr{h^g_k}s_{\beta_k}(y)-\fr{\bar y^{\top}g}\ge0$. At an integral feasible
$y$, the quantity $y^{\top}\tilde b-\fl{\bar y^{\top}\tilde b}=-\sigma$ is an integer and
$\sigma>-1$, so $\sigma\ge0$. At $\bar y$, $s_\beta(\bar y)=\mathbf{0}$, so $\sigma<0$. The
reduced-cost claim is simply $\fl{\theta}-\theta<0$, for $\theta=\bar y^{\top}\tilde b\notin\Z$.
\end{proof}

We note that for $g=\mathbf{e}_i\,$, Lemma~\ref{lem:cut} gives exactly the cut of
\cite[Thm.~3.2]{HeLee}, with the minimal choice of $\rho$ in \cite[(3.2)]{HeLee}.

\begin{remark}[Cutting on the objective]\label{rem:objective}
In \cite{HeLee}, cuts are derived from coordinates, that is, from $g=\mathbf{e}_i$ in
Lemma~\ref{lem:cut}. To cut on the objective
value, the finite algorithm of \cite[\S5]{HeLee} first makes the objective a coordinate. It
adds an integer variable $y_0$ with the constraint $y_0-y^{\top}b\le0$, maximizes $y_0\,$, and
puts $y_0$ first in the lexicographic order. On the primal side, this adds a column
$(1,-b)$ with cost $0$ and a row $x_0=1$, so $x_0$ is always basic. Lemma~\ref{lem:cut}
makes this device unnecessary, because it allows $g=b$. In fact, the two cuts
coincide. For a basis $\beta':=(0,\beta)$ of the extended problem,
\[
  A'_{\beta'}=\begin{pmatrix}1&0\\-b&A_\beta\end{pmatrix},\qquad
  (A'_{\beta'})^{-1}\mathbf{e}_0=\begin{pmatrix}1\\A_\beta^{-1}b\end{pmatrix},
\]
so the minimal choice is $\rho':=(-1,\,-\fl{A_\beta^{-1}b})$ and the cut column is
\[
  \mathbf{e}_0+A'_{\beta'}\rho'=\begin{pmatrix}0\\ b+A_\beta \rho\end{pmatrix},\qquad \rho:=-\fl{A_\beta^{-1}b}.
\]
This is the column of Lemma~\ref{lem:cut} with $g=b$, padded with a zero in the $y_0$
position. Its cost is $\fl{\bar y_0+c_\beta^{\top}\rho}$, and because $\bar y_0=\bar y^{\top}b$,
this equals $\fl{\bar y^{\top}(b+A_\beta \rho)}$. So the vector $b$, which is the first entry of
every stack in \S\ref{sec:lp}, plays exactly the role of the first coordinate $y_0$ of \cite{HeLee}, without the extra variable. In both methods
the objective comes first, and a fractional objective value is always cut first. For
example, the first cut $4y_1+3y_2\le70$ in the example of \cite[\S4]{HeLee}, which is derived
there from a coordinate, is also the cut of Lemma~\ref{lem:cut} with $g=b$. Both need $b\in\Z^m$, so that the objective
value, or $y_0\,$, is integral at integer points.
\end{remark}

\section{Adaptive perturbation and optimal-basis LP algorithms}\label{sec:lp}

In this section, we define the perturbed linear programs, we state what we require of the
algorithm that solves them, and we record how pushes and pops affect an optimal basis.

A \emph{stack} is a list $\G=(g_0\,,g_1\,,\dots,g_d)$ of vectors $g_p\in\Z^m$ with $g_0=b$, so
$b$ is integral, as in Assumptions~\ref{ass} and~\ref{ass:mixed}; the data $A$ and $c$ may be
real in this section. The
order of the list matters: $g_p$ is the $p$-th objective in the lexicographic order on the
dual side and carries the weight $\varepsilon^p$ in the perturbation below. A push appends a
vector at the end of the list, and a pop deletes vectors from the end.

Let $V_d$ denote $\R^{d+1}$ with componentwise addition, multiplication by real
scalars, and the lexicographic order, which we denote by $\lexle$ (and $\lexl$ for its strict
version); we use the same order on $\R^{d+1}$ throughout. Then $V_d$ is a totally ordered vector space over
$\R$: the order is compatible with addition and with multiplication by positive reals.
A real number $\theta$ is identified with $(\theta,0,\dots,0)\in V_d\,$. Equivalently,
$V_d$ is the set of polynomials $\sum_{p=0}^d\theta_p\varepsilon^p$ with real coefficients
in the ordered ring $\R[\varepsilon]$ of the Introduction, with its order.

The stack defines the perturbed program
\[
  P(\G):\qquad \min\{\,c^{\top}x:\ Ax=b_\G\,,\ x\ge\mathbf{0}\,\},
\]
in which the objects have the following types.
\begin{itemize}
\item The data $A\in\R^{m\times n}$ and $c\in\R^n$ are the current data (integral in the pure-integer case), exactly
  as in \ref{eq:P}.
\item The right-hand side is $b_\G\in V_d^{\,m}$, whose $i$-th entry is
  $\bigl((g_0)_i\,,(g_1)_i\,,\dots,(g_d)_i\bigr)\in V_d\,$. Writing
  $b_\G:=g_0+\varepsilon g_1+\dots+\varepsilon^dg_d$ is only bookkeeping: no two elements of
  $V_d$ are ever multiplied.
\item The variables take values $x\in V_d^{\,n}$, and $x\ge\mathbf{0}$ means that each entry is
  lexicographically nonnegative. At a basis $\beta$, the basic solution is
  $x_\beta:=A_\beta^{-1}b_\G\in V_d^{\,m}$, and its $k$-th entry is the $k$-th row $R_k$
  of the real matrix
  \[
    R:=A_\beta^{-1}[g_0\,,\dots,g_d]\in\R^{m\times(d+1)},\qquad R_{k,p}=h^{g_p}_k\,.
  \]
  The objective value $c_\beta^{\top}x_\beta$ also lies in $V_d\,$.
\item Everything else is real: the tableau $A_\beta^{-1}A\in\R^{m\times n}$, the
  reduced costs $c_j-\bar y^{\top}A_j\in\R$, and the dual basic solution
  $\bar y^{\top}=c_\beta^{\top}A_\beta^{-1}\in\R^m$. The dual solution depends on $\beta$
  and $c$, but not on $\G$.
\end{itemize}
On the dual side, the stack defines the objective vector
\[
  \varphi_\G(y):=(y^{\top}g_0\,,\dots,y^{\top}g_d),\qquad v:=\varphi_\G(\bar y),
\]
and we call $v_0\,,\dots,v_d$ the \emph{stack values}.

\begin{definition}
A basis $\beta$ is \emph{$\G$-feasible} if every row $R_k$ is lexicographically
nonnegative, that is, zero or with a positive first nonzero entry. It is
\emph{$\G$-optimal} if, in addition, $c_j-\bar y^{\top}A_j\ge0$ for every column $j$.
Let $Z(\beta):=\{k: R_k=\mathbf{0}\}$ be the set of \emph{fully degenerate} rows.
\end{definition}

\begin{lemma}[Lexicographic maximality]\label{lem:lexmax}
Let $\beta$ be $\G$-optimal. Then $\bar y\in Y_\ell\,$, and, for every $y\in Y_\ell\,$, we have
$\varphi_\G(y)\lexle\varphi_\G(\bar y)$. If equality holds, $s_{\beta_k}(y)=0$ for every
$k\notin Z(\beta)$. Likewise for each prefix $(g_0\,,\dots,g_r)$, with $Z$ replaced by
the rows whose first $r+1$ entries are $0$.
\end{lemma}
\begin{proof}
Dual feasibility of $\bar y$ is the reduced-cost condition. By \eqref{eq:ident},
$\varphi_\G(y)=v-\sum_kR_k\,s_{\beta_k}(y)$, with $s_{\beta_k}(y)\ge0$ on $Y_\ell\,$. If
$s_{\beta_k}(y)=0$ for all $k\notin Z$, the two vectors are equal. Otherwise, among the
rows $k\notin Z$ with $s_{\beta_k}(y)>0$, let $p^*$ be the smallest position of a first
nonzero entry. The entries before $p^*$ cancel, and entry $p^*$ strictly decreases. Rows
truncated to a prefix remain lexicographically nonnegative.
\end{proof}

By the proof, $\varphi_\G(y)=\varphi_\G(\bar y)$ for $y\in Y_\ell$ exactly when
$s_{\beta_k}(y)=0$ for every $k\notin Z(\beta)$. So the set
\[
  F_\G:=\{y\in Y_\ell:\ \varphi_\G(y)=\varphi_\G(\bar y)\}
\]
of points of $Y_\ell$ that lexicographically maximize the stack objectives is a face of
$Y_\ell\,$; it does not depend on the $\G$-optimal basis $\beta$. We call it the \emph{optimal
face} (for $\G$). For $\G=(b)$, it is the face of $Y_\ell$ on which $y^{\top}b$ is maximized,
and a push can only shrink it.

Under Assumption~\ref{ass}, and likewise under Assumption~\ref{ass:mixed}, $P(\G)$ is
always feasible. Indeed, $\D$ is bounded, so the columns of the original $A$ generate $\R^m$
as a cone. Hence each $g_p$ is a nonnegative combination $A w_p$ of columns, and
$x=(w_0\,,\dots,w_d)$, read entrywise in $V_d\,$, is feasible. Moreover, a $\G$-optimal basis
is exactly an optimal basis of $P(\G)$: it is primal feasible, with basic solution in
$V_d^{\,m}$, and dual feasible. All that the method needs from the linear-programming layer
is the following.

\begin{definition}\label{def:reopt}
An \emph{optimal-basis LP algorithm} is an algorithm that, for every stack $\G$, applied to
$P(\G)$, possibly starting from a given basis of a kind it accepts, terminates with either an
optimal basis of $P(\G)$, that is, a $\G$-optimal basis, or a certificate that
$Y_\ell=\emptyset$.
\end{definition}

We note that Definition~\ref{def:reopt} allows warm starts but does not require them, and
it does not require the algorithm to pivot. In the rest of this section, we give examples of
such algorithms, beginning with the primal simplex algorithm, and then we record how pushes
and pops affect an optimal basis.

The primal simplex algorithm on $P(\G)$ works with right-hand side and variable
values in $V_d\,$, and with all other quantities real. At a basis $\beta$, a column $q$ with negative
reduced cost may enter. With $u=A_\beta^{-1}A_q\in\R^m$, the ratio test minimizes
$R_k/u_k\in V_d$ over the rows $k$ with $u_k>0$, where dividing by the positive real
$u_k$ is scalar multiplication. A \emph{pivoting rule} chooses the entering column among
those with negative reduced cost, and the leaving row among the rows attaining the minimum
ratio. The method only adds elements of $V_d\,$, multiplies them by reals, and compares
them. So it needs nothing beyond the structure of an ordered vector space over $\R$: no
ordered field, and no multiplication of right-hand-side elements. An ordered ring such as
$\R[\varepsilon]$ would also serve, but only because it contains such a vector space; an
ordered ring without real scalars, such as $\Z[\varepsilon]$, would not, because the
pivots divide by real numbers.

\begin{definition}\label{def:admissible}
A pivoting rule is \emph{finite} if, for every $d\ge0$, the primal simplex algorithm that
uses it, started from a feasible basis of any linear program
$\min\{c^{\top}x: Ax=\mathbf b,\ x\ge\mathbf{0}\}$ with $A\in\R^{m\times n}$, $c\in\R^n$, and
$\mathbf b\in V_d^{\,m}$, terminates after finitely many pivots.
\end{definition}

\begin{lemma}[Primal simplex algorithm]\label{lem:reopt}
Let the pivoting rule be finite. Started from a $\G$-feasible basis, the primal simplex algorithm on $P(\G)$ terminates either with a $\G$-optimal basis or with a proof that $P(\G)$
is unbounded, in which case $Y_\ell=\emptyset$.
\end{lemma}
\begin{proof}
The ratio test keeps every row lexicographically nonnegative, so every basis visited is
$\G$-feasible, and termination is the definition of finiteness. On termination no reduced
cost is negative, so the basis is $\G$-optimal. Suppose instead that some entering column
$q$ has $u\le\mathbf{0}$. Define $w\in\R^n$ by $w_q:=1$, $w_\beta:=-u$, and $w_j:=0$ otherwise. Then
$Aw=\mathbf{0}$, $w\ge\mathbf{0}$, and $c^{\top}w=c_q-c_\beta^{\top}u<0$, the reduced cost of $q$. Adding
multiples of $w$ to the basic solution shows that $P(\G)$ is unbounded. And if some $y$
were in $Y_\ell\,$, then $0=y^{\top}Aw\le c^{\top}w<0$, because $y^{\top}A\le c^{\top}$ and
$w\ge\mathbf{0}$. This is a contradiction, so $Y_\ell=\emptyset$. The certificate does not involve $\G$.
\end{proof}

So we can see that the primal simplex algorithm with a finite pivoting rule is an
optimal-basis LP algorithm that accepts $\G$-feasible starting bases.

\begin{example}[Bland's rule]\label{ex:bland}
Bland's rule (see \cite{Bland}) chooses the entering column of least index and breaks
ratio-test ties by the leaving variable of least index. It is finite in the sense of
Definition~\ref{def:admissible}. The objective value, an element of $V_d\,$, never
increases, so in a cycle it is constant and every pivot of the cycle has
ratio $0$. So every variable that enters or leaves during the cycle is $0$ throughout it.
From there, the argument of \cite{Bland} uses only this fact and the signs of the
tableau entries and reduced costs, which do not involve the right-hand side, so it applies
verbatim. More generally, any rule whose finiteness proof uses only the
axioms of an ordered vector space over $\R$ for the right-hand side is finite in this
sense. Bland's second rule, given in the same paper, leaves freedom in the choice of both the entering
column and the leaving variable. It also yields an optimal-basis LP algorithm, by
Example~\ref{ex:others}(c). It solves a nested sequence of subproblems in which all
improving columns but one are fixed at zero, a device close to the fixing of nonbasic
variables by which \cite{ZFB} implement the lexicographic dual simplex algorithm with a
black-box LP solver.
\end{example}

\begin{example}[Other optimal-basis LP algorithms]\label{ex:others}
\leavevmode
\begin{enumerate}[label=(\alph*)]
\item The dual simplex algorithm accepts dual-feasible bases, that is, bases with
  $c_j-\bar y^{\top}A_j\ge0$ for all $j$. It chooses a leaving row $k$ whose entry $R_k$ is
  lexicographically negative, and an entering column by the dual ratio test, which involves
  only real reduced costs and tableau entries. With Bland's least-index choices, it is
  finite, by the dual form of Bland's argument: the objective value, an element of $V_d\,$,
  never decreases, so in a cycle every dual ratio is $0$, and the rest is a sign argument.
  Because $P(\G)$ is feasible, the method never stops with a proof of primal infeasibility.
  Without a dual-feasible starting basis, for example after a cut, it is preceded by a dual
  phase one, which either supplies such a basis or shows that $Y_\ell=\emptyset$.
\item Criss-cross methods (see \cite{Jensen,Terlaky,FukudaTerlaky}) accept any basis. Their pivot
  choices and finiteness proofs use only signs: of the tableau entries, of the reduced
  costs, and of the entries $R_k\,$. Section~\ref{sec:om} explains why these proofs apply
  with right-hand sides in $V_d\,$.
\item Any algorithm that finds an optimal basis of an ordinary linear program, such
  as an interior-point method followed by crossover to a basis, can be used as well. A basis
  is $\G$-optimal if and only if it is optimal for the ordinary program with right-hand side
  $g_0+\varepsilon g_1+\dots+\varepsilon^dg_d$ for all sufficiently small $\varepsilon>0$,
  because dual feasibility does not involve $\varepsilon$ and a row $R_k$ is
  lexicographically nonnegative exactly when $R_k\cdot(1,\varepsilon,\dots,\varepsilon^d)\ge0$
  for all small $\varepsilon>0$. There are finitely many bases, so a single real
  $\varepsilon>0$ works for all of them, and, for rational data, it can be bounded in terms
  of the encoding length of the data by the usual bounds on basic solutions.\exenddiamond
\end{enumerate}
\end{example}

\begin{lemma}[Pushes and pops]\label{lem:pushpop}
Let $\beta$ be $\G$-optimal.
\begin{enumerate}[label=(\alph*)]
\item For any prefix $\G'$ of $\G$, $\beta$ is $\G'$-optimal.
\item If $k\in Z(\beta)$, then $A_{\beta_k}\notin\operatorname{span}\G$ and $\beta$ is
  $(\G,A_{\beta_k})$-optimal. After this push, row $k$ equals $(0,\dots,0,1)$, every other
  row gains a final entry $0$, and so $Z$ loses exactly $k$.
\item Let $g\in\Z^m$. Then $\beta$ is dual feasible for $P(\G,g)$, and every row $R_k$ with
  $k\notin Z(\beta)$ stays lexicographically positive. Hence $\beta$ is $(\G,g)$-optimal if
  and only if $(A_\beta^{-1}g)_k\ge0$ for every $k\in Z(\beta)$.
\item If $\operatorname{span}\G=\R^m$, then $Z(\beta)=\emptyset$.
\item Adding a column keeps $\beta$ $\G$-feasible.
\end{enumerate}
\end{lemma}
\begin{proof}
(a) Truncating a lexicographically nonnegative row keeps it nonnegative.

(b) $A_\beta^{-1}A_{\beta_k}=\mathbf{e}_k\,$, and the reduced costs do not depend on $\G$. Each
$g_p=A_\beta R_{\cdot,p}$ lies in $\operatorname{span}\{A_{\beta_{k'}}:k'\notin Z\}$, which
does not contain $A_{\beta_k}\,$.

(c) The reduced costs do not depend on the stack. A row that already has a positive first
nonzero entry keeps it when an entry is appended. A zero row acquires the single entry
$(A_\beta^{-1}g)_k\,$.

(d) If $R_k=\mathbf{0}$, then every $g_p$ lies in $\operatorname{span}\{A_{\beta_{k'}}:k'\neq k\}$, a
proper subspace.

(e) Adding a column changes neither $A_\beta$ nor the right-hand side.
\end{proof}

We will only push vectors $g\notin\operatorname{span}\G$. So each $g_p$ with $p\ge1$ lies
outside the span of $g_0\,,\dots,g_{p-1}\,$. Hence $g_1\,,\dots,g_d$ are linearly independent, and
$|\G|\le m+1$. A push of $g$
is \emph{free} if $\beta$ is $(\G,g)$-optimal, so that the push needs no pivot. By (c), this
holds exactly when $(A_\beta^{-1}g)_k\ge0$ for every $k\in Z(\beta)$; by (b), it holds in
particular for $g=A_{\beta_k}$ with $k\in Z(\beta)$, and for every $g$ if $Z(\beta)=\emptyset$.

\section{A column-wise Gomory method with adaptive perturbation}\label{sec:alg}

Next, we present our method for \ref{eq:DI}\,; see Algorithm~\ref{alg:main}. It maintains
a stack $\G$, a $\G$-optimal basis $\beta$, and the vector $v$ of stack values. We call
each pass through the loop a \emph{step}. A coordinate $i$ with $\bar y_i\notin\Z$ is called \emph{eligible} at
$\beta$ if
\begin{equation}\label{eq:vertexcond}
  (A_\beta^{-1})_{k,i}=0\quad\text{for every }k\in Z(\beta).
\end{equation}
If $Z(\beta)=\emptyset$, every coordinate with $\bar y_i\notin\Z$ is eligible.

\begin{algorithm}[ht]
\caption{Column-wise Gomory with adaptive perturbation}\label{alg:main}
\begin{algorithmic}[1]
\State $\G\gets(b)$;\quad $v^{\mathrm{prev}}\gets()$; find an optimal basis of $P(\G)$ by an optimal-basis LP algorithm
\Loop
  \State $\bar y^{\top}\gets c_\beta^{\top}A_\beta^{-1}$;\quad $v\gets\varphi_\G(\bar y)$
  \If{$p$ is the first common index with $v_p\neq v^{\mathrm{prev}}_p$ and $|\G|>p+1$}
    \State \textsc{Pop} $g_{p+1}\,,\dots,g_d\,$;\quad $v\gets(v_0\,,\dots,v_p)$
  \EndIf
  \State $v^{\mathrm{prev}}\gets v$;\quad $R\gets A_\beta^{-1}[g_0\,,\dots,g_d]$
  \If{$\bar y\in\Z^m$} \Return $\bar y$ \EndIf
  \If{some $v_r\notin\Z$ ($r$ minimal)}
    \State add the column of Lemma~\ref{lem:cut} with $g=g_r$ \Comment{\textsc{Stack cut}}
  \ElsIf{no coordinate is eligible, or (optionally) $\operatorname{span}\G\neq\R^m$}
    \State \textsc{Push} $g_{d+1}\gets g$ for an integral $g\notin\operatorname{span}\G$, e.g.\ $g=A_{\beta_k}\,$, $k\in Z(\beta)$
    \State \textbf{if} $\beta$ is not $\G$-optimal \textbf{then} find an optimal basis of $P(\G)$ \Comment{Lemma~\ref{lem:pushpop}(c)}
    \State \textbf{continue}
  \Else
    \State add the column of Lemma~\ref{lem:cut} with $g=\mathbf{e}_i\,$, $i$ eligible \Comment{\textsc{Vertex cut}}
  \EndIf
  \State find an optimal basis of $P(\G)$; \textbf{if} $Y_\ell=\emptyset$ \Return \textsc{infeasible}
\EndLoop
\end{algorithmic}
\end{algorithm}

A step first pops the entries after the first stack entry whose value has changed, if there
is one, and it stops if $\bar y$ is integral.
Otherwise, it does exactly one of three things. If some stack value $v_r$ is fractional, it
adds the \emph{stack cut} for the first such value, the column of Lemma~\ref{lem:cut} with
$g=g_r\,$. If every stack value is integral, we say that the last objective on the stack has
\emph{frozen}, and the step either pushes a new objective or takes the \emph{vertex cut} from
an eligible coordinate $i$, the column of Lemma~\ref{lem:cut} with $g=\mathbf{e}_i\,$. It must push when no coordinate is eligible; otherwise it
may do either. We note that a push is available whenever it is required: if no coordinate is eligible,
then $Z(\beta)\neq\emptyset$, and $A_{\beta_k}$ with $k\in Z(\beta)$ can be pushed
(Lemma~\ref{lem:pushpop}(b)).

The names that we use indicate what each cut does. A stack cut is derived from the stack objective
$g_r\,$. If the values $v_0\,,\dots,v_{r-1}$ do not change, it decreases the optimal value of $g_r$
to at most $\fl{v_r}$ (Lemma~\ref{lem:level}). A vertex cut is derived from an eligible coordinate $i$, so it is the original cut of
\cite{HeLee}. It cuts off every point of $Y_\ell$ that lexicographically maximizes the stack
objectives, and therefore the vector of stack values decreases lexicographically
(Lemma~\ref{lem:face}). When $Z(\beta)=\emptyset$, the only such point is the vertex
$\bar y$, which gives the cut its name.

We can solve the linear programs in several ways. Pushing a degenerate basic column
$A_{\beta_k}\,$, $k\in Z(\beta)$, perturbs one degenerate basic variable and keeps $\beta$
optimal (Lemma~\ref{lem:pushpop}(b)); so does any $g$ with $(A_\beta^{-1}g)_k\ge0$ for all
$k\in Z(\beta)$. Any other push leaves $\beta$ dual feasible (a \emph{standard push}, of some $\pm\mathbf{e}_i\,$,
may be of either kind), so a warm-started dual simplex algorithm is a natural way to find a new
optimal basis. After a cut, $\beta$ is $\G$-feasible but not optimal, so the primal simplex
algorithm is natural there, as in the column generation of \cite{HeLee}. A criss-cross method can be
warm-started in either case, and any other optimal-basis LP algorithm can be used from
scratch. The primal simplex algorithm needs a $\G$-feasible starting basis. It has one after
every cut and after every free push. For the first linear program, and after a push that is
not free, a starting basis is supplied by a phase one, which is again a linear program with
right-hand side in $V_d^{\,m}$; with free pushes only, no phase one is needed after the
first linear program.

By Definition~\ref{def:reopt} and Lemma~\ref{lem:pushpop}, we can see that the basis is
$\G$-optimal at line 3 of every step, and that every step is finite.

\begin{remark}[Choosing what to push]\label{rem:width}
Algorithm~\ref{alg:main} leaves open which vector is pushed, and, when some coordinate is
eligible, whether to push at all; Theorem~\ref{thm:main} holds for every choice. The choice
matters in practice. Once $g$ is pushed, the stack cuts from $g$ decrease the maximum of
$y^{\top}g$ one integer value at a time (Lemma~\ref{lem:level}), which suggests pushing a vector $g$ of small \emph{width}
\[
  w_\G(g):=\max\{y^{\top}g:\ y\in F_\G\}-\min\{y^{\top}g:\ y\in F_\G\}\,.
\]
The two optima are the values of $y^{\top}g$ at the dual solutions of $P(\G')$ for the stacks
$\G'=(\G,g)$ and $\G'=(\G,-g)$. By Lemma~\ref{lem:pushpop}, the current basis $\beta$ is dual
feasible for both, so both can be found by the dual simplex algorithm warm-started from
$\beta$, and the basis found for the vector that is then pushed can be kept. If a coordinate
$i$ is eligible, then $\beta$ remains optimal for both stacks, so $w_\G(\mathbf{e}_i)=0$, and a vertex
cut is available. The \emph{width rule} makes the standard push of the fractional coordinate
of minimum width. Our main experiments use it, and \S\ref{sec:pushchoice} compares it
with other rules.

The width rule restricts $g$ to $\pm\mathbf{e}_i\,$, but any integral $g\notin\operatorname{span}\G$ may be
pushed, and the search for an integral vector of small width is a lattice problem. Every
stack objective is constant on $F_\G\,$, so $w_\G(g+\sum_{p=0}^{d}\alpha_pg_p)=w_\G(g)$ for all
real $\alpha_0\,,\dots,\alpha_d\,$. Hence $w_\G$ is the distance function of the body
$(F_\G-F_\G)^*$ projected along $g_0\,,\dots,g_d\,$, in the sense of the generalized basis
reduction of Lov\'asz and Scarf (see \cite{LovaszScarf}), and an integral $g\notin\operatorname{span}\G$
of minimum width is a shortest nonzero vector of the projected lattice. The connection is
natural: Lenstra's algorithm (see \cite{Lenstra}) and that of \cite{LovaszScarf} branch on the
integer values of $y^{\top}g$ in a direction $g$ of small width, much as the stack cuts below
$g$ decrease the value of $y^{\top}g$ one integer value at a time. Rule (vi) of
\S\ref{sec:pushchoice} is a first step in this direction.
\end{remark}

\section{Finiteness}\label{sec:finite}

In this section, we prove that Algorithm~\ref{alg:main} is finite. We employ three lemmas,
which describe how the stack values change from one step to the next, and then an induction
on the depth of the stack gives the result.

We index the steps by $t$, and we let $\G^t$, $\bar y^t$, and $v^t$ denote the stack, dual point, and
values after line~5, that is, after any pop.

\begin{lemma}[Monotonicity]\label{lem:mono}
If steps $t$ and $t+1$ share the prefix $(g_0\,,\dots,g_r)$, then
\[(v^{t+1}_0\,,\dots,v^{t+1}_r)\lexle(v^t_0\,,\dots,v^t_r).\]
\end{lemma}
\begin{proof}
A push does not change $Y_\ell\,$, and a cut gives $Y_{\ell+1}\subseteq Y_\ell\,$. In both cases both
points maximize the prefix lexicographically over their regions, by
Lemma~\ref{lem:lexmax}, because a basis that is optimal for a longer stack is optimal for
each prefix. In particular, a push leaves every prefix value unchanged, even when a new
optimal basis is then found.
\end{proof}

\begin{lemma}[Stack cuts]\label{lem:level}
Suppose step $t$ adds the stack cut for $g_r\,$, and $v^{t+1}_p=v^t_p$ for all $p<r$. Then
$v^{t+1}_r\le\fl{v^t_r}$.
\end{lemma}
\begin{proof}
Let $\beta$ be the basis at step $t$, with $Y_\ell$ the region there, and let
$\hat y:=\bar y^{t+1}$. Then $\hat y\in Y_\ell$ and $\hat y$ satisfies \eqref{eq:gfc} with
$g=g_r\,$. By Lemma~\ref{lem:lexmax} for the prefix $(g_0\,,\dots,g_{r-1})$,
$s_{\beta_k}(\hat y)=0$ for every row $k$ with a nonzero entry among its first $r$ entries.
For every other row, $R_{k,r}=h^{g_r}_k\ge0$ by $\G$-feasibility, so
$h^{g_r}_k\ge\fr{h^{g_r}_k}$. By \eqref{eq:ident} and \eqref{eq:gfc},
\[
  \hat y^{\top}g_r=v^t_r-\sum_kh^{g_r}_ks_{\beta_k}(\hat y)
  \le v^t_r-\sum_k\fr{h^{g_r}_k}s_{\beta_k}(\hat y)\le v^t_r-\fr{v^t_r},
\]
and the right side is $\fl{v^t_r}$.
\end{proof}

\begin{lemma}[Vertex cuts]\label{lem:face}
If step $t$ adds a vertex cut, then $\varphi_{\G^t}(\bar y^{t+1})\lexl v^t$.
\end{lemma}
\begin{proof}
Let $\G:=\G^t$, let $\beta$ be the basis at step $t$, and let $\hat y:=\bar y^{t+1}$. Then
$\hat y\in Y_\ell\,$, so $\varphi_\G(\hat y)\lexle v^t$ by Lemma~\ref{lem:lexmax}.
Suppose that $\varphi_\G(\hat y)=v^t$. Then, by the same lemma, $s_{\beta_k}(\hat y)=0$
for every $k\notin Z(\beta)$. The cut is taken from an eligible coordinate $i$, so
$h^{\mathbf{e}_i}_k=0$ for every $k\in Z(\beta)$. Hence the left side of \eqref{eq:gfc} with $g=\mathbf{e}_i$
vanishes at $\hat y$, while the right side is $\fr{\bar y_i}>0$. But $\hat y$ satisfies the
cut, a contradiction.
\end{proof}

\begin{theorem}\label{thm:main}
Under Assumption~\ref{ass}, Algorithm~\ref{alg:main} terminates after finitely many steps
and pivots. It returns an optimal solution of \ref{eq:DI}\,, or correctly reports that
\ref{eq:DI} is infeasible. This holds for every optimal-basis LP algorithm
(Definition~\ref{def:reopt}), in particular the primal simplex algorithm with any finite
pivoting rule (Definition~\ref{def:admissible}), and for every choice of
pushes.
\end{theorem}
\begin{proof}
\emph{Correctness.} Every cut is valid for \ref{eq:DI} (Lemma~\ref{lem:cut}), so
$Y_\ell=\emptyset$ certifies infeasibility. An integral $\bar y$ maximizes $y^{\top}b$ over
$Y_\ell\,$, which contains every feasible solution of \ref{eq:DI}\,.

\emph{Finitely many steps.} Suppose that the run is infinite. Because $\D$ is bounded, every fixed
objective $y^{\top}g$ is bounded on $\D$. We prove by induction on $r$:

\smallskip\noindent
$(C_r)$ \emph{There is $T_r$ such that for all $t\ge T_r\,$, the stack has at least $r+1$
entries, $g_0\,,\dots,g_r$ do not depend on $t$, and $v^t_0\,,\dots,v^t_r$ are integers that do
not depend on $t$.}
\smallskip

We assume $(C_{r-1})$, or nothing if $r=0$, in which case we let $T_{-1}:=0$. For $t>T_{r-1}\,$,
the first index at which $v^t$ and $v^{t-1}$ differ is at least $r$, so no pop removes an
entry with index at most $r$. If $g_r$ is present at step $T_{r-1}\,$, it is therefore never
removed. Otherwise, at step $T_{r-1}$ the stack has exactly $r$ entries, all stack values are integral by
$(C_{r-1})$, and $\bar y$ is fractional. A vertex cut would change one of $v_0\,,\dots,v_{r-1}$ (Lemma~\ref{lem:face}),
so the step pushes a new $g_r\,$, which is never removed afterward. From then on,
Lemma~\ref{lem:mono} makes $v_r$ nonincreasing. Whenever $v^t_r$ is fractional, the step
adds the stack cut for $g_r\,$, and Lemma~\ref{lem:level} gives
$v^{t+1}_r\le\fl{v^t_r}$. So fractional values of $v_r$ occur in distinct unit intervals,
and, $g_r$ being fixed, they are bounded, so there are finitely many of them. After that,
$v_r$ is a nonincreasing integer sequence that is bounded below, so it is eventually constant. This proves $(C_r)$,
with some $T_r>T_{r-1}\,$.

Finally, the vectors $g_1\,,\dots,g_r$ of $(C_r)$, together with $g_0$ if $g_0\neq\mathbf{0}$, are
linearly independent, so $(C_r)$ holds for some $r$ for which $g_0\,,\dots,g_r$ span $\R^m$.
At step $T_r\,$, the stack is then $(g_0\,,\dots,g_r)$, all stack values are integral, and
$\bar y$ is fractional. By Lemma~\ref{lem:pushpop}(d), $Z(\beta)=\emptyset$, so every
fractional coordinate is eligible, and no push is possible. So the step adds a vertex cut,
which changes one of $v_0\,,\dots,v_r$ (Lemma~\ref{lem:face}). This contradicts $(C_r)$.
\end{proof}

From the proof, we can see that pops are used only through the fact that they never remove
an entry with index at most $r$. So Theorem~\ref{thm:main} also holds if some or all pops
are omitted. Three further modifications, which matter in computation, also preserve
finiteness. Notably, these are the devices that make the lexicographic method of Gomory
work in practice in the experiments of \cite{ZFB}: (i) rounds of cuts, (ii) purging of
cuts, and (iii) the rule that at least every $K$ iterations the cut is taken from the first
fractional row.

\begin{proposition}\label{prop:variants}
Theorem~\ref{thm:main} remains true for the following modifications of
Algorithm~\ref{alg:main}, in any combination.
\begin{enumerate}
\item[(a)] \emph{Rounds of cuts.} At any step that adds a cut, finitely many further integral
  columns, with integral costs and with constraints valid for \ref{eq:DI}\,, are added with it;
  for example, columns of Lemma~\ref{lem:cut} for other vectors $g$.
\item[(b)] \emph{Purging.} At line~3, any nonbasic cut columns are deleted.
\item[(c)] \emph{Later stack cuts.} A stack cut may be taken from any $g_r$ with
  $v_r\notin\Z$, provided that, for some fixed $K$, among any $K$ consecutive stack cuts at
  least one is taken from the first such $g_r\,$.
\end{enumerate}
\end{proposition}
\begin{proof}
The proofs of Lemmas~\ref{lem:mono}--\ref{lem:face} use the region only through
Lemma~\ref{lem:lexmax}, applied to the new point $\hat y=\bar y^{t+1}$ and the basis $\beta$
of step $t$. The proof of Lemma~\ref{lem:lexmax} uses only that $y$ satisfies the
constraints of the basic columns of $\beta$, which give $s_{\beta_k}(y)\ge0$. Under (a)
and (b), $\hat y$ satisfies these constraints: (a) only adds constraints, and (b) deletes
only nonbasic columns, so the basic columns of step $t$ are still present at step $t+1$.
Deleting nonbasic columns also keeps $\beta$ $\G$-optimal. The conclusions of
Lemmas~\ref{lem:level} and~\ref{lem:face} hold for every such point that satisfies the
prescribed cut, whatever further cuts were added. Original columns are never deleted, so
$\bar y\in\D$ and the stack values stay bounded. Every cut is valid, so the region still
contains every feasible solution of \ref{eq:DI}\,, which gives correctness. Under (a), the data
stay integral, so Lemma~\ref{lem:cut} applies to later cuts. Hence the proof of
Theorem~\ref{thm:main} goes through under (a) and (b).

Under (c), a stack cut from $g_{r'}$ with $v_{r'}\notin\Z$ is valid and violated by
$\bar y$, and Lemma~\ref{lem:mono} is unchanged. Only one step of the proof of $(C_r)$
changes, namely that $v_r$ takes finitely many fractional values. Suppose that
$v_r\notin\Z$ at infinitely many steps after $T_{r-1}\,$. As $v_r$ is nonincreasing and
bounded below, from some step on it lies in a single interval $(n,n+1)$ with $n\in\Z$. From
then on, $v_0\,,\dots,v_{r-1}$ are integers and $v_r$ is not, so every step adds a stack cut,
and $g_r$ is the first stack vector with a fractional value. Among any $K$ consecutive such
steps, one takes the stack cut from $g_r\,$, and then $v_r\le n$ by Lemma~\ref{lem:level},
a contradiction. Pops do not remove $g_r\,$, because after $T_{r-1}$ the first changed
index is at least $r$. The rest of the proof is unchanged.
\end{proof}

\begin{remark}[The usual presentation]\label{rem:usual}
Everything above can be transcribed into the usual presentation of Gomory's method, for
$\max\{c^{\top}x: Ax\le b,\ x\ge0,\ x\in\Z^n\}$ with integral data and cuts added as rows of
the simplex tableau, by exchanging the roles of rows and columns. The perturbation of the right-hand
side becomes a perturbation $c+\varepsilon c^{(1)}+\dots+\varepsilon^dc^{(d)}$ of the objective, and
$\G$-optimality becomes lexicographic nonnegativity of the reduced-cost vectors of the
nonbasic columns. Stack cuts become cuts from the row of the first stack objective with a
fractional value, as in Gomory's objective-row cut. Vertex cuts become cuts from the row
of a fractional basic variable, and eligibility asks that this row vanish in every nonbasic
column whose reduced cost is $0$ for every objective on the stack. The free push of a
degenerate basic column becomes the objective $-x_j$ for such a column $j$; it again
records a tight constraint of the current vertex. After a cut row is added, the basis stays dual feasible, so
the dual simplex algorithm is the natural warm start. The arguments of
\S\S\ref{sec:lp}--\ref{sec:finite} go through with these changes; we omit the details.
\end{remark}

\section{Relation to lexicographic optimization}\label{sec:discussion}

We emphasize that our method does not avoid lexicographic structure, and it is not meant
to. In this section, we state exactly how it relates to lexicographic linear optimization
and to the method of \cite{HeLee}.

\subsection{What is maintained is an ordinary lexicographic optimum}
By Lemma~\ref{lem:lexmax}, at every step $\bar y$ is a lexicographic maximizer over $Y_\ell$
of the current objective sequence
\[
  \varphi_\G(y)=(y^{\top}b,\ y^{\top}g_1\,,\ \dots,\ y^{\top}g_d).
\]
Nothing is simulated or approximated. The basis is a genuine optimal basis of the perturbed
program $P(\G)$, which is the linear-programming dual of the lexicographic program
$\operatorname{lex\,max}\{\varphi_\G(y): y\in Y_\ell\}$. Moreover, $\G$-optimality is the
simplex certificate of lexicographic optimality for that program. Up to the variable $y_0$ of Remark~\ref{rem:objective}, which moves
$b$ into the constraints, the algorithm of \cite[Alg.~1]{HeLee} keeps the standard fixed stack $(b,\mathbf{e}_1\,,\dots,\mathbf{e}_m)$ and uses stack cuts only. Both methods maintain a lexicographic
optimum. They differ in \emph{which} lexicographic objective is maintained, \emph{who}
chooses it, and \emph{what else} it is asked to do.

\subsection{Which objective: coordinates versus tight constraints}
The secondary objectives of the standard fixed stack are the coordinates
$y_1\,,\dots,y_m\,$, in an order chosen before the run. When every push is a degenerate basic column, which is always a free
push, our secondary objectives are columns $g=A_{\beta_k}$ of basic variables that are fully
degenerate when pushed. Because
$y^{\top}A_{\beta_k}=c_{\beta_k}-s_{\beta_k}(y)$, maximizing $y^{\top}g$ is the same as
minimizing the slack $s_{\beta_k}(y)$. At the moment of the push, this slack is $0$. The
order maintained is therefore: first maximize $y^{\top}b$, then minimize the slack of
constraint $\beta_{k_1}\,$, then that of constraint $\beta_{k_2}\,$, and so on, where these are
constraints that are tight at the current vertex, chosen during the run. The order is \emph{local}, anchored at the vertex where the
objective froze, rather than built from coordinates.

On the primal side, a push adds $\varepsilon^{d+1}A_{\beta_k}$ to the right-hand side, so the
perturbed basic solution changes by $A_\beta^{-1}\varepsilon^{d+1}A_{\beta_k}=
\varepsilon^{d+1}\mathbf{e}_k\,$. Exactly one basic variable is perturbed, namely a degenerate one, and
the basis is unchanged. This is the sense in which the method perturbs degenerate rows,
in the spirit of \cite{Wolfe}. A push costs no pivot, because the current basis is already
lexicographically optimal for the longer stack (Lemma~\ref{lem:pushpop}). A push records an
order that the current vertex already satisfies.

Coordinate objectives $\mathbf{e}_i$ may be pushed as well, at the possible cost of finding a new
optimal basis (\S\ref{sec:alg}). They bring the stack closer to a fixed stack,
which is aligned with integrality of $y$. The proof covers both kinds of push, and any
mixture of them. Section~\ref{sec:example} shows that the mixture can pay: there, one
standard push after one tight constraint avoids cuts altogether
(Proposition~\ref{prop:family}(c)).

\subsection{Who does what: selection and anti-cycling}
Gomory-type finiteness proofs need two things: (i) each linear program must terminate (no
cycling), and (ii) the point returned must behave monotonically across cuts (selection). In
the following table, we indicate how the two methods share these jobs.

\begin{center}\small
\begin{tabular}{@{}p{0.3\textwidth}p{0.29\textwidth}p{0.33\textwidth}@{}}
\toprule
 & Standard fixed stack & Adaptive stack \\
\midrule
Selection of the point & complete fixed perturbation & partial, adaptive perturbation \\
Prevention of cycling & complete perturbation & the LP algorithm \\
LP algorithm & lexicographic primal simplex & any optimal-basis algorithm \\
Right-hand-side columns & $m+1$ & $d+1$ \\
Degeneracy of $P(\G)$ & never & possible \\
Uniqueness of the maximizer & always & guaranteed when $Z(\beta)=\emptyset$ \\
\bottomrule
\end{tabular}
\end{center}

\smallskip
With the complete perturbation $(b,\mathbf{e}_1\,,\dots,\mathbf{e}_m)$, every row of
$A_\beta^{-1}[b,\mathbf{e}_1\,,\dots,\mathbf{e}_m]$ contains a row of $A_\beta^{-1}$, so no row is zero.
No two rows are proportional, because the rows of $A_\beta^{-1}$ are linearly independent, so
the ratio test never ties. Every pivot then strictly
decreases the perturbed objective, and the lexicographic primal simplex algorithm terminates
whatever entering rule is used. So the complete perturbation does \emph{both} jobs, which is why they are easily conflated.

With the adaptive stack, a primal ratio test is still lexicographic, because feasibility of
$P(\G)$ demands it. But it involves only the stack columns, and ties and degenerate pivots
remain. Finding an optimal basis despite them is left to the LP algorithm, which is why
Definition~\ref{def:reopt} is the only requirement placed on it. In short, the adaptive stack perturbs only as much as selection requires and leaves the remaining degeneracy to the LP algorithm.

We note that the partial perturbation also gives up uniqueness of the maximizer, which the
complete perturbation guarantees. But neither cut needs it. The stack-cut argument
(Lemma~\ref{lem:level}) uses only the equality clause of Lemma~\ref{lem:lexmax} and the
lexicographic nonnegativity of the rows. A vertex cut needs that the left side of
\eqref{eq:gfc} vanish on the set of maximizers, which satisfy $s_{\beta_k}=0$ for
$k\notin Z(\beta)$; eligibility provides exactly this (Lemma~\ref{lem:face}). It is not
enough that the chosen coordinate be constant on that set.

\subsection{No single global order}
The proof for the standard fixed stack follows one fixed total order on $\R^{m+1}$ for the whole run. Ours does
not. Pops discard the later objectives when the value of an earlier one changes, and later pushes may bring
in different constraints. The induction in Theorem~\ref{thm:main} needs only that each prefix
$(g_0\,,\dots,g_r)$ stays fixed while it is in use. So the orders actually used form a tree,
indexed by the history of the run, rather than a single chain. Two special cases help to
place the method.
\begin{enumerate}[label=(\roman*)]
\item \emph{No pops.} The stack vectors are independent, so at most $m$ pushes ever
  occur. After the last one, the order is fixed, and the method is a
  lexicographic method with a fixed order whose later entries are constraints chosen during
  the run. This is not the same as fixing the final stack from the start: an entry pushed
  late would then act already at earlier steps, where the shorter stack may have several
  lexicographic maximizers, and it could select a different point.
\item \emph{Complete fixed stack.} Starting from $(b,\mathbf{e}_1\,,\dots,\mathbf{e}_m)$, with pops disabled,
  which Theorem~\ref{thm:main} allows, $Z(\beta)$ is always empty, so pushes never occur. This
  stack is linearly dependent unless $b=\mathbf{0}$, so it is not built by pushes, but it has $m+1$
  entries and the proof of Theorem~\ref{thm:main} applies to it. Stack cuts suffice, because integral
  stack values make $\bar y$ integral. This is essentially the method of
  \cite{HeLee}. The first-pivot analysis of \cite[Lem.~5.1, Cor.~5.2]{HeLee} is then replaced by
  the global Lemma~\ref{lem:lexmax}, which covers any number of pivots.
\end{enumerate}

\subsection{Oriented matroids}\label{sec:om}
Bland's rule grew out of his work on oriented matroids, the combinatorial abstraction of
linear dependence and linear programming that he developed in his thesis and in
\cite{BlandOM} (see also \cite[Ch.~10]{BLSWZ}). The abstraction shows what in
our construction is combinatorial.

The simplex algorithm makes sense in an ``oriented-matroid program'', but its finiteness can fail
in a way that is impossible for linear programs. Work of Edmonds, Fukuda, and Mandel showed that the simplex
method, including with Bland's rule, can cycle through \emph{nondegenerate} pivots on some programs over non-Euclidean
oriented matroids (see \cite{Fukuda,Mandel}, and also \cite[Ch.~10]{BLSWZ}). In contrast, criss-cross methods (see \cite{Terlaky,FukudaTerlaky}) and
``general relaxed recursion'' (see \cite{Jensen}), which use signs alone, can be made finite on
all oriented-matroid programs. 

This contrast between the simplex method and sign-based methods is explained by the two
steps of the argument in Example~\ref{ex:bland}. The first step, that every pivot of a
cycle is degenerate, needs an objective value that strictly improves at nondegenerate
pivots. That is what the ordered vector space $V_d$ supplies, and it is exactly what fails
in non-Euclidean oriented matroids. The second step, that no degenerate cycle survives the
least-index choices, is a statement about signs alone. Methods whose finiteness proofs
use signs alone
therefore need even less of the right-hand
side than that argument.

The perturbation is also oriented matroid in nature. Las Vergnas' \emph{lexicographic
extensions} (see \cite{LasVergnas}, and also \cite[Ch.~7]{BLSWZ}, \cite[Ch.~7]{Mandel}, and \cite{Todd84,Todd}) add to an oriented
matroid a new element placed lexicographically close to an ordered independent list
$a_0\,,\dots,a_d$ of existing elements. For a vector configuration, the new element is
$a_0+\varepsilon a_1+\dots+\varepsilon^{d}a_d$ for small $\varepsilon>0$. So, when
$b\neq\mathbf{0}$, $P(\G)$ is the program obtained from \ref{eq:P} by replacing the right-hand side
$b$ with the lexicographic extension of the configuration $\{A_1\,,\dots,A_n\,,b,g_1\,,\dots,g_d\}$ by the list
$(b,g_1\,,\dots,g_d)$. That list is independent, by the push rule. (If $b=\mathbf{0}$, the list is
$(g_1\,,\dots,g_d)$.) Because the extended configuration is again an oriented-matroid program,  
sign-based finiteness proofs apply to $P(\G)$. When every push is a
degenerate basic column, every $g_p$ is already a column of $A$, so the
perturbation is a lexicographic extension of the problem's own oriented matroid. The terms
$\mathbf{e}_i$ of the standard fixed stack need not be columns of $A$, so that perturbation extends by
elements taken from outside the configuration. Todd used lexicographic extensions in the same spirit to
carry pivoting algorithms over to oriented matroids, first Lemke's method for complementarity
problems in \cite{Todd84} and then linear and quadratic programming in \cite{Todd}.

Of course, the Gomory layer does not depend on signs alone: floors, fractional parts,
and integrality involve the numbers themselves. So the oriented-matroid view
accounts for the linear-programming layer, that is, pivoting, perturbation, and finiteness of
each linear program, but not for the validity of the cuts.

\section{A family of examples}\label{sec:example}

In this section, we give a family of examples with $m=3$ and a parameter $k\ge2$. On
this family, a standard fixed stack adds at least $k$ cuts (a number that is exponential in the
encoding length) for every fixed order of its secondary objectives $y_1\,,y_2\,,y_3\,$, each
maximized or minimized. The adaptive stack adds at most two cuts when it pushes tight
constraints in a suitable order, and none when its second push is a suitable standard one,
whichever LP algorithm it uses (Proposition~\ref{prop:family}). With Bland's rule and the
conventions of Proposition~\ref{prop:bland}, the adaptive stack adds exactly two cuts and
makes five pivots, or adds no cut and makes four pivots (the last of them a dual simplex
pivot after the push that is not free), while the standard fixed stack, with the order
$(y_1\,,y_2\,,y_3)$, adds $2k$ cuts and makes $4k+1$ pivots (Proposition~\ref{prop:bland}).

For an integer $k\ge2$, we let
\[
  A:=\begin{pmatrix}2k+1&1-2k&2k-1&-2k-1&0&0\\-2k&2k&-2k&2k&0&0\\0&0&0&0&1&-1\end{pmatrix},\qquad
  b:=\begin{pmatrix}0\\0\\1\end{pmatrix},
\]
and $c:=(0,\,2k,\,0,\,2k,\,0,\,1)^{\top}$. So \ref{eq:DI} maximizes $y_3$ subject to
$-1\le y_3\le0$ and
\[
\begin{aligned}
  L'&:\ (2k+1)y_1-2ky_2\le0, & R'&:\ -(2k-1)y_1+2ky_2\le2k,\\
  L''&:\ (2k-1)y_1-2ky_2\le0, & R''&:\ -(2k+1)y_1+2ky_2\le2k,
\end{aligned}
\]
and Assumption~\ref{ass} holds. The optimal face $F=\D\cap\{y_3=0\}$ is a quadrilateral with
vertices $(0,0,0)$, $(0,1,0)$, the \emph{right apex} $(k,k+\tfrac12,0)$, and the \emph{left
apex} $(-k,-k+\tfrac12,0)$. Its edges lie on $L'$, $R'$, $L''$, and $R''$, and its only
integer points are $(0,0,0)$ and $(0,1,0)$. At each vertex of $\D$ on $F$, exactly three
constraints are tight. The right apex maximizes both $y_1$ and $y_2$ over $F$, and the left
apex minimizes both. The encoding length of the example is $O(\log k)$.

The face $F$ is the image, under the unimodular map $U(u,v,w)=(u,u+v,w)$, of the
quadrilateral $\Delta_k$ with vertices $(0,0,0)$, $(0,1,0)$, and $(\pm k,\tfrac12,0)$, which
is the union of Chv\'atal's triangle and its mirror image. The unimodular map
\[
  \sigma(y):=(-y_1\,,\ y_2-2y_1\,,\ y_3)
\]
is an involution that maps $\D$ to itself. It fixes $(0,0,0)$ and $(0,1,0)$, exchanges the
two apices, and exchanges $L'$ with $L''$ and $R'$ with $R''$.

\begin{proposition}\label{prop:family}
For the example above, with $k\ge2$, the following hold.
\begin{enumerate}[label=(\alph*)]
\item For every permutation $\pi$ of $\{1,2,3\}$ and all signs $s_1\,,s_2\,,s_3\in\{\pm1\}$,
  the method with the standard fixed stack $(b,s_1\mathbf{e}_{\pi(1)}\,,s_2\mathbf{e}_{\pi(2)}\,,s_3\mathbf{e}_{\pi(3)})$ adds
  at least $k$ cuts, whichever fractional stack value it cuts at each step, for every
  optimal-basis LP algorithm.
\item Algorithm~\ref{alg:main}, with every push a degenerate basic column and with the
  tight constraint through $(0,1,0)$ pushed first, adds at most two cuts, for every
  optimal-basis LP algorithm.
\item Algorithm~\ref{alg:main}, if it pushes a degenerate basic column and then the one of
  $\mathbf{e}_2$ and $-\mathbf{e}_2$ whose push is not free, adds no cut, for every optimal-basis LP algorithm.
\end{enumerate}
\end{proposition}

\par\vskip 0pt plus 9cm\penalty-200\vskip 0pt plus -9cm
\begin{figure}[H]
\centering
\begin{tikzpicture}[x=1.55cm,y=5.2cm,font=\small,>=stealth]
  \fill[blue!6] (0,0) -- (3,0.5) -- (0,1) -- (-3,0.5) -- cycle;
  \foreach \x in {-3,...,3} \foreach \y in {0,1} \fill[gray!60] (\x,\y) circle (1.2pt);
  \draw[thick,blue!60!black] (0,0) -- (3,0.5) node[pos=0.88,below right=-1pt] {$L'$};
  \draw[thick,blue!60!black] (0,1) -- (3,0.5);
  \node[blue!60!black] at (3.14,0.63) {$R'$};
  \draw[thick,blue!60!black] (0,0) -- (-3,0.5) node[pos=0.6,below left=-1pt] {$L''$};
  \draw[thick,blue!60!black] (0,1) -- (-3,0.5) node[pos=0.6,above left=-1pt] {$R''$};
  \draw[densely dotted,thick] (12/5,3/5) -- (18/7,3/7);
  \draw[densely dotted,thick] (2,1/3) -- (2,2/3);
  \draw[densely dotted,thick] (6/5,4/5) -- (12/7,2/7);
  \draw[densely dotted,thick] (1,1/6) -- (1,5/6);
  \draw[densely dotted,thick] (0,1) -- (6/7,1/7);
  \draw[densely dotted,thick] (0,0) -- (0,1);
  \draw[thick,dashed,teal!70!black] (0,1) -- (12/5,2/5);
  \foreach \a/\b/\c/\d in {3/0.5/{18/7}/{3/7}, {18/7}/{3/7}/2/{2/3}, 2/{2/3}/{12/7}/{2/7},
                           {12/7}/{2/7}/1/{5/6}, 1/{5/6}/{6/7}/{1/7}, {6/7}/{1/7}/0/1}
    \draw[red,->,shorten >=2.6pt,shorten <=2.6pt] (\a,\b) -- (\c,\d);
  \foreach \x/\y in {3/0.5, {18/7}/{3/7}, 2/{2/3}, {12/7}/{2/7}, 1/{5/6}, {6/7}/{1/7}}
    \fill[red] (\x,\y) circle (1.8pt);
  \draw[teal!70!black,very thick,->,shorten >=2.6pt,shorten <=2.6pt] (3,0.5) to[bend right=30] (12/5,3/5);
  \draw[teal!70!black,very thick,->,shorten >=2.6pt,shorten <=2.6pt] (12/5,3/5) to[bend right=12] (0,1);
  \fill[teal!70!black] (12/5,3/5) circle (2pt);
  \draw[violet,very thick,densely dashed,->,shorten >=3pt,shorten <=3pt] (3,0.5) to[bend right=42] (0,1);
  \draw[thick] (0,1) circle (2.8pt);
  \draw[thick] (0,0) circle (2.8pt);
  \node[right] at (3.05,0.5) {right apex};
  \node[left] at (-3.05,0.5) {left apex};
  \node[above] at (0,1.03) {$(0,1)$};
  \node[below] at (0,-0.03) {$(0,0)$};
\end{tikzpicture}
\caption{The face $F$ for $k=3$, drawn in the coordinates $(u,v)=(y_1\,,y_2-y_1)$, in which it is
the quadrilateral $\Delta_3$ and the apices are $(\pm3,\tfrac12)$. In red, the standard fixed
stack, with the coordinate order $(y_1\,,y_2\,,y_3)$: from the right apex, it adds the six
dotted cuts $y_2\le3$, $y_1\le2$, $y_2\le2$, $y_1\le1$, $y_2\le1$, and $y_1\le0$, and visits
the red points before it reaches $(0,1)$. In green, the adaptive stack: from the right
apex, it adds the cut $y_2\le3$, moves to the green point, adds the dashed cut
$-3y_1+4y_2\le4$, and reaches $(0,1)$. In violet, the adaptive stack with a standard second push: from
the right apex, it pushes $R'$ and then $-\mathbf{e}_2\,$, moves in one dual simplex pivot to $(0,1)$,
and adds no cut (Propositions~\ref{prop:family}(c) and~\ref{prop:bland}(c)). With Bland's rule, all three runs reach the right apex in
phase one (Proposition~\ref{prop:bland}).}
\label{fig:family}
\end{figure}
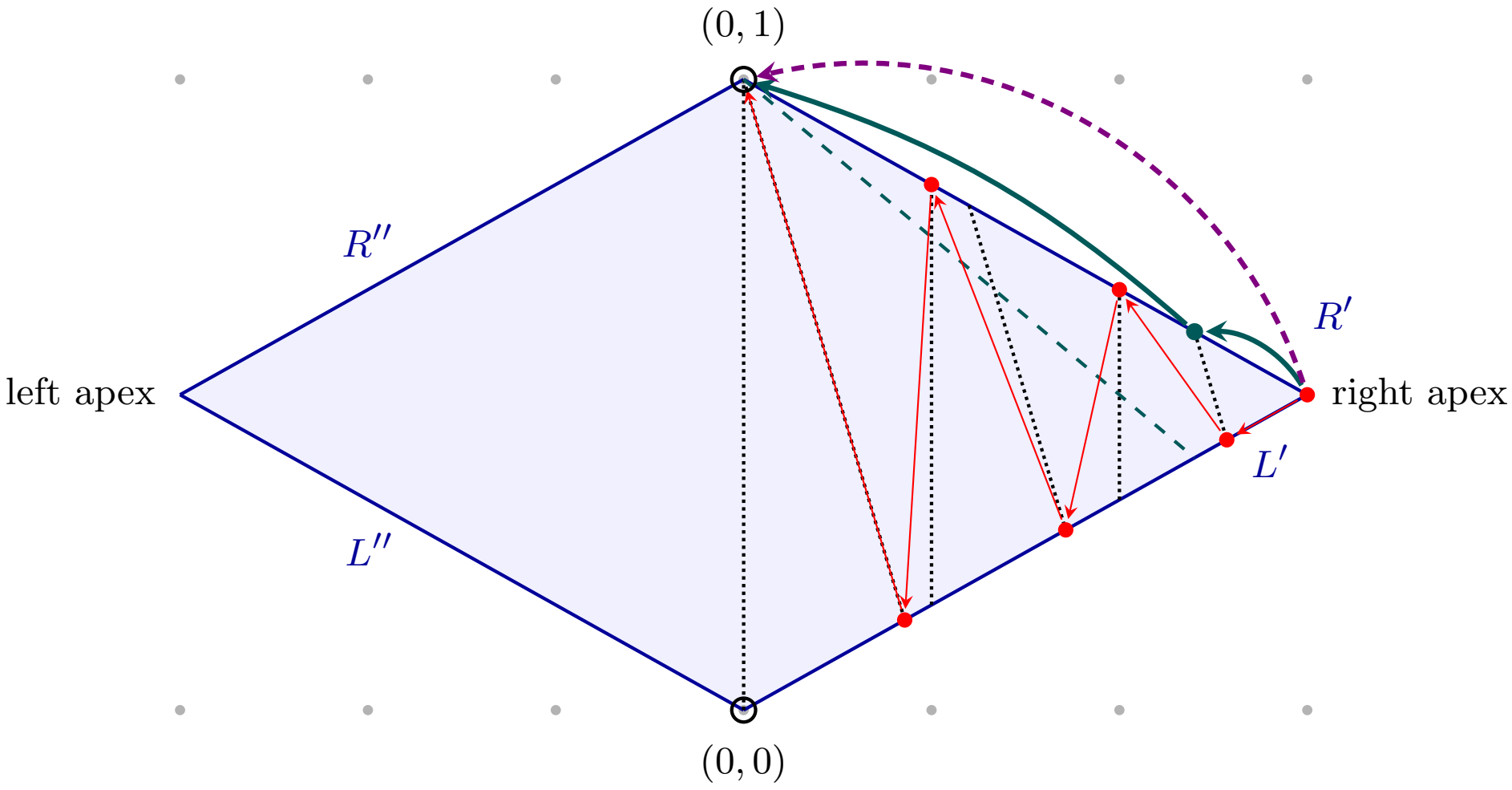

\begin{proof}
(a) For a polyhedron $Q$, let $Q'$ denote its Chv\'atal closure, and let $Q^{(\ell)}$ denote
the result of applying the closure $\ell$ times (see \cite[Ch.~23]{Schrijver}). In the
notation of Lemma~\ref{lem:cut}, $\tilde b=A_\beta(h^g+\rho)$, and $h^g+\rho\ge\mathbf{0}$. So
$y^{\top}\tilde b\le c_\beta^{\top}(h^g+\rho)=\bar y^{\top}\tilde b$ is valid for $Y_\ell\,$, and
the cut $y^{\top}\tilde b\le\fl{\bar y^{\top}\tilde b}$ is a Chv\'atal--Gomory cut of
$Y_\ell\,$. By induction, $Y_\ell\supseteq\D^{(\ell)}$. The closure is monotone, so
$\D^{(\ell)}\supseteq F^{(\ell)}$, and it commutes with unimodular maps, so
$F^{(\ell)}=U\bigl(\Delta_k^{(\ell)}\bigr)$. For a polytope in the plane $\{w=0\}$, the
closure is its closure within the plane: a Chv\'atal--Gomory cut $a^{\top}(u,v)+\lambda w\le
\fl{\delta}$ restricts to the cut $a^{\top}(u,v)\le\fl{\delta}$ of the plane, and every cut of
the plane arises with $\lambda=0$. So we work in the $(u,v)$-plane. For $j\ge1$, let $T_j$ be
Chv\'atal's triangle with vertices $(0,0)$, $(0,1)$, and $(j,\tfrac12)$. Then
$T_j'\supseteq T_{j-1}$ (see \cite[Ch.~23]{Schrijver}). Indeed, let $a\in\Z^2$, and let
$\delta$ be the maximum of $a^{\top}x$ over $T_j\,$, which is at least $\max\{0,a_2\}$. If
$a_1\le0$, then $a^{\top}(j-1,\tfrac12)\le\tfrac12a_2\le\max\{0,a_2\}\le\fl{\delta}$. If
$a_1\ge1$, then $a^{\top}(j-1,\tfrac12)=a^{\top}(j,\tfrac12)-a_1\le\delta-1<\fl{\delta}$. So
$(j-1,\tfrac12)\in T_j'$, and $T_j'$ also contains the integer points $(0,0)$ and $(0,1)$.
The same holds for the mirror image. The closure is monotone and convex, so
$\Delta_j'\supseteq\Delta_{j-1}\,$, and by induction $\Delta_k^{(\ell)}\supseteq\Delta_{k-\ell}$ for
$0\le\ell\le k$, where $\Delta_0$ is the segment from $(0,0)$ to $(0,1)$. Hence $Y_\ell$
contains the points $(k-\ell,\,k-\ell+\tfrac12,\,0)$ and
$(-(k-\ell),\,-(k-\ell)+\tfrac12,\,0)$ for $0\le\ell\le k$.

At every step, $\bar y$ is a lexicographic maximizer over $Y_\ell$ of the stack objectives
(Lemma~\ref{lem:lexmax}). The integer points of $F$ remain in $Y_\ell\,$, so $\bar y_3=0$,
and the entry $s_i\mathbf{e}_{\pi(i)}$ with $\pi(i)=3$ is constant on $Y_\ell\cap\{y_3=0\}$. Let $s\,y_j$ be the first
of the remaining entries, with $j\in\{1,2\}$. Then $\bar y$ maximizes $s\,y_j$ over
$Y_\ell\cap\{y_3=0\}$, and so $s\,\bar y_j\ge k-\ell$ if $j=1$, $\bar y_2\ge k-\ell+\tfrac12$
if $j=2$ and $s=1$, and $-\bar y_2\ge k-\ell-\tfrac12$ if $j=2$ and $s=-1$. The method stops
only when $\bar y$ is integral, that is, $\bar y\in\{(0,0,0),(0,1,0)\}$. In each of the three
cases, this requires $k-\ell\le\tfrac12$, hence $\ell\ge k$.

(b) An optimal basis of the first linear program gives a vertex $\bar y$ of $\D$ on $F$. If
$\bar y$ is integral, the method stops without a cut. Suppose that $\bar y$ is the right
apex. The constraints that are tight there are $L'$, $R'$, and $y_3\le0$, whose column is
$\mathbf{e}_3=b$. So the rows of $L'$ and $R'$ are fully degenerate. The stack value $v_0=0$ is
integral, $\bar y_1=k$, and $\bar y_2=k+\tfrac12$. From
\[
  \mathbf{e}_2=\tfrac{2k-1}{4k}\,L'+\tfrac{2k+1}{4k}\,R'
\]
we get that coordinate $2$ is not eligible. The method pushes $R'$, with value $2k$. The
row of $L'$ is still fully degenerate, and coordinate $2$ is still not eligible, so the
method pushes $L'$, with value $0$. Now $Z(\beta)=\emptyset$, and the method takes the vertex
cut from coordinate $2$. Here $\rho=0$, so the cut is $H:\ y_2\le k$.

The next point is a lexicographic maximizer of $(y_3\,,\ y^{\top}R',\ y^{\top}L')$ over
$Y_1=\D\cap H$. The first maximum is $0$. The points of $F$ on $R'$ are
$r(t)=(tk,\ 1+t(k-\tfrac12),\ 0)$ for $0\le t\le1$, and $H$ leaves those with
$t\le t_1=\tfrac{2k-2}{2k-1}$. So the second maximum is $2k$. On these points,
$L'^{\top}r(t)=2k(t-1)$, so the maximizer is unique, namely
$p=r(t_1)=\bigl(\tfrac{2k(k-1)}{2k-1},\,k,\,0\bigr)$. The constraints that are tight at $p$ are
$R'$, $H$, and $y_3\le0$, and the stack values are $\bigl(0,\,2k,\,-\tfrac{2k}{2k-1}\bigr)$.
The last one is fractional, because $k\ge2$, so the method adds the stack cut for $L'$. From
\[
  L'=-\tfrac{2k+1}{2k-1}\,R'+\tfrac{4k}{2k-1}\,H
\]
we get $\rho=(2,-2,0)^{\top}$, $\tilde b=L'+2R'-2H=(3-2k,\,2k-2,\,0)^{\top}$, and
$\tilde c=\fl{2k-\tfrac{2k}{2k-1}}=2k-2$. The cut is $C:\ (3-2k)y_1+(2k-2)y_2\le2k-2$. At
$r(t)$, the left side of $C$ minus its right side equals $t$. So $(0,1,0)$ is the only point
of $\D\cap H\cap C$ with $y_3=0$ that lies on $R'$, and it is the unique lexicographic
maximizer of the stack objectives. The method stops there, after two cuts.

Suppose finally that $\bar y$ is the left apex. The tight constraints there are $L''$,
$R''$, and $y_3\le0$, and $\bar y_2=-k+\tfrac12$ is the only fractional coordinate. From
$\mathbf{e}_2=-\tfrac{2k+1}{4k}L''-\tfrac{2k-1}{4k}R''$, coordinate $2$ is not eligible, and the method
pushes $R''$ and then $L''$. Write $\sigma(y)=:My$. The map $\sigma$ takes a constraint
$y^{\top}a\le\alpha$ to $(M^{\top}a)^{\top}y\le\alpha$, and $M^{\top}$ is unimodular, maps
$R'$ and $L'$ to $R''$ and $L''$, and maps $\mathbf{e}_2$ to $(-2,1,0)^{\top}$. Replacing $A_\beta$ and
$g$ by $M^{\top}A_\beta$ and $M^{\top}g$ leaves $A_\beta^{-1}g$ unchanged, hence also $\rho$,
the fractional parts, and the floors, and the new cut column is the image under $M^{\top}$ of
the old one. The vertex cut from coordinate $2$ has $\rho=(1,1,0)^{\top}$, so it is
$-2y_1+y_2\le\fl{2k-k+\tfrac12}=k$, the image of $H$. The coordinate $\mathbf{e}_2$ and its image
$(-2,1,0)^{\top}$ differ by $-2\mathbf{e}_1\,$, and $2\mathbf{e}_1=-(L''+R'')$, an integral combination of
basic columns, which does not change the cut of Lemma~\ref{lem:cut}. So from here on the
run is the image under $\sigma$ of the run above, and it stops at $\sigma(0,1,0)=(0,1,0)$ after
two cuts.

(c) As in (b), only an apex needs work. At the right apex, the tight constraints are $L'$,
$R'$, and $y_3\le0$, the rows of $L'$ and $R'$ are fully degenerate, and coordinate $2$ is the
only fractional one and is not eligible. The method pushes $L'$ or $R'$. Then one row is still
fully degenerate, and coordinate $2$ is still not eligible, so the method pushes again. The
set of lexicographic maximizers of the stack objectives is now the edge of $F$ on the pushed
constraint. It joins the apex to $(0,0,0)$ if $L'$ was pushed, and to $(0,1,0)$ if $R'$ was
pushed, and $y_2$ is largest at the apex. So the push of $\mathbf{e}_2$ is free, and the method pushes
$-\mathbf{e}_2\,$. The new optimal basis gives the other end of the edge, which is integral, and the
method stops. At the left apex, $y_2$ is smallest at the apex on both edges, so the method
pushes $\mathbf{e}_2$ and stops at the other end of the edge in the same way.
\end{proof}

With Bland's rule, we can follow both methods pivot by pivot.

\begin{proposition}\label{prop:bland}
Consider the example above, with $k\ge2$, under the following conventions. The entering
column is the column of least index with negative reduced cost. Phase one uses artificial
columns $\mathbf{e}_1\,,\mathbf{e}_2\,,\mathbf{e}_3$ of cost $1$, numbered in this order after the columns of $A$, and
deleted after phase one. Cut columns are numbered after the columns of $A$, in the order in
which they are added. Algorithm~\ref{alg:main} pushes
degenerate basic columns, by decreasing index.
\begin{enumerate}[label=(\alph*)]
\item Algorithm~\ref{alg:main}, with the primal simplex algorithm and Bland's rule, adds exactly
  two cuts and makes exactly five pivots.
\item The standard fixed stack $(b,\mathbf{e}_1\,,\mathbf{e}_2\,,\mathbf{e}_3)$, with the lexicographic primal simplex algorithm, and the first fractional stack value cut at each step, adds exactly $2k$ cuts and
  makes exactly $4k+1$ pivots.
\item Algorithm~\ref{alg:main}, with the pushes of Proposition~\ref{prop:family}(c), with
  the primal simplex algorithm and Bland's rule for the first linear program, and with the dual
  simplex algorithm after the push that is not free, adds no cut and makes exactly four pivots.
\end{enumerate}
\end{proposition}
\begin{proof}
\emph{Phase one.} Let $a_1\,,a_2\,,a_3$ denote the artificial columns. The right-hand side is
$b=\mathbf{e}_3\,$. For a phase-one basis with dual vector $\pi$, the reduced cost of $A_j$ is
$-\pi^{\top}A_j\,$. At $\{a_1\,,a_2\,,a_3\}$, $\pi=(1,1,1)$, and the reduced costs of the columns
of $A$ are $-1,-1,1,1,-1,1$. So $L'$ enters, and $a_1$ leaves, being the only row with a
positive entry. Then $\pi=(\tfrac{2k}{2k+1},1,1)$, and the reduced costs of $R'$, $L''$,
$R''$, $\mathbf{e}_3\,$, $-\mathbf{e}_3$ are $-\tfrac{4k}{2k+1}$, $\tfrac{4k}{2k+1}$, $0$, $-1$, $1$. So $R'$
enters. In the current basis, $R'=-\tfrac{2k-1}{2k+1}L'+\tfrac{4k}{2k+1}a_2\,$, so $a_2$
leaves. Then $\pi=(0,0,1)$, $\mathbf{e}_3$ enters, and $a_3$ leaves. At each of these pivots exactly
one row has a positive entry, so the ratio test needs no tie-breaking, and both methods
follow this path. Phase one ends with value $0$ at the basis $\{L',R',\mathbf{e}_3\}$, whose point is
the right apex. The reduced costs there of $L''$, $R''$, and $-\mathbf{e}_3$ are $2k$, $2k$, and $1$,
so the basis is optimal, and phase two makes no pivot. Phase one makes three pivots.

(a) The method follows the proof of Proposition~\ref{prop:family}(b): $R'$ has the larger
index, so it is pushed first. Both pushes are free, so they cost no pivot. After the cut $H$,
the only column with negative reduced cost is $H$, with reduced cost $-\tfrac12$. With the
stack $(b,R',L')$, the rows of $A_\beta^{-1}[b,R',L']$ for $L'$, $R'$, and $\mathbf{e}_3$ are
$(0,0,1)$, $(0,1,0)$, and $(1,0,0)$, and $A_\beta^{-1}H=(\tfrac{2k-1}{4k},\tfrac{2k+1}{4k},0)$.
The ratio for $L'$ is lexicographically smaller, so $L'$ leaves, and one pivot reaches
$p$. There the reduced costs of $L'$, $L''$, $R''$, and $-\mathbf{e}_3$ are $\tfrac{2k}{2k-1}$, $2k$,
$2k-\tfrac{2k}{2k-1}$, and $1$, so $p$ is optimal. After the cut $C$, the only column with
negative reduced cost is $C$. The rows of $A_\beta^{-1}[b,R',L']$ for $R'$, $H$, and $\mathbf{e}_3$
are $\bigl(0,1,-\tfrac{2k+1}{2k-1}\bigr)$, $\bigl(0,0,\tfrac{4k}{2k-1}\bigr)$, and $(1,0,0)$, and
$A_\beta^{-1}C=\bigl(\tfrac{2k-3}{2k-1},\tfrac{2}{2k-1},0\bigr)$, whose first two entries are
positive. The ratio for $H$ is lexicographically smaller, so $H$ leaves, and one pivot reaches
the basis $\{R',C,\mathbf{e}_3\}$, whose point is $(0,1,0)$. There the reduced costs of $L'$, $L''$,
$R''$, $H$, and $-\mathbf{e}_3$ are $2k$, $2k$, $0$, $k-1$, and $1$, so the basis is optimal. The run
makes $3+1+1=5$ pivots.

(b) From here on, column $\mathbf{e}_3$ stays basic and $\bar y_3=0$. We write a basis as the pair of
its other two columns and $\bar y$ as $(\bar y_1\,,\bar y_2)$. The cuts will be
$V_t:\ y_1\le t$ and $H_t:\ y_2\le t$. The reduced cost of a column is the slack of its
constraint at $\bar y$, so the entering column is the violated constraint of least index.
With the complete stack, the lexicographic ratio test has no ties
(\S\ref{sec:discussion}), so the leaving column is the only one whose removal leaves a
lexicographically feasible basis; $\mathbf{e}_3$ never leaves, because every entering column has third
entry $0$. For a basis with columns $(p_1\,,p_2\,,0)^{\top}$ and $(q_1\,,q_2\,,0)^{\top}$, and with
$\delta=p_1q_2-q_1p_2\,$, lexicographic feasibility means that $(q_2\,,-q_1)/\delta$ and
$(-p_2\,,p_1)/\delta$ are lexicographically positive. The following table shows that this holds
for the bases that occur and fails for the alternatives.
\begin{center}\small
\begin{tabular}{@{}lll@{}}
\toprule
basis & $\delta$ & $(q_2\,,-q_1)$,\ $(-p_2\,,p_1)$ \\
\midrule
$(L',R')$ & $4k$ & $(2k,2k-1)$,\ $(2k,2k+1)$ \\
$(L',H_t)$ & $2k+1$ & $(1,0)$,\ $(2k,2k+1)$ \\
$(V_s\,,H_t)$ & $1$ & $(1,0)$,\ $(0,1)$ \\
$(V_s\,,R')$ & $2k$ & $(2k,2k-1)$,\ $(0,1)$ \\
\midrule
$(H_t\,,R')$ & $2k-1$ & $(2k,2k-1)$,\ $(-1,0)$ \\
$(L',V_s)$ & $2k$ & $(0,-1)$,\ $(2k,2k+1)$ \\
\bottomrule
\end{tabular}
\end{center}
In every pivot below in which a cut column enters, there are two candidates for leaving,
which give one basis from the upper part of the table and one from the lower part. In the
pivots in which $R'$ or $L'$ enters, only one row has a positive entry.

The stack values after $y_3$ are $\bar y_1$ and $\bar y_2\,$, so the method cuts from $\mathbf{e}_1$ if
$\bar y_1$ is fractional, and from $\mathbf{e}_2$ otherwise. In each case below, $A_\beta^{-1}\mathbf{e}_j$ has
both entries in $(0,1)$, so $\rho=0$, and the cut is $y_j\le\fl{\bar y_j}$. At the right
apex, the cut is $H_k\,$, it is the only violated constraint, and $(L',H_k)$ is reached in one
pivot. For $1\le t\le k$, let $Q_t:=\bigl(t-\tfrac{t}{2k+1},\,t\bigr)$ be the point of $(L',H_t)$, and
for $2\le t\le k$, let $P_t:=\bigl(t-1,\,t-\tfrac{t-1}{2k}\bigr)$ be the point of $(V_{t-1}\,,R')$.
The run is as follows.
\begin{enumerate}[label=(\arabic*)]
\item At $Q_t\,$, $\bar y_1$ is fractional with floor $t-1$, and the cut is $V_{t-1}\,$. It
  enters, and $L'$ leaves, which gives $(V_{t-1}\,,H_t)$, with $\bar y=(t-1,t)$. If $t=1$, then
  $\bar y=(0,1)$, nothing is violated, and the method stops. If $t\ge2$, only $R'$ is
  violated. It enters, $H_t$ leaves, and $P_t$ is reached, which is optimal. This takes two
  pivots.
\item At $P_t\,$, $\bar y_2$ is fractional with floor $t-1$, and the cut is $H_{t-1}\,$. It
  enters, and $R'$ leaves, which gives $(V_{t-1}\,,H_{t-1})$, with $\bar y=(t-1,t-1)$. Only $L'$ is
  violated. It enters, $V_{t-1}$ leaves, and $Q_{t-1}$ is reached, which is optimal. This takes
  two pivots.
\end{enumerate}
The following table gives the left-hand sides of the four original constraints at these
points, for $1\le t\le k$ in the first two rows and $2\le t\le k$ in the last two; their
right-hand sides are $0$, $2k$, $0$, and $2k$.
\begin{center}\small
\begin{tabular}{@{}lllll@{}}
\toprule
point & $L'$ & $R'$ & $L''$ & $R''$ \\
\midrule
$Q_t$ & $0$ & $\tfrac{4kt}{2k+1}$ & $-\tfrac{4kt}{2k+1}$ & $0$ \\[2pt]
$(t-1,t)$ & $t-2k-1$ & $2k+t-1$ & $1-2k-t$ & $2k+1-t$ \\[2pt]
$P_t$ & $2t-2k-2$ & $2k$ & $-2k$ & $2k+2-2t$ \\[2pt]
$(t-1,t-1)$ & $t-1$ & $t-1$ & $1-t$ & $1-t$ \\
\bottomrule
\end{tabular}
\end{center}
With $1\le t\le k$, these give exactly the violations stated: $\tfrac{4kt}{2k+1}\le2k$ because
$2t\le2k+1$; $2k+t-1>2k$ exactly when $t\ge2$; and $t-1>0$ exactly when $t\ge2$. The cuts
present at $Q_t$ are $H_s$ and $V_s$ with $s\ge t$. They hold at $Q_t\,$, at $P_t\,$, and at the
intermediate points $(t-1,t)$ and $(t-1,t-1)$, because all four have $\bar y_1<t$ and
$\bar y_2\le t$. The cut $V_{t-1}$ is added at $Q_t$ and holds with equality at the next three
points, and $H_{t-1}$ is added at $P_t$ and holds with equality at $(t-1,t-1)$.

So steps (1) and (2) alternate for $t=k,k-1,\dots,2$, and step (1) for $t=1$ ends the run.
The cuts are $H_k\,$, then $V_{t-1}$ and $H_{t-1}$ for $t=k,\dots,2$, then $V_0\,$, which makes
$1+2(k-1)+1=2k$ cuts. The pivots number $3$ in phase one, $1$ for $H_k\,$, $4(k-1)$ in steps
(1) and (2) for $t\ge2$, and $1$ for $V_0\,$, which makes $4k+1$.

(c) At the right apex, the method pushes $R'$, which is free, and then $-\mathbf{e}_2\,$, as in the
proof of Proposition~\ref{prop:family}(c). The basis $\{L',R',\mathbf{e}_3\}$ stays dual feasible. With
the stack $(b,R',-\mathbf{e}_2)$, its rows for $L'$, $R'$, and $\mathbf{e}_3$ are $(0,0,-\tfrac{2k-1}{4k})$,
$(0,1,-\tfrac{2k+1}{4k})$, and $(1,0,0)$, so the row of $L'$ is the only one that is
lexicographically negative, and $L'$ leaves. The columns of $L''$, $R''$, and $-\mathbf{e}_3$ are
$-R'$, $-L'$, and $-\mathbf{e}_3\,$, so their entries in the row of $L'$ are $0$, $-1$, and $0$. Hence
$R''$ is the only candidate in the dual ratio test, and it enters. The new basis
$\{R'',R',\mathbf{e}_3\}$ is dual feasible, and its rows for $R''$ and $R'$ are $(0,0,\tfrac{2k-1}{4k})$
and $(0,1,-\tfrac{2k+1}{4k})$, which are lexicographically positive. So it is optimal. Its
point is $(0,1,0)$, and the method stops. The run makes $3+1=4$ pivots.
\end{proof}

This family illustrates three points.
\begin{enumerate}[label=(\alph*)]
\item \emph{Selection and anti-cycling are separate jobs.} The first linear program has a
  whole quadrilateral of optimal points. Every fixed order of the coordinates, each maximized or
  minimized,
  selects one of the two apices, and the method must then cut $F$ down to one of its two
  integer points. That is an integer program of its own, and it has nothing to do with the
  objective $y_3\,$.
\item \emph{A local order is better aligned with the face.} From an apex, the adaptive stack pushes the two degenerate tight constraints, at no cost. Minimizing the slack of the edge
  through $(0,1,0)$ keeps the method on that edge, which the second cut reduces to the
  point $(0,1,0)$ (Proposition~\ref{prop:family}(b)). A standard push after the first
  tight constraint, with the sign that is not free, moves the method to the integral end of
  that edge with no cut at all (Proposition~\ref{prop:family}(c)).
\item \emph{Size of the perturbation.} With the pushes of
  Proposition~\ref{prop:family}(b) and~(c), the stack has at most three
  right-hand-side columns, all from the current vertex.
\end{enumerate}
We note that the family concerns orders of the coordinates, which is what standard fixed stacks use.
For a single example, some fixed order of other integral vectors can of course do well: here, putting
$y_2-y_1$ first selects $(0,1,0)$ at once.

\section{The mixed-integer case}\label{sec:mixed}

We now allow any nonempty $\mathcal{I}\subseteq\{1,\dots,m\}$ in \ref{eq:DI}\,. In
\cite{LeeWiegele}, Lee and Wiegele carry the column generation of \cite{HeLee} over to this
mixed-integer program. Its relaxation is again $\D$, and the dual of the relaxation is
again \ref{eq:P}. In this section, we show that, apart from the stopping rule, the adaptive
method carries over with two changes: (i) cuts are GMI columns, strengthened in the positions
of integer slacks, and (ii) the stack objectives are restricted to integral vectors supported
on $\mathcal{I}$. The method is finite for every choice of the strengthening
(Theorem~\ref{thm:mixed}).

On the examples of \S\ref{sec:example}, with all variables integer, the comparison of
that section survives. The adaptive stack adds at most three cuts when it pushes tight
constraints and uses the strengthened cuts, and none with the pushes of
Proposition~\ref{prop:family}(c) (Proposition~\ref{prop:mixedfamily}). For every standard fixed stack, with stack cuts only, the method adds at least $k/3$ GMI cuts,
that is, cuts without the strengthening, and at least $\fl{\log_2(k+6)}-2$ cuts with it
(Proposition~\ref{prop:mixedfixed}). With Bland's rule, the adaptive stack adds three cuts
and makes six pivots, or adds no cut and makes four pivots, while the standard fixed (Gomory) stack
$(b,\mathbf{e}_1\,,\mathbf{e}_2\,,\mathbf{e}_3)$ without the strengthening adds $2k$ cuts and makes $4k+1$ pivots
(Proposition~\ref{prop:mixedbland}).

\begin{assumption}\label{ass:mixed}
$A\in\R^{m\times n}$ has full row rank, $c\in\R^n$, the region $\D$ is nonempty and bounded,
and $b\in\Z^m$ with $b_i=0$ for every $i\notin\mathcal{I}$.
\end{assumption}

We call $g\in\Z^m$ \emph{$\mathcal{I}$-integral} if $g_i=0$ for every $i\notin\mathcal{I}$. Then $y^{\top}g\in\Z$
for every feasible $y$ of \ref{eq:DI}\,. The assumption asks that $b$ be $\mathcal{I}$-integral, so that
the objective value is an integer at feasible points. Lee and Wiegele instead assume that
$b$ is integral and that the optimal value is an integer, which Assumption~\ref{ass:mixed}
guarantees, and use the variable $y_0$ of \cite{HeLee} (Remark~\ref{rem:objective}). Under their
assumption, that device can be used here as well, with $y_0$ also bounded below, so that the
region stays bounded. We emphasize that integrality of $A$ and $c$ is not assumed. It is not preserved by the
cut columns of Lemma~\ref{lem:gmi} as derived, although rescaling them, as in (ii) below,
restores it when $A$ and $c$ are integral; the arguments here need neither. The arguments of \S\S\ref{sec:lp}
and~\ref{sec:finite} use integrality of the data only through Lemma~\ref{lem:cut}, which is
replaced below; everything else there holds for real data (Remark~\ref{rem:real}).

\begin{lemma}[Gomory mixed-integer column]\label{lem:gmi}
Let $\beta$ be a basis, let $g$ be $\mathcal{I}$-integral with $\bar y^{\top}g\notin\Z$, and let
$f:=\fr{\bar y^{\top}g}$ and $h:=A_\beta^{-1}g$. Let $K$ be a set of positions $k$ for which
$A_{\beta_k}$ is $\mathcal{I}$-integral and $c_{\beta_k}\in\Z$. For $k\in K$, put $f_k:=\fr{h_k}$
and
\[
  \gamma_k:=\begin{cases}(1-f)\,f_k\,, & f_k\le f,\\ f\,(1-f_k), & f_k>f,\end{cases}
  \qquad\text{and for }k\notin K,\qquad
  \gamma_k:=\begin{cases}(1-f)\,h_k\,, & h_k\ge0,\\ f\,|h_k|, & h_k<0.\end{cases}
\]
Let $\tilde b:=A_\beta\gamma$ and $\tilde c:=c_\beta^{\top}\gamma-f(1-f)$. Then $y^{\top}\tilde b\le\tilde c$
holds for every feasible $y$ of \ref{eq:DI}\,, and it is violated by $\bar y$. As an inequality
on $y$, it is equivalent to
\begin{equation}\label{eq:gmi}
  \sum_{k=1}^m\gamma_k\,s_{\beta_k}(y)\ \ge\ f(1-f).
\end{equation}
The new column has reduced cost $\tilde c-\bar y^{\top}\tilde b=-f(1-f)<0$. If $K=\emptyset$, then
$\tilde b=A_\beta\rho+(1-f)\,g$ and $\tilde c=c_\beta^{\top}\rho+(1-f)\fl{\bar y^{\top}g}$, where
$\rho:=\max\{0,-h\}$, taken componentwise.
\end{lemma}
\begin{proof}
Because $y^{\top}A_\beta\gamma=c_\beta^{\top}\gamma-s_\beta(y)^{\top}\gamma$, we have
$\tilde c-y^{\top}\tilde b=-f(1-f)+\sum_k\gamma_k\,s_{\beta_k}(y)$. This gives the equivalence
with \eqref{eq:gmi}, and, at $y=\bar y$, the reduced cost. In particular, $\bar y$ violates the
inequality. If $K=\emptyset$, then $\gamma=\rho+(1-f)h$, and the stated form of the column
follows from $A_\beta h=g$ and $c_\beta^{\top}h=\bar y^{\top}g$.

For validity, let $y$ be feasible for \ref{eq:DI}\,, and write $\lambda_k:=s_{\beta_k}(y)\ge0$. For
$k\in K$, $\lambda_k$ is an integer. Let $K_1:=\{k\in K: f_k\le f\}$ and $K_2:=K\setminus K_1\,$. By
\eqref{eq:ident}, $y^{\top}g=\bar y^{\top}g-\sum_kh_k\lambda_k\,$, so
\[
  N:=y^{\top}g+\sum_{k\in K_1}\fl{h_k}\lambda_k+\sum_{k\in K_2}\lceil h_k\rceil\lambda_k
   =\bar y^{\top}g-\sum_k\mu_k\lambda_k
\]
is an integer, where $\mu_k:=f_k$ for $k\in K_1\,$, $\mu_k:=f_k-1$ for $k\in K_2\,$, and
$\mu_k:=h_k$ for $k\notin K$. If $N\le\fl{\bar y^{\top}g}$, then $\sum_k\mu_k\lambda_k\ge f$, and
because $\gamma_k\ge(1-f)\mu_k$ for every $k$, we get $\sum_k\gamma_k\lambda_k\ge(1-f)f$.
Otherwise, $N\ge\fl{\bar y^{\top}g}+1$, so $-\sum_k\mu_k\lambda_k\ge1-f$, and because
$\gamma_k\ge-f\mu_k$ for every $k$, we get $\sum_k\gamma_k\lambda_k\ge f(1-f)$.
\end{proof}

We note that for $g=\mathbf{e}_i\,$, \eqref{eq:gmi} is the classical Gomory mixed-integer cut (see \cite{GomoryMixed}, and \cite{CCZ}, for example) for the
row $y_i=\bar y_i-\sum_kh_ks_{\beta_k}(y)$, with integer variables $s_{\beta_k}$ for $k\in K$ and
continuous nonnegative variables $s_{\beta_k}$ for $k\notin K$, multiplied by $f(1-f)$. Taking
$K$ larger gives coefficients $\gamma_k$ that are no larger, hence a cut that is at least as
strong. Integrality of the
other integer variables is not used, and integrality of the data is not needed. Two
properties of the coefficients are used below: if $h_k=0$, then $\gamma_k=0$; and if
$h_k\ge0$, then $\gamma_k\le(1-f)h_k\,$, because $f_k\le h_k$ and, when $f_k>f$,
$f(1-f_k)<(1-f)f_k\,$.

\begin{remark}[Integrality of the data in Lee and Wiegele's derivation]\label{rem:lw}
Up to the choice of $\rho$ discussed below, the cut of \cite{LeeWiegele} is the column of
Lemma~\ref{lem:gmi} for $g=\mathbf{e}_i$ and $K=\emptyset$, derived from two valid inequalities for $\D$ and a two-dimensional picture. Lee and Wiegele
require
$\rho\in\Z^m$, in addition to $\rho\ge\mathbf{0}$ and $\rho\ge-h$, and they assume that $A$ is integral, so
that $\alpha_i\rho\in\Z$ for the $i$-th row $\alpha_i$ of $A_\beta\,$. This drives the case
analysis behind their figures. But the $i$-th entry of the new column is
$\alpha_i\rho+1-f\notin\Z$, so, after the first cut, the data need not be integral unless
the new column is rescaled. The proof of
Lemma~\ref{lem:gmi} shows that neither assumption is needed: validity is a disjunction on
$y^{\top}g$, as in their own validity proof, and uses only $\rho\ge\mathbf{0}$ and $\rho\ge-h$. Their
dominance argument shows that the smallest admissible $\rho$ gives the strongest cut. Without
the integrality requirement, this is $\rho=\max\{0,-h\}$, which yields exactly the
Gomory mixed-integer cut, while the rounded choice $\rho=\max\{0,-\fl{h}\}$ is weaker in
general. For this choice of $\rho$, the conclusion of their first-pivot analysis is the case
$r=1$, $g_1=\mathbf{e}_i\,$, of Lemma~\ref{lem:mixedcuts}(a) below, which needs no integral
data.
\end{remark}

The method is Algorithm~\ref{alg:main} with the following changes.
\begin{enumerate}[label=(\roman*)]
\item The algorithm returns $\bar y$ as soon as $\bar y_i\in\Z$ for every $i\in\mathcal{I}$.
\item Stack cuts and vertex cuts add the column of Lemma~\ref{lem:gmi}, with any choice of $K$,
  for example the set of all positions allowed there. A positive multiple of a column and its
  cost defines the same constraint, so a cut column may be stored, together with its cost, as
  the smallest positive multiple for which both are integral. We call this storing cut
  columns as their smallest integral multiples. It lets more positions belong to $K$. Vertex cuts are
  taken from eligible coordinates $i\in\mathcal{I}$.
\item Only $\mathcal{I}$-integral vectors $g\notin\operatorname{span}\G$ are pushed, for
  example $g=\pm \mathbf{e}_i$ for a coordinate $i\in\mathcal{I}$ with $\bar y_i\notin\Z$ that is not
  eligible. As $g_0=b$ is $\mathcal{I}$-integral, every stack vector is, and
  $|\G|\le|\mathcal{I}|+1$. In line~10 of Algorithm~\ref{alg:main}, ``no coordinate is
  eligible'' refers to the coordinates $i\in\mathcal{I}$ with $\bar y_i\notin\Z$, and the
  optional condition reads $\operatorname{span}\G\not\supseteq\{\mathbf{e}_i:i\in\mathcal{I}\}$.
\end{enumerate}
If $i$ is not eligible, then
$\mathbf{e}_i\notin\operatorname{span}\G$, because every $g_p$ has
$(A_\beta^{-1}g_p)_k=R_{k,p}=0$ for $k\in Z(\beta)$. So a push is always available when
it is needed. The push of $\mathbf{e}_i$ is free exactly when the entries $(A_\beta^{-1})_{k,i}$ with
$k\in Z(\beta)$ are nonnegative, and of $-\mathbf{e}_i$ when they are nonpositive
(Lemma~\ref{lem:pushpop}(c)). Otherwise, an optimal-basis LP algorithm finds a new optimal
basis, and Lemma~\ref{lem:mono} still shows that the push changes no stack value. The
degenerate basic columns $A_{\beta_k}$ are no longer always available as pushes, because
they need not be $\mathcal{I}$-integral.

Lemma~\ref{lem:mono} holds as is, and the other two lemmas of
\S\ref{sec:finite} become the following.

\begin{lemma}\label{lem:mixedcuts}
\leavevmode
\begin{enumerate}[label=(\alph*)]
\item If step $t$ adds the stack cut for $g_r\,$, and $v^{t+1}_p=v^t_p$ for all $p<r$, then
  $v^{t+1}_r\le\fl{v^t_r}$.
\item If step $t$ adds a vertex cut, then $\varphi_{\G^t}(\bar y^{t+1})\lexl v^t$.
\end{enumerate}
\end{lemma}
\begin{proof}
Let $\beta$ be the basis at step $t$, let $\hat y:=\bar y^{t+1}$, and let $h$, $\gamma$, and
$f$ be as in Lemma~\ref{lem:gmi} for the cut added at step $t$.

(a) As in the proof of Lemma~\ref{lem:level}, $s_{\beta_k}(\hat y)=0$ for every row $k$ with
a nonzero entry among its first $r$ entries, and $h_k=R_{k,r}\ge0$ for every other row. On
those rows $\gamma_k\le(1-f)h_k\,$, so \eqref{eq:gmi} gives
$(1-f)\sum_kh_ks_{\beta_k}(\hat y)\ge f(1-f)$, that is, $\sum_kh_ks_{\beta_k}(\hat y)\ge f$, and \eqref{eq:ident} gives
$\hat y^{\top}g_r\le v^t_r-f=\fl{v^t_r}$.

(b) By Lemma~\ref{lem:lexmax}, $\varphi_\G(\hat y)\lexle v^t$ for $\G=\G^t$. Suppose
$\varphi_\G(\hat y)=v^t$. Then, by the same lemma,
$s_{\beta_k}(\hat y)=0$ for every $k\notin Z(\beta)$. For $k\in Z(\beta)$,
$h_k=0$ by eligibility, so $\gamma_k=0$. Hence the left side of
\eqref{eq:gmi} vanishes at $\hat y$, and $\hat y$ violates the cut, a contradiction.
\end{proof}

\begin{theorem}\label{thm:mixed}
Under Assumption~\ref{ass:mixed}, the method terminates after finitely many steps and
pivots. It returns an optimal solution of \ref{eq:DI}\,, or correctly reports that
\ref{eq:DI} is infeasible. This holds for every optimal-basis LP algorithm, for every choice
of the pushed vectors allowed by (iii), and for every choice of the sets $K$ in (ii).
\end{theorem}
\begin{proof}
Every cut is valid for \ref{eq:DI}\,, by Lemma~\ref{lem:gmi}. A point $\bar y\in Y_\ell$ with
$\bar y_i\in\Z$ for all $i\in\mathcal{I}$ is feasible for \ref{eq:DI} and maximizes $y^{\top}b$ over
$Y_\ell\,$, which contains every feasible solution of \ref{eq:DI}\,. Finiteness is the proof of
Theorem~\ref{thm:main}, with Lemma~\ref{lem:mixedcuts} in place of Lemmas~\ref{lem:level}
and~\ref{lem:face}, with ``$\bar y$ is fractional'' read as ``$\bar y_i\notin\Z$ for some
$i\in\mathcal{I}$'', and with the bound $|\G|\le|\mathcal{I}|+1$, which makes $(C_{|\mathcal{I}|+1})$ impossible. The
stack objectives are $\mathcal{I}$-integral, so Lemma~\ref{lem:gmi} applies to every stack
cut.
\end{proof}

Proposition~\ref{prop:variants} carries over, with the same proof: in (a) the further
columns need not be integral, for example columns of Lemma~\ref{lem:gmi}, and
in (c) Lemma~\ref{lem:mixedcuts}(a) takes the place of Lemma~\ref{lem:level}.

\begin{remark}[Real data]\label{rem:real}
The arguments of this section, like those of \S\ref{sec:lp}, need $A$ and $c$ only to be
real: besides the order and the boundedness of $\D$, they use only the integrality of $y^{\top}g$ at feasible points for $\mathcal{I}$-integral $g$, and
the integrality of the slacks indexed by $K$. In particular, with $\mathcal{I}=\{1,\dots,m\}$, GMI
columns give a finite method for pure-integer programs with real $A$ and $c$, a case that
the Gomory fractional cut of Lemma~\ref{lem:cut}, which needs integral data, does not cover.
Boundedness keeps us clear of the pathologies of real data: with $\D$ bounded, an optimal
solution exists and the convex hull of the feasible points is a polytope, even with
irrational data, whereas over an unbounded region, a mixed-integer program whose objective is
bounded need not have an optimal solution (see \cite{Meyer}).
\end{remark}

Because only $\mathcal{I}$-integral objectives enter the stack, the continuous coordinates never take part
in the lexicographic order. This is the adaptive counterpart of the classical requirement
that, in Gomory's mixed-integer algorithm \cite{GomoryMixed}, the objective and the integer variables come
first in the lexicographic order. In the pure case $\mathcal{I}=\{1,\dots,m\}$, the method of this
section uses GMI columns in place of Gomory fractional columns.

We now return to the family of \S\ref{sec:example}, with all variables integer.

\begin{proposition}\label{prop:mixedfamily}
Consider the example of \S\ref{sec:example}, with $k\ge2$ and $\mathcal{I}=\{1,2,3\}$.
The following hold for the method of this section, with every optimal-basis LP algorithm.
\begin{enumerate}[label=(\alph*)]
\item If it takes $K$ to be the set of all positions allowed in Lemma~\ref{lem:gmi}, stores
  cut columns as their smallest integral multiples, and pushes degenerate basic columns, in
  either order, then it adds at most three cuts.
\item If it pushes a degenerate basic column and then the one of $\mathbf{e}_2$ and $-\mathbf{e}_2$ whose
  push is not free, then it adds no cut, whatever sets $K$ it would use.
\end{enumerate}
\end{proposition}
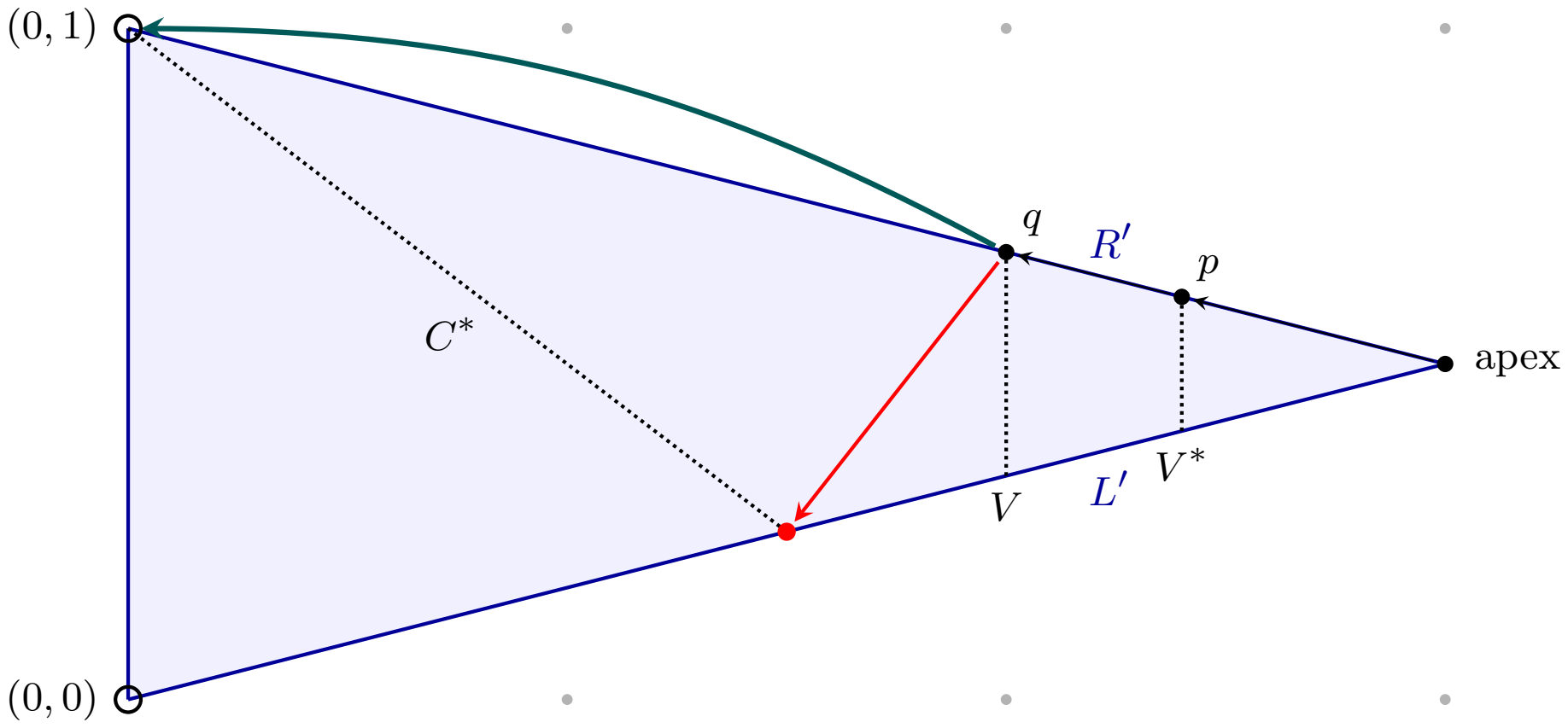
\begin{figure}[ht]
\centering
\begin{tikzpicture}[x=3.4cm,y=5.2cm,font=\small,>=stealth]
  \fill[blue!6] (0,0) -- (3,0.5) -- (0,1) -- cycle;
  \foreach \x in {1,2,3} \foreach \y in {0,1} \fill[gray!60] (\x,\y) circle (1.2pt);
  \draw[thick,blue!60!black] (0,0) -- (3,0.5) node[pos=0.72,below right=-1pt] {$L'$};
  \draw[thick,blue!60!black] (0,1) -- (3,0.5) node[pos=0.72,above right=-1pt] {$R'$};
  \draw[thick,blue!60!black] (0,0) -- (0,1);
  \draw[thick,densely dotted] (2.4,0.4) -- (2.4,0.6) node[pos=0,below] {$V^*$};
  \draw[thick,densely dotted] (2,1/3) -- (2,2/3) node[pos=0,below] {$V$};
  \draw[thick,densely dotted] (0,1) -- (1.5,0.25) node[pos=0.55,below left=-1pt] {$C^*$};
  \foreach \a/\b/\c/\d in {3/0.5/2.4/0.6, 2.4/0.6/2/{2/3}}
    \draw[black,->,shorten >=2.6pt,shorten <=2.6pt] (\a,\b) -- (\c,\d);
  \draw[teal!70!black,very thick,->,shorten >=2.8pt,shorten <=2.8pt] (2,2/3) to[bend right=14] (0,1);
  \draw[red,thick,->,shorten >=2.8pt,shorten <=2.8pt] (2,2/3) -- (1.5,0.25);
  \foreach \x/\y in {3/0.5, 2.4/0.6, 2/{2/3}} \fill (\x,\y) circle (1.8pt);
  \fill[red] (1.5,0.25) circle (2pt);
  \draw[thick] (0,1) circle (2.8pt);
  \draw[thick] (0,0) circle (2.8pt);
  \node[right] at (3.03,0.5) {apex};
  \node[above right] at (2.4,0.6) {$p$};
  \node[above right] at (2,2/3) {$q$};
  \node[left] at (-0.03,1) {$(0,1)$};
  \node[left] at (-0.03,0) {$(0,0)$};
\end{tikzpicture}
\caption{The right half of the face $F$ for $k=3$, in the coordinates $(u,v)=(y_1\,,y_2-y_1)$,
with the three strengthened cuts $V^*$, $V$, and $C^*$ of the proof of
Proposition~\ref{prop:mixedfamily}(a). The adaptive stack and the standard fixed (Gomory) stack
$(b,\mathbf{e}_1\,,\mathbf{e}_2\,,\mathbf{e}_3)$ add the same three cuts and visit the apex, $p$, and $q$. After the third
cut, the adaptive stack, which maximizes the value of $R'$ first, is at $(0,1)$ and stops
(green). The standard fixed stack, which maximizes $y_1$ first, is at the red point, where
$y_1=2k(k-1)/(3k-1)$, and continues.}
\label{fig:mixedfamily}
\end{figure}

\begin{proof}
(a) All columns that occur are integral with integral costs, so $K$ contains every position. As
in the proof of Proposition~\ref{prop:family}(b), the first linear program gives $(0,0,0)$,
$(0,1,0)$, or an apex, and only an apex needs work. Suppose first that it is the right apex,
and that $R'$ is pushed first. Every point below other than $(0,1,0)$ has exactly three tight
constraints, so the bases there are determined.

At the apex, the method pushes $R'$ and $L'$ and takes the vertex cut from coordinate $2$,
as before. Now $f=\tfrac12$, and $h=(\tfrac{2k-1}{4k},\tfrac{2k+1}{4k},0)$ has its first two
entries on opposite sides of $\tfrac12$, so $\gamma=\tfrac{2k-1}{8k}(1,1,0)$. Because
$L'+R'=(2,0,0)$, the cut is $V^*:\ (2k-1)y_1\le2k(k-1)$. As in the proof of
Proposition~\ref{prop:family}(b), the next point is the unique lexicographic maximizer of
$(y_3\,,y^{\top}R',y^{\top}L')$, which lies on $R'$; this time $V^*$ cuts $R'$ at the same point
$p=\bigl(\tfrac{2k(k-1)}{2k-1},k,0\bigr)$ as $H$ did. The tight constraints there are $V^*$, $R'$,
and $y_3\le0$, and the stack value of $L'$ is $-\tfrac{2k}{2k-1}$, so $f=\tfrac{2k-2}{2k-1}$. From
$L'=\tfrac{2}{2k-1}V^*-R'$, we get $h=(\tfrac2{2k-1},-1,0)$. The first entry has $f_1\le f$,
because $k\ge2$, and the second is an integer. So $\gamma=(\tfrac{2}{(2k-1)^2},0,0)$, and
\eqref{eq:gmi} reads $s_{V^*}(y)\ge k-1$, that is, $V:\ y_1\le k-1$. The next point is the point
of $R'$ with $y_1=k-1$, namely $q=\bigl(k-1,\,k-\tfrac12+\tfrac1{2k},\,0\bigr)$, where the tight
constraints are $V$, $R'$, and $y_3\le0$. Its stack values $(0,2k,-2)$ are integral, no row is
fully degenerate, and the only fractional coordinate is $\bar y_2\,$, with $f=\tfrac{k+1}{2k}$.
From $\mathbf{e}_2=\tfrac{2k-1}{2k}V+\tfrac1{2k}R'$, we get $\gamma=\bigl(\tfrac{k+1}{4k^2},\tfrac{k-1}{4k^2},0\bigr)$
(for $k=2$ the two cases of the definition agree), and \eqref{eq:gmi} reads
\[
  (k+1)\,s_V(y)+(k-1)\,s_{R'}(y)\ge(k+1)(k-1),\quad\text{that is,}\quad
  C^*:\ -(k-2)\,y_1+(k-1)\,y_2\le k-1.
\]
At $r(t)$, the left side of $C^*$ minus its right side equals $\tfrac{k+1}2\,t$. So $(0,1,0)$ is
the only point of the current region with $y_3=0$ that lies on $R'$, it is the unique
lexicographic maximizer of the stack objectives, and the method stops there after three cuts
(Figure~\ref{fig:mixedfamily}).

The other cases follow by symmetry. The maps $\sigma$ of \S\ref{sec:example} and
$\tau(y)=(y_1\,,2y_1-y_2+1,y_3)$ are affine, unimodular, and integral, and map $\D$ to
itself. The map $\tau$ fixes both apices, exchanges $(0,0,0)$ with $(0,1,0)$, and exchanges
$L'$ with $R'$ and $L''$ with $R''$. By its definition, the cut of Lemma~\ref{lem:gmi} is
unchanged if $g$ is replaced by $-g$, or if an integral combination of the columns
$A_{\beta_k}$ with $k\in K$ is added to $g$. At each basis where a vertex cut is taken, the
image of the coordinate $y_2$ under $\sigma$ or $\tau$ differs from $\pm y_2$ in this way:
$y_2-2y_1$ and $2y_1-y_2$ differ from $\pm y_2$ by multiples of $2y_1$ (the constant $1$ in
$\tau$ changes no fractional part), and $2\mathbf{e}_1$ is
$L'+R'$, or $-(L''+R'')$, at an apex, and plus or minus twice the column of $V$, or of its image, at $q$.
The coordinate $y_1$ is integral at these points, and so is its image. So $\tau$ maps the run
above to the run that pushes $L'$ first, which stops at $(0,0,0)$, and $\sigma$ maps both runs
to the corresponding runs from the left apex. The stack cut at $p$ is taken from a pushed
column, and the images of the pushed columns are again pushed columns, up to integral
constants: $\sigma(y)^{\top}L'=y^{\top}L''$, $\sigma(y)^{\top}R'=y^{\top}R''$,
$\tau(y)^{\top}L'=y^{\top}R'-2k$, and $\tau(y)^{\top}R'=y^{\top}L'+2k$. An integral constant
changes no fractional part, so these stack cuts correspond as well. Both maps are affine with
integral unimodular linear part, so they map integral columns with integral costs to
integral columns with integral costs, and smallest integral multiples to smallest integral
multiples. Every point of the run is the unique lexicographic maximizer of the stack
objectives, so the image of the run is the run, whatever the LP algorithm.

(b) No cut is added, so the run is that of Algorithm~\ref{alg:main} in the proof of
Proposition~\ref{prop:family}(c).
\end{proof}

In the second cut of (a), the coefficient of the slack of $R'$ vanishes because the
corresponding entry of $h$ is an integer. With $K=\emptyset$, that coefficient is positive,
and the argument for (a) does not apply. Part (b) uses no cut, so it does not depend on $K$.
A push that is not free moves the current point to the other end of the set of lexicographic
maximizers, here at the cost of a single dual simplex pivot (Proposition~\ref{prop:bland}(c)).

Every fixed order of the coordinates, by contrast, needs a number of cuts that grows with
$k$: linearly with GMI cuts, and at least logarithmically with
strengthened cuts.

\begin{proposition}\label{prop:mixedfixed}
Consider the example of \S\ref{sec:example}, with $k\ge2$ and $\mathcal{I}=\{1,2,3\}$. Let
$\pi$ be a permutation of $\{1,2,3\}$, and let $s_1\,,s_2\,,s_3\in\{\pm1\}$. Suppose that the method
of this section is run with the standard fixed stack $(b,s_1\mathbf{e}_{\pi(1)}\,,s_2\mathbf{e}_{\pi(2)}\,,s_3\mathbf{e}_{\pi(3)})$ and
stack cuts only, with any optimal-basis LP algorithm.
\begin{enumerate}[label=(\alph*)]
\item If it uses GMI cuts, that is, takes $K=\emptyset$ at every cut, or the rounded
  choice of $\rho$ of \cite{LeeWiegele} (Remark~\ref{rem:lw}), then it
  adds at least $k/3$ cuts.
\item If it takes $K$ to be the set of all positions allowed in Lemma~\ref{lem:gmi}, and
  stores cut columns as their smallest integral multiples, then it adds at least
  $\fl{\log_2(k+6)}-2$ cuts.
\end{enumerate}
\end{proposition}
\begin{proof}
\emph{Reduction to the plane.} The integer points of $F$ stay feasible, so $\bar y_3=0$ at
every step, the stack entry $\pm \mathbf{e}_3$ plays no role, and every cut is taken from one of the
other two entries. By induction, every column other than $\pm \mathbf{e}_3$ has third entry $0$: then
every optimal basis consists of $\mathbf{e}_3$ and two such columns (a basis that contains $-\mathbf{e}_3$ has
$\bar y_3=-1$), $h=A_\beta^{-1}g$ vanishes in the position of $\mathbf{e}_3\,$, so does $\gamma$, and
the new column $A_\beta\gamma$ has third entry $0$. So we may work in the plane $y_3=0$, with
the coordinates $u:=y_1$ and $v:=y_2-y_1\,$, in which $y_2=u+v$. Let
$P_\ell:=Y_\ell\cap\{y_3=0\}$, and let $a^0:=(0,0)$ and $a^1:=(0,1)$. Then
$a^0,a^1\in P_\ell\subseteq F$, and every other point of $F$ has $0<v<1$.

\emph{Normalization.} The reflection $(u,v)\mapsto(-u,v)$ is the map $\sigma$ of
\S\ref{sec:example}. It maps $F$ to itself, fixes $a^0$ and $a^1$, and maps the
objectives $-y_1$ and $-y_2$ to $u$ and $u-v$. Applying it when the first of the two
remaining stack objectives has a negative sign, we may assume that this objective is
$g_1=u+\kappa v$ with $\kappa\in\{0,1,-1\}$, and that the other one is $g_2=\tau(g_1+\chi v)$
with $\tau,\chi\in\{\pm1\}$. The reflection is compatible with the method: $\sigma$ is linear,
unimodular, and integral, it maps the columns of $A$ to columns of $A$ with the same costs
($L'$ to $L''$, $R'$ to $R''$, and $\pm \mathbf{e}_3$ to themselves), and it leaves $h$, $f$, and
$\gamma$ unchanged, so it maps cut columns to cut columns, smallest integral multiples to
smallest integral multiples, and $\G$-optimal bases to optimal bases for the reflected stack.
At every step, the current point $w$ maximizes $g_1$ over
$P_\ell\,$. Let $M:=u(w)$. Initially $w$ is the apex $(k,\tfrac12)$, so $M=k$, and the method
stops only at $a^0$ or $a^1$, where $M=0$.

\emph{Claim.} Let $M\ge1$. In case (a), the next region $P_{\ell+1}$ contains a point $z$
with $u(z)=M-1$. In case (b), if $M\ge2$, it contains a point $z$ with $u(z)\ge\tfrac12M-1$.

Next, we see that the claim gives the result. On $F$, we have $|g_1-u|\le1$. So the next point $w'$ has
$u(w')\ge g_1(w')-1\ge g_1(z)-1\ge u(z)-2$. Let $M_\ell$ be the value of $M$ after $\ell$
cuts. The method stops after finitely many cuts (Theorem~\ref{thm:mixed}), with $M=0$. In
case (a), $M_{\ell+1}\ge M_\ell-3$ whenever $M_\ell\ge1$. If $j$ is the first index
with $M_j<1$, then $1>M_j\ge k-3j$, so the method adds at least $j>(k-1)/3$ cuts, that is, at
least $k/3$. In case (b), $M_{\ell+1}+6\ge\tfrac12(M_\ell+6)$ whenever $M_\ell\ge2$. If $j$ is
the first index with $M_j<2$, then $8>M_j+6\ge(k+6)/2^{\,j}$, so $j>\log_2(k+6)-3$, and the
method adds at least $j\ge\fl{\log_2(k+6)}-2$ cuts.

The bound in (a) also holds with the rounded choice of \cite{LeeWiegele}
(Remark~\ref{rem:lw}). Any $\rho\ge\max\{0,-h\}$ gives the cut
$\sum_k(\rho_k+(1-f)h_k)\lambda_k\ge f(1-f)$, whose coefficients are at least the
coefficients $\gamma_k$ for $K=\emptyset$. So the point $z$ of the claim, which has
$\lambda\ge\mathbf{0}$ and satisfies the cut for $K=\emptyset$, satisfies this cut as well.

\emph{Proof of the claim.} Let $M\ge1$. Then $w$ is not integral and $0<v_w<1$, where
$v_w:=v(w)$. The triangle $T_w:=\operatorname{conv}\{a^0,a^1,w\}$ lies in $P_\ell\,$. For
$0\le t\le M$, it contains the points $z^0(t)=(t,\,tv_w/M)$ and
$z^1(t)=(t,\,1-t(1-v_w)/M)$, and the vertical segment between them, which has length $1-t/M$.

The cut is taken from $g=g_1$ if $g_1(w)\notin\Z$, and from $g=g_2$ otherwise. Let $\lambda_1\,,\lambda_2$
denote the slacks of the two basic columns other than $\mathbf{e}_3\,$. With $\mu$ as in the proof
of Lemma~\ref{lem:gmi}, consider the affine function
$N(y):=\bar y^{\top}g-\mu_1\lambda_1(y)-\mu_2\lambda_2(y)$, and let $\nu:=\fl{\bar y^{\top}g}$, so that
$N(w)\in(\nu,\nu+1)$. That proof uses the integrality of $y$ only to conclude that
$N(y)\notin(\nu,\nu+1)$. So
\begin{itemize}
\item[($*$)] the cut holds at every point $y$ of the plane with $\lambda_1(y),\lambda_2(y)\ge0$ and
  $N(y)\notin(\nu,\nu+1)$.
\end{itemize}
Moreover, $\gamma_k=(1-f)\mu_k$ if $\mu_k\ge0$, and $\gamma_k=-f\mu_k$ otherwise. So
\begin{itemize}
\item[($**$)] at a point with $\lambda_1\,,\lambda_2\ge0$, one of them $0$, with $N\in\{\nu,\nu+1\}$, the cut
  is tight.
\end{itemize}
In case (a), $\mu=h$, so $N(y)=y^{\top}g$ by \eqref{eq:ident}. Because $g$ is $g_1$ or $g_2\,$,
we then have $N=n_uu+n_vv$ with $n_u=\pm1$, and Case~1 below gives the claim.
In case (b), every column and its cost are integral, so $K$ contains every position. Hence
$N(y)-y^{\top}g$ is an integral combination of $\lambda_1$ and $\lambda_2\,$, and the basic
columns are integral. So $N=n_uu+n_vv+n_0$ with integers $n_u\,,n_v\,$, and one of
the following three cases applies (Figure~\ref{fig:mixedproof}). In Cases~2 and~3, we assume
$M\ge2$. The points
$z^0(t)$ and $z^1(t)$ have $\lambda_1\,,\lambda_2\ge0$.

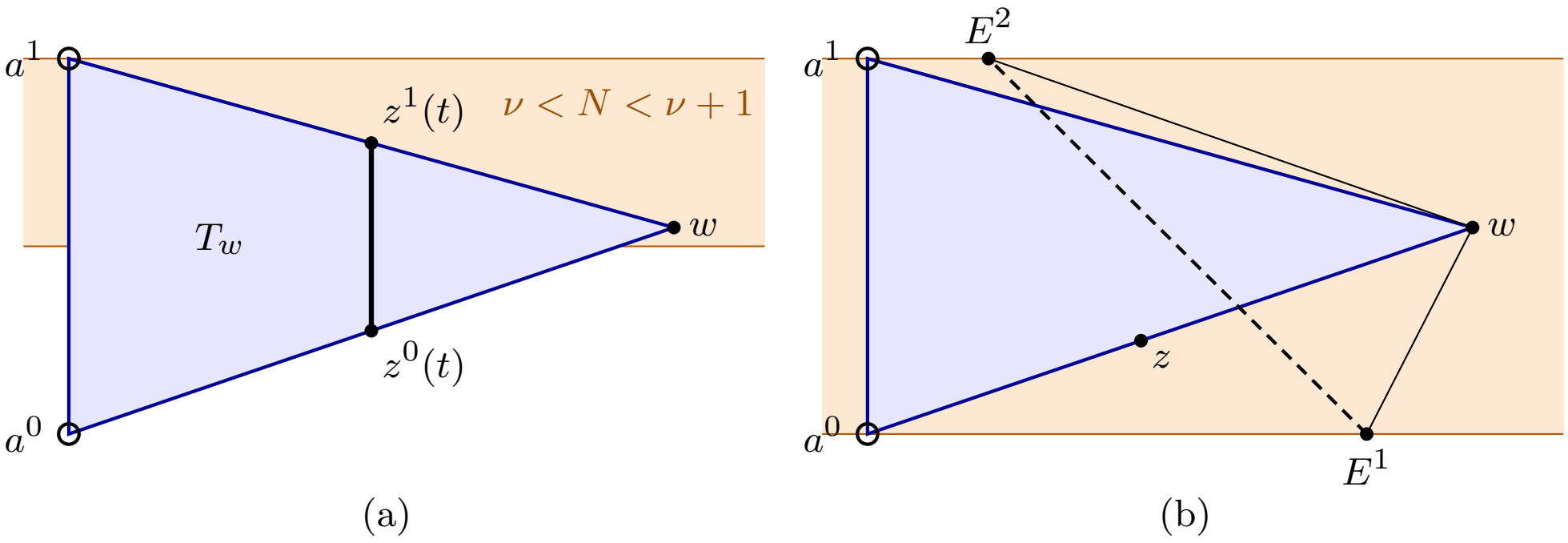
\begin{figure}[ht]
\centering
\begin{tikzpicture}[x=1.25cm,y=3.1cm,font=\small,>=stealth]
  \begin{scope}
  \fill[orange!18] (-0.3,0.5) rectangle (4.6,1);
  \draw[orange!70!black,thin] (-0.3,0.5) -- (4.6,0.5);
  \draw[orange!70!black,thin] (-0.3,1) -- (4.6,1);
  \fill[blue!10] (0,0) -- (4,0.55) -- (0,1) -- cycle;
  \draw[thick,blue!60!black] (0,0) -- (4,0.55) -- (0,1) -- cycle;
  \draw[very thick] (2,0.275) -- (2,0.775);
  \fill (2,0.275) circle (1.6pt) node[below right=-1pt] {$z^0(t)$};
  \fill (2,0.775) circle (1.6pt) node[above right=-1pt] {$z^1(t)$};
  \fill (4,0.55) circle (1.6pt) node[right] {$w$};
  \draw[thick] (0,0) circle (2.4pt) node[left=2pt] {$a^0$};
  \draw[thick] (0,1) circle (2.4pt) node[left=2pt] {$a^1$};
  \node at (1.0,0.52) {$T_w$};
  \node[orange!60!black] at (3.7,0.88) {$\nu<N<\nu+1$};
  \node at (2.1,-0.22) {(a)};
  \end{scope}
  \begin{scope}[xshift=6.6cm]
  \fill[orange!18] (-0.3,0) rectangle (4.6,1);
  \draw[orange!70!black,thin] (-0.3,0) -- (4.6,0);
  \draw[orange!70!black,thin] (-0.3,1) -- (4.6,1);
  \fill[blue!10] (0,0) -- (4,0.55) -- (0,1) -- cycle;
  \draw[thick,blue!60!black] (0,0) -- (4,0.55) -- (0,1) -- cycle;
  \draw[thin] (4,0.55) -- (3.3,0);
  \draw[thin] (4,0.55) -- (0.8,1);
  \draw[thick,densely dashed] (3.3,0) -- (0.8,1);
  \fill (3.3,0) circle (1.6pt) node[below] {$E^1$};
  \fill (0.8,1) circle (1.6pt) node[above] {$E^2$};
  \fill (4,0.55) circle (1.6pt) node[right] {$w$};
  \fill (1.808,0.2486) circle (1.6pt) node[below right=-1pt] {$z$};
  \draw[thick] (0,0) circle (2.4pt) node[left=2pt] {$a^0$};
  \draw[thick] (0,1) circle (2.4pt) node[left=2pt] {$a^1$};
  \node at (2.1,-0.22) {(b)};
  \end{scope}
\end{tikzpicture}
\caption{The proof of the claim in Proposition~\ref{prop:mixedfixed}, in the coordinates
$(u,v)$. The cut can remove only points of the shaded strip. (a) Cases~1 and~2: at a suitable
abscissa $t$, some point of the segment from $z^0(t)$ to $z^1(t)$ of the triangle $T_w$ lies
outside the strip, and it survives. (b) Case~3: the strip is $0<v<1$. The cut is the
dashed line through the points $E^1$ and $E^2$ at which the two edges of the basis cone at
$w$ leave the strip. One of them has $u\ge M-2$, and then the point $z$ of $T_w$ survives.}
\label{fig:mixedproof}
\end{figure}

\emph{Case 1: $n_u\ne0$.} The derivatives of $N(z^0(t))$ and $N(z^1(t))$ with
respect to $t$ are $n_u+n_vv_w/M$ and $n_u-n_v(1-v_w)/M$. One of them has absolute value at
least $|n_u|\ge1$, namely the first if $n_un_v\ge0$, and the second otherwise. For this $i$,
$N(z^i(M-1))$ differs from $N(z^i(M))=N(w)$ by at least $1$, so it is not in $(\nu,\nu+1)$. By
($*$), $z^i(M-1)$ lies in $P_{\ell+1}\,$, and its $u$ is $M-1$.

\emph{Case 2: $n_u=0$ and $|n_v|\ge2$.} Let $t:=M(1-1/|n_v|)$. On the segment from $z^0(t)$ to
$z^1(t)$, $N$ varies by $|n_v|(1-t/M)=1$, so $N\notin(\nu,\nu+1)$ at one of its points. By
($*$), this point lies in $P_{\ell+1}\,$, and its $u$ is $t\ge M/2$.

\emph{Case 3: $n_u=0$ and $|n_v|\le1$.} Then $n_v\ne0$, because $N(a^0)$ is an integer and
$N(w)$ is not. So $N=\delta v+n_0$ with $\delta=\pm1$. Then $n_0=N(a^0)$ is an integer, and
$f=v_w$ if $\delta=1$, while $f=1-v_w$ if $\delta=-1$. By \eqref{eq:ident}, in the plane,
\[
  g_1(y)=g_1(w)-\theta_1\lambda_1(y)-\theta_2\lambda_2(y),\qquad v(y)=v_w-\zeta_1\lambda_1(y)-\zeta_2\lambda_2(y),
\]
and $\mu=\delta\zeta$. In the two positions other than that of $\mathbf{e}_3\,$, the rows of
$A_\beta^{-1}[g_0\,,\dots,g_3]$ vanish in the columns of $b$ and $\pm \mathbf{e}_3\,$, and their entries in
the column of $g_1$ are $\theta_1\,,\theta_2\,$. So $\theta_1\,,\theta_2\ge0$. Evaluating $v$ at
$a^0$ and $a^1$ gives $\zeta^{\top}\lambda(a^0)=v_w>0$ and $\zeta^{\top}\lambda(a^1)=v_w-1<0$, so we may
number the two positions so that $\zeta_1<0<\zeta_2\,$. Let $\omega_1\,,\omega_2$ be the
coefficients of $u$ in the linear forms $y^{\top}A_{\beta_1}$ and $y^{\top}A_{\beta_2}$ of
the two basic columns, written in $(u,v)$. They are integers, being the sums of the first two
entries of these columns. The two displayed
identities give $\theta_1\omega_1+\theta_2\omega_2=1$ and $\zeta_1\omega_1+\zeta_2\omega_2=0$.
By the second, $\omega_1$ and $\omega_2$ have the same sign, and by the first, they are
positive. Hence
\begin{equation}\label{eq:etabound}
  \omega_1\,,\omega_2\ge1\qquad\text{and}\qquad\theta_1+\theta_2\le1.
\end{equation}
Let $E^1$ be the point with $\lambda_1=0$ and $\lambda_2=v_w/\zeta_2\,$, and let $E^2$ be the point with
$\lambda_2=0$ and $\lambda_1=(1-v_w)/|\zeta_1|$. Then $v(E^1)=0$ and $v(E^2)=1$, so $N$ equals $\nu$ or
$\nu+1$ at both. By ($**$), the cut holds with equality at $E^1$ and $E^2\,$. So, in the
plane, the cut is the half-plane bounded by the line through $E^1$ and $E^2$ that does not
contain $w$. Among the points with $\lambda_1\,,\lambda_2\ge0$ and $v=0$, the point $E^1$ maximizes
$g_1\,$, because $\lambda_2=(v_w+|\zeta_1|\lambda_1)/\zeta_2$ there, and $g_1$ does not increase with $\lambda_1$
and $\lambda_2\,$. On the line $v=0$, we have $g_1=u$, so $U_1=u(E^1)\ge u(a^0)=0$. Likewise, on the
line $v=1$, we have $g_1=u+\kappa$, and $U_2=u(E^2)\ge u(a^1)=0$. With $U_1$ and $U_2$ as
below, $(1-v_w)U_1+v_wU_2=M-v_w(1-v_w)(\theta_2/\zeta_2+\theta_1/|\zeta_1|)<M=u(w)$,
because $\theta\ne0$. So $w$ lies on the side of larger $u$, and the cut reads
\begin{equation}\label{eq:killercut}
  u\le U_1+(U_2-U_1)\,v,
\end{equation}
where
\[
  U_1:=M+\kappa v_w-\theta_2\,\frac{v_w}{\zeta_2}\,,\qquad
  U_2:=M-\kappa(1-v_w)-\theta_1\,\frac{1-v_w}{|\zeta_1|}\,.
\]
We show that $\theta_2v_w/\zeta_2\le1$ or $\theta_1(1-v_w)/|\zeta_1|\le1$, so that
$\max\{U_1\,,U_2\}\ge M-2$. Recall that $h_k-\mu_k$ is an integer, that $|\mu_k|<1$, and that
$\mu_k\le f$ when $\mu_k>0$, while $|\mu_k|<1-f$ when $\mu_k<0$.

If $g=g_1\,$, then $h=\theta$, so $\theta_k-\delta\zeta_k\in\Z$. For $\delta=1$, we have
$0<\zeta_2<1$ and $0\le\theta_2\le1$, so $\theta_2=\zeta_2$ and $\theta_2v_w/\zeta_2=v_w\,$.
For $\delta=-1$, we have $0<|\zeta_1|<1$ and $0\le\theta_1\le1$, so $\theta_1=|\zeta_1|$ and
$\theta_1(1-v_w)/|\zeta_1|=1-v_w\,$.

If $g=g_2\,$, then $g_1(w)\in\Z$, $h=\tau(\theta+\chi\zeta)$, and $f=\fr{\tau\chi v_w}$. So
$\tau\theta_k+(\tau\chi-\delta)\zeta_k\in\Z$. If $\tau\chi=\delta$, then $\theta$ is integral,
so $\theta=(1,0)$ or $\theta=(0,1)$ by \eqref{eq:etabound}, and one of the two quantities
is $0$. If $\tau\chi=-\delta$, then $f=\fr{-\delta v_w}$ and $f=\fr{\delta v_w}$, hence
$v_w=f=\tfrac12\,$, and so $|\zeta_k|=|\mu_k|\le\tfrac12$ for both $k$. Moreover,
$\theta_k-2\tau\delta\zeta_k\in\Z$. If $\tau\delta=1$, then $0\le\theta_2\le1$ and
$0<2\zeta_2\le1$ give $\theta_2\le2\zeta_2\,$, and $\theta_2v_w/\zeta_2\le1$. If
$\tau\delta=-1$, then $0\le\theta_1\le1$ and $0<2|\zeta_1|\le1$ give $\theta_1\le2|\zeta_1|$,
and $\theta_1(1-v_w)/|\zeta_1|\le1$.

Finally, suppose that $U_1\ge M-2$, and let $\xi:=U_1/(M+U_1)$. The point $z=\xi w$ lies
in $T_w\,$. It satisfies \eqref{eq:killercut}, because $U_2\ge0$ and
$\xi(M+U_1v_w)\le\xi(M+U_1)=U_1\,$. So $z\in P_{\ell+1}\,$, and
$u(z)=MU_1/(M+U_1)\ge M(M-2)/(2M-2)\ge\tfrac12M-1$. If instead $U_2\ge M-2$, the same
computation applies to $z=a^1+\xi(w-a^1)$ with $\xi=U_2/(M+U_2)$.
\end{proof}

The bound in (a) is exponential in the encoding length. So, on this family, GMI cuts with a standard fixed stack need exponentially many cuts, for every order of the coordinates, each
maximized or minimized, while the adaptive stack needs no cut with the pushes of
Proposition~\ref{prop:mixedfamily}(b), whatever cut it uses. With the strengthened cuts and
pushes of tight constraints, it needs at most three (Proposition~\ref{prop:mixedfamily}(a)). The
bound in (b) is only logarithmic in $k$, hence linear in the encoding length, and we do not
claim that it is tight. It shows that the number of cuts of a fixed order is unbounded even
with the strengthened cuts. The argument for (a) does not extend to (b): there, a single cut can
reduce $M$ by a constant factor. For the order $(y_1\,,y_2\,,y_3)$, the first three cuts are those
of the proof of Proposition~\ref{prop:mixedfamily}(a), and the third one reduces $M$ from $k-1$
to $2k(k-1)/(3k-1)$.

With Bland's rule, the counts of Proposition~\ref{prop:bland} become the following.

\begin{proposition}\label{prop:mixedbland}
Consider the example of \S\ref{sec:example}, with $k\ge2$ and $\mathcal{I}=\{1,2,3\}$,
under the conventions of Proposition~\ref{prop:bland}.
\begin{enumerate}[label=(\alph*)]
\item The method of this section, with $K$ and the cut columns as in
  Proposition~\ref{prop:mixedfamily}(a), and with the primal simplex algorithm and Bland's rule,
  adds exactly three cuts and makes exactly six pivots.
\item The method of this section with the standard fixed (Gomory) stack $(b,\mathbf{e}_1\,,\mathbf{e}_2\,,\mathbf{e}_3)$, stack cuts only,
  $K=\emptyset$, and the lexicographic primal simplex algorithm adds exactly $2k$ cuts and makes
  exactly $4k+1$ pivots.
\item The method of this section, with the pushes of Proposition~\ref{prop:mixedfamily}(b),
  with the primal simplex algorithm and Bland's rule for the first linear program, and with the
  dual simplex algorithm after the push that is not free, adds no cut and makes exactly four
  pivots.
\end{enumerate}
\end{proposition}
\begin{proof}
Phase one is as in the proof of Proposition~\ref{prop:bland}. It makes three pivots and ends
at the basis $\{L',R',\mathbf{e}_3\}$, whose point is the right apex.

(a) The method pushes $R'$ and then $L'$, at no cost, and the run is that of the proof of
Proposition~\ref{prop:mixedfamily}(a). After each cut, the current point satisfies all other
constraints, so the new column is the only one with negative reduced cost, and it enters. We
give the rows of $A_\beta^{-1}[b,R',L']$ in the two positions other than that of $\mathbf{e}_3\,$, and
the entries of $A_\beta^{-1}$ times the entering column there. At $\{L',R',\mathbf{e}_3\}$, the rows are
$(0,0,1)$ and $(0,1,0)$, and $V^*=\tfrac{2k-1}2(L'+R')$, so the ratio of $L'$ is
lexicographically smaller, $L'$ leaves, and one pivot reaches $p$. At $\{V^*,R',\mathbf{e}_3\}$, the
column of $V$ is $\tfrac1{2k-1}$ times that of $V^*$, so $V^*$ leaves, and one pivot reaches
$q$. At $\{V,R',\mathbf{e}_3\}$, we have $L'=2V-R'$, so the rows are $(0,0,2)$ and $(0,1,-1)$, and
$C^*=\tfrac{k+1}{2k}V+\tfrac{k-1}{2k}R'$. Both entries are positive, the ratio of $V$ is
lexicographically smaller, $V$ leaves, and one pivot reaches $\{C^*,R',\mathbf{e}_3\}$, whose point is
$(0,1,0)$. Each of these bases is optimal, because its point lies in the current region. The
run makes $3+3=6$ pivots.

(b) In the run of the proof of Proposition~\ref{prop:bland}(b), every cut is taken from a
coordinate $\mathbf{e}_j$ at a basis for which $h=A_\beta^{-1}\mathbf{e}_j$ has entries in $(0,1)$ in two
positions and $0$ in the position of $\mathbf{e}_3\,$. Suppose that the two runs have so far made the
same pivots, so that their bases differ only in that cut columns may be replaced by positive
multiples. Replacing a basic column by a positive multiple divides the corresponding entry
of $h$ by the same factor, so $h\ge\mathbf{0}$ in the run of this section as well. For $K=\emptyset$,
Lemma~\ref{lem:gmi} then gives $\gamma=(1-f)h$, and the column $(1-f)\mathbf{e}_j$ with cost
$(1-f)\fl{\bar y_j}$. This is a positive multiple of the Gomory fractional column and its cost. A positive
multiple of a column and its cost has reduced costs of the same sign and the same ratios in
the ratio test, up to a positive factor. So, by induction, the two runs make the same pivots
and reach the same points, and the counts are those of Proposition~\ref{prop:bland}(b).

(c) No cut is added, so the sets $K$ play no role, and the run is that of the proof of
Proposition~\ref{prop:bland}(c). It ends at the point $(0,1,0)$, which is
$\mathcal{I}$-integral, after $3+1=4$ pivots.
\end{proof}

\begin{remark}[The usual presentation]\label{rem:usualmixed}
As in the pure case (Remark~\ref{rem:usual}), this section can be transcribed into the usual
presentation of Gomory's mixed-integer method \cite{GomoryMixed}, for $\max\{c^{\top}x: Ax\le b,\ x\ge\mathbf{0},\
x_j\in\Z \text{ for } j\in\mathcal{J}\}$ with Gomory mixed-integer cuts added as rows. Again the objective is perturbed, by terms that, like $c$ itself, are restricted to integral
objectives supported on $\mathcal{J}$, and eligibility reads as in
Remark~\ref{rem:usual}. We omit the details.
\end{remark}

\section{Computational experiments}\label{sec:comp}

Our theory leaves the choice of the stack to the method. In this section, we compare the
cuts needed by the adaptive stack (Algorithm~\ref{alg:main}) and by the standard fixed (Gomory) stack
$(b,\mathbf{e}_1\,,\dots,\mathbf{e}_m)$, which in this section we call simply the standard fixed
stack, on $22$ pure-integer instances from MIPLIB. Both methods use the cut columns of
Lemma~\ref{lem:cut} (Gomory fractional cuts), except in \S\ref{sec:further}, the same
implementation, and the same LP rules, so that the comparison isolates the effect of the stack. The adaptive stack
chooses its pushes by the width rule of Remark~\ref{rem:width}; in
\S\ref{sec:pushchoice}, we compare it with other rules. All runs have a time limit of
two hours.

Our experiments are inspired by \cite{ZFB}, which showed that Gomory's method can work
numerically when degeneracy and the lexicographic order are handled with care, and they use
the exact LP technology of \cite{GSW,EiflerGleixner}. We do not aim to compete with
mixed-integer solvers. Our goal is to
measure how much the adaptive stack gains over the standard fixed stack, with exact arithmetic
and with provably finite pivoting rules. We emphasize that every configuration that we report as
solving an instance is provably finite. Both stacks are
run with a lexicographic ratio test, so that every combination of entering rule and
tie-breaking that we use is finite (\S\ref{sec:lp}); the dual simplex algorithm switches to Bland's rule after a bounded
number of iterations; purging is covered by Proposition~\ref{prop:variants}(b); and the early
stop below is a certificate of optimality. The only method we report that is not known to
be finite, the floating-point code of \S\ref{sec:float}, is included for contrast, and
it fails on pipex. As \cite{ZFB} observe for Gomory's method, some perturbation is
necessary: without one, the method can stall.

\subsection{Instances}
For our experiments, we used $16$ instances of MIPLIB~3.0 (see \cite{BCMS} and
\url{https://miplib2010.zib.de/miplib3/miplib.html}), and six of MIPLIB~2017 (see
\cite{MIPLIB2017} and \url{https://miplib.zib.de/index.html}). Each is a problem $\min\{c^{\top}x: Ax\ge b \text{ or }
Ax\le b,\ x\in\Z^m,\ \ell\le x\le u\}$, with some rows possibly equations. We take $y=x$ and
write it in the form \ref{eq:DI}\,, with $\mathcal{I}=\{1,\dots,m\}$: the objective vector is
$-c$, and the constraints, including the bounds, are the columns. All the instances have
integral data, except that the objective of pipex is scaled by $10^3$, and that of p0291 by
$2\cdot10^3$, to make it integral; values are given in the original units. The instances gt2,
enlight8, and enlight\_hard have general integer variables; the others are pure 0/1.
Table~\ref{tab:inst} gives the sizes, the LP values, and the optimal values, which agree with
\cite{BCMS} and \cite{MIPLIB2017}.

\begin{table}[ht]
\centering\small
\caption{The instances, from MIPLIB~3.0 or MIPLIB~2017. Here $m$ is the
number of variables and $n$ the number of columns in the form \ref{eq:DI}\,, before
cuts.}\label{tab:inst}
\begin{tabular}{lrrrrr}
\toprule
Instance & MIPLIB & $m$ & $n$ & LP value & Optimal value\\
\midrule
stein9 & 3.0 & 9 & 31 & 4.00 & 5\\
stein15 & 3.0 & 15 & 66 & 7.00 & 9\\
bm23 & 3.0 & 27 & 74 & 20.57 & 34\\
stein27 & 3.0 & 27 & 172 & 13.00 & 18\\
p0033 & 3.0 & 33 & 82 & 2520.57 & 3089\\
p0040 & 3.0 & 40 & 103 & 61796.55 & 62027\\
stein45 & 3.0 & 45 & 421 & 22.00 & 30\\
pipex & 3.0 & 48 & 137 & 773.75 & 788.263\\
sentoy & 3.0 & 60 & 150 & $-7839.28$ & $-7772$\\
lseu & 3.0 & 89 & 206 & 834.68 & 1120\\
enigma & 3.0 & 100 & 242 & 0.00 & 0\\
enlight8 & 2017 & 128 & 320 & 0.00 & 27\\
gt2 & 2017 & 188 & 405 & 13460.23 & 21166\\
enlight\_hard & 2017 & 200 & 500 & 0.00 & 37\\
p0201 & 3.0 & 201 & 535 & 6875.00 & 7615\\
p0282 & 3.0 & 282 & 805 & 176867.50 & 258411\\
p0291 & 3.0 & 291 & 834 & 1705.13 & 5223.749\\
supportcase14 & 2017 & 304 & 949 & 272.00 & 288\\
mod008 & 3.0 & 319 & 644 & 290.93 & 307\\
supportcase16 & 2017 & 319 & 879 & 272.00 & 288\\
f2gap40400 & 2017 & 400 & 840 & 20650.90 & 20772\\
p0548 & 3.0 & 548 & 1272 & 315.25 & 8691\\
\bottomrule
\end{tabular}
\end{table}

\subsection{Implementation}\label{sec:exactimpl}
In our implementation, all linear algebra is exact, but most of the work is done in machine
arithmetic. We solve the first linear program, with right-hand side $b$, by the exact
rational mode of the LP solver SoPlex, version~9.0 (\url{https://soplex.zib.de}), which computes exact solutions by
iterative refinement (see \cite{GSW}). SoPlex in this mode is also the LP solver of the
exact rational mixed-integer programming framework of Eifler and Gleixner (see
\cite{EiflerGleixner}), which solves general mixed-integer programs over the rationals by
branch-and-bound. Here, we use exact arithmetic for a pure cutting-plane method instead,
and SoPlex only for the first linear program. Each basic slack of a row, which has value~$0$ and cost~$0$, is then replaced by
the column $-\mathbf{e}_i$ of the bound $y_i\ge0$, which also has cost~$0$; this changes neither the
primal nor the dual solution. From then on, we solve every linear program from the previous
basis by an exact simplex algorithm of our own: the primal simplex algorithm after a cut, and the
dual simplex algorithm, followed by the primal simplex algorithm, after a push that is not free and
for the first linear program. The ratio test compares the rows of $A_\beta^{-1}G$
lexicographically, and ties that remain after the last entry of the stack are broken
lexicographically with respect to the starting basis of each call, as in the lexicographic
simplex algorithm. By default, the entering column is chosen by partial pricing: the most negative
reduced cost among the first $\max\{50,\lceil n'/8\rceil\}$ improving columns found, where
$n'$ is the current number of columns, scanning cyclically. Reduced costs are computed in
double precision, and each chosen column is confirmed by an exact computation of its reduced
cost; optimality is certified by exact pricing of all columns. The dual ratio test is also carried out in double precision, followed
by an exact comparison of the columns whose ratios are within a relative tolerance of
$10^{-7}$ of the smallest. A dual simplex call switches to Bland's rule after $50(m+10)$ pivots.

We eliminate the bound columns $\pm \mathbf{e}_i$ in a basis from every linear system, which leaves
a smaller ``kernel'': on lseu, for example, about $19$ of the $89$ rows. The inverse of
the kernel is kept modulo a prime $p\approx2^{61}$, updated by rank-one updates when only
kernel columns change, and recomputed when a bound column enters or leaves the basis. Each
linear system is solved exactly by $p$-adic lifting and rational reconstruction (see
\cite{Dixon82}), and every solution is checked exactly before it is used. For the modular
arithmetic and the reconstruction, we use the library FLINT, version~3.0.1 (see \cite{FLINT} and
\url{https://flintlib.org}). The standard fixed stack runs on the same code, with the stack
$(b,\mathbf{e}_1\,,\dots,\mathbf{e}_m)$. The simplex algorithm and the modular solver are written in C++, and the cutting-plane loop is
written in Python. For our runs, the C++ code was compiled with the MinGW-w64 GCC~13 compiler,
together with SoPlex~9.0, FLINT~3.0.1, GMP~6.3.0, and MPFR~4.2.1, into a single statically
linked Windows executable, and the cutting-plane loop ran under Python~3.13.17, with
NumPy~2.5.3, SciPy~1.18.1, and python-flint~0.9.0.

In Algorithm~\ref{alg:main}, a step at which all stack values are integers chooses a
coordinate $i$ with $\bar y_i\notin\Z$ by the width rule of Remark~\ref{rem:width}. We first
estimate the widths of all fractional coordinates, in floating-point arithmetic, from the
edges of $F_\G$ at the current vertex, that is, from the directions $-A_\beta^{-\top}\mathbf{e}_k$ for
$k\in Z(\beta)$, with step lengths from a ratio test that ignores blocking constraints with
zero reduced cost. If some estimate is $0$, we take that coordinate. Otherwise, for the three
coordinates with the smallest estimates, we compute the exact widths $w_\G(\mathbf{e}_i)$ by two
warm-started exact solves each, as in Remark~\ref{rem:width}, and we take the coordinate of
minimum width; a width solve that reaches $50(m+10)$ pivots, where the dual simplex algorithm
would switch to Bland's rule, is abandoned, and its candidate is skipped (see
\S\ref{sec:further}). If $i$ is eligible, the step adds the vertex cut from $\mathbf{e}_i\,$; otherwise, it
pushes $\mathbf{e}_i\,$, keeping the basis found for it. Pops are made as in
Algorithm~\ref{alg:main}. Cut columns that are nonbasic with nonzero
reduced cost at $20$ consecutive optima are deleted, as allowed by
Proposition~\ref{prop:variants}(b). Cut columns and their costs are stored as integers (GMI columns as their smallest
integral multiples), and the size of the cut coefficients is the number of decimal digits
of the largest absolute value of an entry of a cut column or its cost. A run also stops when the rounded point
$\lfloor\bar y+\tfrac12\rfloor$ is feasible and its value equals the floor of the bound, which
proves it optimal; this test is outside Algorithm~\ref{alg:main}, and it saves at most a few
percent of the cuts. We ran the experiments on ``zebratoo'', a $32$-core machine (running Windows Server 2022
Standard) with two Intel Xeon Gold 6444Y processors running at 3.60\,GHz, with $16$ cores
each, and $128$\,GB of memory. Sixteen runs were made at a time, each pinned to its own
physical core, eight on each processor, with nothing else running on the machine; the
linear-algebra libraries were restricted to a single thread. In a calibration on eight of the
instances, running sixteen at once instead of one changed the times of the runs that took a
minute or more by at most $1\%$. Every optimal value that we report is certified: the final basis is $\G$-optimal, the cuts are valid by
Lemma~\ref{lem:cut}, and a feasible integral point attains the bound.

\subsection{Choice of push}\label{sec:pushchoice}
Algorithm~\ref{alg:main} may push any integral vector that is not in the span of the stack,
so the choice of push is free as far as finiteness is concerned. We compared six rules for
choosing the fractional coordinate~$i$ from which the method cuts or pushes: (i) the first
fractional coordinate; (ii) the most fractional coordinate; (iii) the coordinate of minimum
estimated width, with the floating-point estimate described in
\S\ref{sec:exactimpl}; (iv) the coordinate of minimum width among the three best by
(iii), with the widths computed by floating-point linear programs over $F_\G\,$, the stack
values relaxed by a relative tolerance of $10^{-7}$; and (v) the same with the exact widths,
computed by warm-started exact solves, which is the width rule of \S\ref{sec:exactimpl};
and (vi) the same as (v), but with a size-reduced push vector added to each candidate.
Rules (i) and (ii) use only the current point, and rules (iii)--(vi) use the shape of the
current optimal face.

Rule (vi) is a first step toward the lattice view of Remark~\ref{rem:width}. Let $\beta$ be
the current $\G$-optimal basis, and let $h:=A_\beta^{-1}g$ for an integral $g$. By
Lemma~\ref{lem:lexmax}, $s_{\beta_k}(y)=0$ on $F_\G$ for every $k\notin Z(\beta)$, so
$y^{\top}g=\sum_k h_k\,y^{\top}A_{\beta_k}$ differs from a constant on $F_\G$ only by
$\sum_{k\in Z(\beta)}h_k\,y^{\top}A_{\beta_k}\,$, and the width of $g$ depends only on the
coordinates $h_k$ with $k\in Z(\beta)$. For a candidate coordinate $i$, we take
$\mu_k:=-\lfloor (A_\beta^{-1}\mathbf{e}_i)_k+\tfrac12\rfloor$ for $k\in Z(\beta)$, and
$g:=\mathbf{e}_i+\sum_{k\in Z(\beta)}\mu_kA_{\beta_k}\,$, which is integral, so that each of
these coordinates of $A_\beta^{-1}g$ lies in $[-\tfrac12,\tfrac12]$; this is size reduction
against the columns $A_{\beta_k}$ with $k\in Z(\beta)$. We add $g$ to the candidates when
some $\mu_k\neq0$ and $g\notin\operatorname{span}\G$, so that there are up to six candidates,
and we cut or push the candidate of minimum exact width; when $g$ is chosen and
$\mathbf{e}_i$ is not eligible, we push $g$ in place of $\mathbf{e}_i\,$. We present the results in Table~\ref{tab:push}, for the $17$
instances that at least one of the stacks solves.

\begin{table}[ht]
\centering\footnotesize
\caption{Cuts for the adaptive stack with six rules for choosing the coordinate to cut or
push: (i) first fractional; (ii) most fractional; (iii) minimum estimated width; (iv)
minimum width by floating-point linear programs among the three best by (iii); (v) the
same with exact widths, our default; (vi) the same as (v), with size-reduced candidates. For a run that did not finish in two hours, the
percentage of the gap closed is given instead.}\label{tab:push}
\begin{tabular}{l rrrrrr}
\toprule
Instance & (i) & (ii) & (iii) & (iv) & (v) & (vi)\\
\midrule
stein9 & 6 & 6 & 6 & 6 & 6 & 6\\
stein15 & 55 & 52 & 53 & 48 & 46 & 48\\
bm23 & 642 & 554 & 505 & 561 & 501 & 543\\
stein27 & 1978 & 2262 & 1858 & 1759 & 1746 & 1738\\
p0033 & 1510 & 757 & 510 & 906 & 974 & 603\\
p0040 & 278 & 385 & 164 & 209 & 188 & 161\\
stein45 & 48773 & 35543 & 27013 & 24742 & 25211 & 25447\\
pipex & 328019 & 1153809 & 563589 & (92\%) & (99\%) & (98\%)\\
sentoy & 4536 & 3146 & 1854 & 1898 & 1909 & 1835\\
lseu & 2255 & 39803 & 1879 & 1042 & 9070 & 750\\
enigma & 749 & 770 & 115 & 25 & 29 & 30\\
enlight8 & (56\%) & (67\%) & 31124 & 30804 & 15685 & 16311\\
gt2 & 21766 & (95\%) & 2179 & 2412 & 2764 & 2444\\
supportcase14 & 27 & 32 & 25 & 16 & 17 & 19\\
mod008 & 5447 & 7925 & 6078 & 5958 & 6490 & 3217\\
supportcase16 & 38 & 18 & 36 & 46 & 45 & 59\\
f2gap40400 & 3671 & 2552 & 1916 & 1167 & 819 & (43\%)\\
\bottomrule
\end{tabular}
\end{table}

The rules that use the shape of the optimal face, (iii)--(vi), needed far fewer cuts than
rule (i) on most instances. On $15$ of the $17$ instances, at least one of them needed fewer
cuts than rule (i); they tied on stein9, and rule (i) did better only on pipex. Some of the
differences are large: on stein45, between $24742$ and $27013$ cuts against $48773$; on gt2,
between $2179$ and $2764$ against $21766$; on enigma, between $25$ and $115$ against $749$; and on enlight8, which rule (i) did not solve, between $15685$ and $31124$
cuts. Rule (ii) was better than rule (i) on several instances, among them stein45, p0033, and
f2gap40400, but much worse on lseu, mod008, gt2, and pipex. Rule (iii) costs little: it was
often the fastest, for example, $537$ seconds against $859$ with rule (i) on stein45, and
$45$ against $424$ on gt2, and it was the only rule that solved all $17$ instances.

None of rules (iii)--(vi) dominates the others. Counting ties, rule (vi) gave the fewest
cuts of all six rules on six instances, rule (v) on five, rule (iv) on four, and rule (iii)
on three. Rule (vi) pushed a size-reduced vector at $4\%$ to $31\%$ of its pushes on every
instance but stein9, and its gains were on instances on which rule (v) was weak: on lseu,
$750$ cuts in $35$ seconds against $9070$ cuts in $223$ seconds; on mod008, $3217$ cuts in
$1333$ seconds against $6490$ cuts in $3165$ seconds, with cut coefficients of at most $16$
digits instead of $21$; and on p0033, $603$ against $974$. On the $15$ instances that rules
(v) and (vi) both solved, rule (vi) needed fewer cuts on seven and more on seven, and it
was slower on most of them; it computes the widths of up to six candidates instead of three.
It did not solve f2gap40400 within two hours, closing $43\%$ of the gap, while rule (v) solved
it with $819$ cuts, the fewest of all six rules; rule (v) also needed the fewest cuts on
enlight8, $15685$, about half as many as rules (iii) and (iv).

We take rule (v) as our default. Its widths are exact, so it is the width rule of
Remark~\ref{rem:width} with no tolerance, and it was the most reliable of the rules on the
hardest instances that the width rules solve, enlight8 and f2gap40400; rule (iii) is a
cheap and robust alternative. Rule (vi) shows that reducing the push vectors, even in this
simple way, can help substantially, and we expect that a more thorough use of the lattice
structure of Remark~\ref{rem:width}, by basis reduction of the projected lattice, can help
more.

\subsection{Results with the width rule}\label{sec:exactresults}
We present our results in Table~\ref{tab:big}. The adaptive stack solved $16$ of the $22$
instances within two hours, and the standard fixed stack $14$. Only the adaptive stack solved
enlight8, gt2, and f2gap40400, with $15685$, $2764$, and $819$ cuts, while the standard fixed
stack closed $56\%$, $69\%$, and $39\%$ of the gap on them; only the standard fixed stack
solved pipex, with $895937$ cuts in $3542$ seconds, while the adaptive stack closed $99\%$ of
the gap. On the $13$ instances solved by both, the adaptive stack needed fewer cuts on $10$,
the same number on stein9, and more on mod008, $6490$ against $5938$, and on supportcase16,
$45$ against $41$. Many of the
differences are large: on enigma, $29$ cuts against $1797$; on lseu, $9070$ against $91881$;
on stein45, $25211$ against $59901$; and on sentoy, $1909$ against $7102$. The adaptive stack
needed less time on four of these instances, the same on stein9, stein15, and p0040, and more
on six, among them mod008, with $3165$ seconds against $300$; each of its pushes costs a few
warm-started exact solves. On the five instances that neither stack solved, the adaptive
stack closed more of the gap on each, and much more on four, for example $93\%$ against $2\%$
on p0282, and $81\%$ against $35\%$ on enlight\_hard. We note that on enigma,
the LP value already equals the optimal value, so all the cuts serve to reach an integral
point.

\begin{table}[ht]
\centering\small
\caption{Results with the width rule. Columns A are the adaptive stack (Algorithm~\ref{alg:main}),
columns F are the standard fixed stack, each with the number of cuts and the time in seconds; for a run
that did not finish within the time limit of two hours, the time is replaced by the
percentage of the gap between the LP value and the optimal value closed at the time limit.}\label{tab:big}
\begin{tabular}{l rr rr}
\toprule
& \multicolumn{2}{c}{A} & \multicolumn{2}{c}{F}\\
\cmidrule(lr){2-3}\cmidrule(lr){4-5}
Instance & Cuts & Time & Cuts & Time\\
\midrule
stein9 & 6 & $<1$ & 6 & $<1$\\
stein15 & 46 & $<1$ & 59 & $<1$\\
bm23 & 501 & 6 & 823 & 3\\
stein27 & 1746 & 26 & 2235 & 12\\
p0033 & 974 & 9 & 3263 & 8\\
p0040 & 188 & 1 & 374 & 1\\
stein45 & 25211 & 1409 & 59901 & 1397\\
pipex & 502200 & (99\%) & 895937 & 3542\\
sentoy & 1909 & 40 & 7102 & 69\\
lseu & 9070 & 223 & 91881 & 887\\
enigma & 29 & 2 & 1797 & 33\\
enlight8 & 15685 & 2796 & 359767 & (56\%)\\
gt2 & 2764 & 105 & 347790 & (69\%)\\
enlight\_hard & 13226 & (81\%) & 151228 & (35\%)\\
p0201 & 8763 & (72\%) & 36208 & (68\%)\\
p0282 & 59099 & (93\%) & 254445 & (2\%)\\
p0291 & 278724 & (85\%) & 342392 & (3\%)\\
supportcase14 & 17 & 10 & 43 & 25\\
mod008 & 6490 & 3165 & 5938 & 300\\
supportcase16 & 45 & 51 & 41 & 30\\
f2gap40400 & 819 & 3210 & 2533 & (39\%)\\
p0548 & 3302 & (47\%) & 67347 & (0\%)\\
\bottomrule
\end{tabular}
\end{table}

Interestingly, the cut coefficients stay moderate with the adaptive stack: the largest has
$10$ digits on pipex, and $21$ on mod008. Purging keeps the linear programs small; at the end
of the run on pipex, for example, only $32$ of the $502200$ cuts added remain.

\subsection{LP rules}\label{sec:lprules}
Next, we sought to understand whether our observations depend on the LP rule. So, we
repeated the comparison with four entering rules, each with exact reduced costs: (i) least
index; (ii) most negative reduced cost; (iii) Devex pricing (see \cite{HarrisDevex}), an approximation of
steepest edge, as exact steepest-edge weights would require a linear system per column at each
pivot; and (iv) Bland's second rule, carried out as his procedure that fixes all improving columns
but one, recursively (see \cite{Bland}). For Algorithm~\ref{alg:main}, the ties that remain after
the last entry of the stack are broken either by least basic index, which with least-index
entering gives Bland's rule (Example~\ref{ex:bland}), or lexicographically with respect to the
starting basis, which gives the lexicographic simplex algorithm. With the standard fixed stack, the
ratio test never ties. The adaptive stack uses the width rule throughout.

In Table~\ref{tab:cuts}, we present the number of cuts. With the same entering rule, the adaptive stack
needed fewer cuts than the standard fixed stack in $54$ of the $62$ comparisons in which both
finished, the same number in five, all on stein9, and more in three: twice on
supportcase16 and once on supportcase14. Only the adaptive stack finished in $13$ further
comparisons, five on gt2 and four each on enlight8 and f2gap40400; only the standard fixed
stack finished in six, two on pipex, and one each on lseu, enigma, mod008, and supportcase16.
Comparing the best setting of each stack, the adaptive stack needed fewer cuts on $13$ of the
$14$ instances that both solved, and the same number on stein9. The column A~(B) with
least-index entering is Algorithm~\ref{alg:main} with Bland's rule itself, the setting that
motivated this work. With it, the adaptive stack solved all $17$ instances, while the
standard fixed stack, with least-index entering and the lexicographic rule, solved $14$; on
the $14$ instances that both solved, Bland's rule needed fewer cuts on $12$, the same number
on stein9, and more on supportcase16, $54$ against $27$. Not surprisingly, Bland's
second rule is the slowest of the four rules; with it, the standard fixed stack finished on
$12$ instances and the adaptive stack on $10$. We stop a linear program after $10^7$ steps of its pivoting rule,
counting, for Bland's second rule, the steps of his procedure at every level of its recursion.
Two runs reached this limit, both of the adaptive stack with Bland's second rule and Bland's
rule for the remaining ties: on enlight8, after $119$ cuts, and on enigma, after $35$ cuts. On
enigma, it stopped in a single linear program with $100$ rows and $264$ columns, after
$5\,448\,206$ pivots. Bland's second rule cannot cycle, but it can
stall. After the first $5441$ pivots, no pivot changed the value of the perturbed objective,
so that all the others were degenerate even with respect to the perturbation, which has only
six terms here. We ran this linear program to completion, outside the time limit: Bland's
second rule reached a $\G$-optimal basis after $24\,760\,348$ pivots, in about $2.6$ hours on
one core of our development machine, and
the perturbed objective had its optimal value throughout, from the $5441$st pivot on. So
nearly all of the pivots were needed only to find a basis that proves optimality. We make
this linear program, with its perturbation, its starting basis, and its final basis,
available with our code. Several runs of the adaptive stack on pipex finished close to the
time limit, so the entries for pipex in Table~\ref{tab:cuts} depend on it.

\begin{table}[ht]
\centering\footnotesize\setlength{\tabcolsep}{3.5pt}
\caption{Cuts with four entering rules. Columns F are the standard fixed stack; columns A are
Algorithm~\ref{alg:main}, with Bland's rule (B) or the lexicographic simplex algorithm (L) for
the remaining ties. For a run that did not finish in two hours, the percentage of the gap
closed is given instead.}\label{tab:cuts}
\begin{tabular}{l rrr rr rr rr}
\toprule
& \multicolumn{3}{c}{Least index} & \multicolumn{2}{c}{Most negative} &
\multicolumn{2}{c}{Devex} & \multicolumn{2}{c}{Second rule}\\
\cmidrule(lr){2-4}\cmidrule(lr){5-6}\cmidrule(lr){7-8}\cmidrule(lr){9-10}
Instance & F & A (B) & A (L) & F & A (L) & F & A (L) & F & A (B)\\
\midrule
stein9 & 6 & 6 & 6 & 6 & 6 & 6 & 6 & 6 & 6\\
stein15 & 59 & 51 & 46 & 59 & 46 & 59 & 47 & 59 & 47\\
bm23 & 821 & 502 & 530 & 821 & 530 & 819 & 468 & 820 & 502\\
stein27 & 1854 & 1755 & 1733 & 2175 & 1838 & 2039 & 1745 & 1923 & 1785\\
p0033 & 1795 & 492 & 389 & 2924 & 971 & 3010 & 789 & 1764 & 272\\
p0040 & 311 & 91 & 162 & 290 & 150 & 281 & 173 & 308 & 83\\
stein45 & 51575 & 25864 & 25086 & 59529 & 25993 & 62222 & 25345 & (88\%) & (13\%)\\
pipex & 633488 & 463621 & (99\%) & 900005 & 482016 & 865661 & (95\%) & (99\%) & (98\%)\\
sentoy & 7084 & 1666 & 1870 & 7084 & 1820 & 7094 & 1838 & 7084 & 1721\\
lseu & 96189 & 5898 & (92\%) & 90273 & 1791 & 74155 & 15631 & 95235 & 3172\\
enigma & 1131 & 402 & 503 & 1962 & 79 & 1188 & 241 & 1542 & (0\%)\\
enlight8 & (59\%) & 8009 & 4688 & (56\%) & 39141 & (56\%) & 16444 & (44\%) & (30\%)\\
gt2 & (62\%) & 4310 & 4187 & (69\%) & 2522 & (68\%) & 2539 & (34\%) & 2447\\
supportcase14 & 32 & 17 & 23 & 46 & 15 & 24 & 32 & 37 & 22\\
mod008 & 7665 & 3500 & 5088 & 6978 & 5486 & 5895 & 5758 & 7652 & (81\%)\\
supportcase16 & 27 & 54 & 31 & 30 & 27 & 34 & 23 & 28 & (94\%)\\
f2gap40400 & (55\%) & 804 & 1474 & (33\%) & 1087 & (44\%) & 1109 & (17\%) & (12\%)\\
\bottomrule
\end{tabular}
\end{table}

In Table~\ref{tab:pivots}, we present the pivots with least-index entering and with Devex
pricing. The adaptive stack makes dual pivots, after pushes that are not free, and the
standard fixed stack makes none. The adaptive stack makes fewer primal pivots than the
standard fixed stack in $22$ of the $25$ comparisons in which both finished; the exceptions
are stein9, where they tie, and supportcase14 and mod008, all three with Devex pricing.
Counting its dual pivots too, it makes fewer pivots in six of them, and more in $19$. The
counts for the adaptive stack include the pivots of the warm-started solves of the width
rule, which are mostly dual. Section~\ref{sec:further} shows that making every push free,
which avoids dual pivots, does not pay.

\begin{table}[ht]
\centering\footnotesize
\caption{Pivots with least-index entering and with Devex pricing: the total for the standard fixed
stack (F), and primal plus dual pivots for Algorithm~\ref{alg:main} with the lexicographic
simplex algorithm (A). A dash marks a run that did not finish in two hours.}\label{tab:pivots}
\begin{tabular}{l rr rr}
\toprule
& \multicolumn{2}{c}{Least index} & \multicolumn{2}{c}{Devex}\\
\cmidrule(lr){2-3}\cmidrule(lr){4-5}
Instance & F & A & F & A\\
\midrule
stein9 & 34 & 25 + 83 & 31 & 31 + 72\\
stein15 & 745 & 551 + 1392 & 562 & 494 + 1515\\
bm23 & 18423 & 9474 + 18766 & 8031 & 4670 + 16951\\
stein27 & 80053 & 42117 + 110213 & 36957 & 24508 + 110688\\
p0033 & 16954 & 2795 + 4140 & 27659 & 5578 + 16719\\
p0040 & 3710 & 1383 + 2196 & 1776 & 1095 + 2262\\
stein45 & 12091473 & 2251172 + 4116629 & 2491494 & 807478 + 4164069\\
pipex & 7689953 & -- & 6043052 & --\\
sentoy & 173464 & 37474 + 72280 & 74173 & 21001 + 70462\\
lseu & 1279945 & -- & 712161 & 159867 + 520671\\
enigma & 31011 & 17027 + 98404 & 20099 & 6786 + 50483\\
enlight8 & -- & 63548 + 858335 & -- & 217163 + 2517944\\
gt2 & -- & 115324 + 176399 & -- & 26176 + 100895\\
supportcase14 & 2449 & 1105 + 10629 & 540 & 866 + 5902\\
mod008 & 78936 & 64585 + 174515 & 44387 & 58546 + 196999\\
supportcase16 & 1597 & 1423 + 15513 & 1331 & 753 + 6961\\
f2gap40400 & -- & 286556 + 2347912 & -- & 93860 + 1790022\\
\bottomrule
\end{tabular}
\end{table}

We note that these runs use the same code as Table~\ref{tab:big}, but different entering
rules, so the numbers differ: for example, the adaptive stack needs $9070$ cuts on lseu with
the default partial pricing, $1791$ with full pricing by the most negative reduced cost, and
$15631$ with Devex pricing.

We also tried the $s$-monotone index selection rules of Csizmadia, Ill\'es, and Nagy
\cite{CIN}, which generalize Bland's rule by keeping a priority for each variable, updated at
every pivot, and which Ill\'es and Nagy \cite{IllesNagy} found effective in practice. We use them
to choose the entering column, among the columns with negative reduced cost, with the
lexicographic ratio test for the remaining ties, so that they are finite (\S\ref{sec:lp}):
last-in-first-out (LIFO), which prefers the variable that most recently entered or left the
basis, and most-often-selected (MOSV), which prefers the variable that has entered or left the
basis most often. Ties in priority are broken either by the most negative reduced cost, as in
the hybrid rules of \cite{IllesNagy}, or by Devex pricing (LIFO-D and MOSV-D). We present the results in Table~\ref{tab:smono}. With the same rule, the adaptive
stack needed fewer cuts than the standard fixed stack in $46$ of the $57$ comparisons in which
both finished, the same number in four, all on stein9, and more in seven: four times on
supportcase14, twice on mod008, and once on supportcase16. Only the adaptive stack finished in
ten further comparisons, on enlight8, gt2, and f2gap40400, and only the standard fixed stack
in one, on pipex. With LIFO, MOSV, and LIFO-D, the adaptive stack solved all $17$ instances,
pipex included.

\begin{table}[ht]
\centering\footnotesize\setlength{\tabcolsep}{3.5pt}
\caption{Cuts with the $s$-monotone entering rules: last-in-first-out (LIFO) and
most-often-selected (MOSV), with ties broken by the most negative reduced cost, and LIFO-D
and MOSV-D, the same with ties broken by Devex pricing. Columns F are the standard fixed stack;
columns A are Algorithm~\ref{alg:main}, with the lexicographic simplex algorithm for the
remaining ties. For a run that did not finish in two hours, the percentage of the gap closed is
given instead.}\label{tab:smono}
\begin{tabular}{l rr rr rr rr}
\toprule
& \multicolumn{2}{c}{LIFO} & \multicolumn{2}{c}{MOSV} & \multicolumn{2}{c}{LIFO-D} & \multicolumn{2}{c}{MOSV-D}\\
\cmidrule(lr){2-3}\cmidrule(lr){4-5}\cmidrule(lr){6-7}\cmidrule(lr){8-9}
Instance & F & A & F & A & F & A & F & A\\
\midrule
stein9 & 6 & 6 & 6 & 6 & 6 & 6 & 6 & 6\\
stein15 & 59 & 47 & 59 & 47 & 59 & 47 & 59 & 46\\
bm23 & 820 & 557 & 819 & 464 & 820 & 557 & 818 & 522\\
stein27 & 2125 & 1678 & 2236 & 1737 & 2028 & 1678 & 2138 & 1733\\
p0033 & 1881 & 561 & 1884 & 487 & 1881 & 501 & 2914 & 439\\
p0040 & 269 & 167 & 369 & 172 & 269 & 167 & 369 & 172\\
stein45 & 57893 & 24672 & 61769 & 25197 & 55587 & 24672 & 60299 & 25430\\
pipex & 897408 & 450821 & 641758 & 428268 & 897408 & 450821 & 641355 & (97\%)\\
sentoy & 7126 & 1836 & 7017 & 1851 & 7126 & 1836 & 7010 & 1791\\
lseu & 69124 & 3891 & 67862 & 1402 & 69606 & 3891 & 67112 & 13725\\
enigma & 1374 & 43 & 1251 & 419 & 1368 & 43 & 1191 & 62\\
enlight8 & (63\%) & 9269 & (44\%) & 16525 & (67\%) & 24277 & (48\%) & 19616\\
gt2 & (69\%) & 2459 & (70\%) & 2779 & (68\%) & 18765 & (69\%) & 2901\\
supportcase14 & 29 & 66 & 25 & 58 & 37 & 72 & 33 & 55\\
mod008 & 5846 & 6136 & 6872 & 5294 & 5846 & 6136 & 6870 & 5987\\
supportcase16 & 54 & 24 & 45 & 33 & 37 & 42 & 47 & 29\\
f2gap40400 & (56\%) & 730 & 4013 & 1311 & (56\%) & 730 & 4089 & 972\\
\bottomrule
\end{tabular}
\end{table}

\subsection{Further experiments}\label{sec:further}
\emph{Free pushes.} The pushes in Table~\ref{tab:big} are standard pushes, and we observe
that most of them are not free: on pipex, $443630$ of the $540732$ pushes needed a dual
simplex call. A push
can always be made free. One choice is a degenerate basic column $g=A_{\beta_k}$ with
$k\in Z(\beta)$ and $(A_\beta^{-1})_{k,i}\neq0$ (Lemma~\ref{lem:pushpop}(b)). Another is
$g=\mathbf{e}_i+\sum_{k\in Z(\beta)}\mu_kA_{\beta_k}$ with integers
$\mu_k\ge\max\{0,-(A_\beta^{-1})_{k,i}\}$, so that $(A_\beta^{-1}g)_k\ge0$ on $Z(\beta)$;
its value $\bar y_i+\sum_k\mu_kc_{\beta_k}$ is fractional, so the next step is a stack cut
from~$g$. With either choice, the method is purely primal after the first linear program.
For these runs, we choose the coordinate~$i$ by the estimated widths alone (push rule (iii) of
\S\ref{sec:pushchoice}), as exact widths would need dual simplex calls, which free
pushes are meant to avoid. Table~\ref{tab:var} shows that both choices are much worse than
standard pushes: the adaptive stack solved five instances with the second choice and $12$
with the first, against $16$ with standard pushes, and on every instance that it solved except
gt2, it needed more cuts than with standard pushes and push rule (v), often many times more, for
example $2178431$ cuts against $501$ on bm23; on gt2, it needed $2234$ against $2764$. A push that is not free
lets the dual simplex algorithm move to a point that maximizes the pushed coordinate on the
optimal face; a free push only records the current vertex. So, in our experiments, the dual
pivots after pushes that are not free are well spent.

\emph{GMI cuts.} We also ran both stacks with the GMI cuts of Lemma~\ref{lem:gmi}, with
$K=\emptyset$, and with the strengthened cuts, with $K$ the set of all positions allowed
there; cut columns are stored as their smallest integral multiples, so that more positions
belong to $K$. Both give finite methods by Theorem~\ref{thm:mixed}, with
$\mathcal{I}=\{1,\dots,m\}$. We present the results in Table~\ref{tab:var}. We see that GMI
cuts with $K=\emptyset$ do poorly in exact arithmetic. Their columns do not preserve
integrality, and stored as integral multiples they have more than $10^5$ digits on lseu; each
stack solved five instances. The strengthened cuts do much better: the adaptive stack solved
$14$ instances and the standard fixed stack $11$, with cut coefficients of at most a few
thousand digits on the solved instances. Interestingly, on some instances they need far
fewer cuts than Gomory fractional cuts, for example $49$ against $819$ on f2gap40400 and $2718$
against $9070$ on lseu; on others, such as p0033 and enlight8, they need more. In both cases,
the comparison between the stacks is as before. With GMI cuts, both stacks solved four
instances; the adaptive stack needed fewer cuts on three of them and the same number on
stein9; only it solved enigma, and only the standard fixed stack solved supportcase14. With
the strengthened cuts, both stacks solved $11$ instances; the adaptive stack needed fewer
cuts on nine of them, often several times fewer, as on enigma, $34$ against $851$, and on
sentoy, $1406$ against $5051$, the same number on stein9, and more on p0040, $62$ against
$16$. Only the adaptive stack solved lseu, enlight8, and f2gap40400.

With GMI cuts, the warm-started width solves of the default rule can be long: on sentoy with
the strengthened cuts, a single one ran for the rest of the two hours. So, in all our runs, a
width solve is abandoned, and its candidate is skipped, once the dual simplex algorithm would
switch to Bland's rule, that is, after $50(m+10)$ pivots. This never happens with Gomory
fractional cuts in our runs, and with the strengthened cuts at most $15$ times
per run; the choice of push is free, so finiteness is unaffected.

\begin{table}[ht]
\centering\footnotesize\setlength{\tabcolsep}{4pt}
\caption{Variants, with a time limit of two hours. Columns
1 and 2 are the adaptive stack with free pushes: (1) of a degenerate basic column, (2) of a
combination $\mathbf{e}_i+\sum_k\mu_kA_{\beta_k}\,$. The other columns are both stacks with GMI cuts
($K=\emptyset$) and with strengthened GMI cuts ($K$ maximal). For a run that did not finish,
the percentage of the gap closed is given instead; the dash marks a run that was stopped,
without a bound, half an hour after the time limit.}\label{tab:var}
\begin{tabular}{l rr rr rr}
\toprule
& \multicolumn{2}{c}{Free pushes} & \multicolumn{2}{c}{GMI} & \multicolumn{2}{c}{Strengthened}\\
\cmidrule(lr){2-3}\cmidrule(lr){4-5}\cmidrule(lr){6-7}
Instance & (1) & (2) & A & F & A & F\\
\midrule
stein9 & 17 & 26 & 6 & 6 & 6 & 6\\
stein15 & 419 & 34403 & 46 & 66 & 47 & 57\\
bm23 & 2178431 & (48\%) & 807 & 1281 & 375 & 688\\
stein27 & 30104 & (20\%) & 2374 & 4268 & 1864 & 2337\\
p0033 & 1034 & (99.6\%) & (16\%) & (3\%) & 2364 & 6376\\
p0040 & 1109 & 24463 & (10\%) & (5\%) & 62 & 16\\
stein45 & (38\%) & (0\%) & (75\%) & (50\%) & 25250 & 61950\\
pipex & (74\%) & (55\%) & (1\%) & (3\%) & (45\%) & (44\%)\\
sentoy & (24\%) & (20\%) & (21\%) & (8\%) & 1406 & 5051\\
lseu & (99\%) & (68\%) & (6\%) & (43\%) & 2718 & (86\%)\\
enigma & 1867 & (0\%) & 26 & (0\%) & 34 & 851\\
enlight8 & 57795 & (33\%) & (33\%) & (19\%) & 32613 & (48\%)\\
gt2 & 2234 & (75\%) & (65\%) & -- & (76\%) & (10\%)\\
supportcase14 & 58 & 1803 & (94\%) & 1305 & 23 & 58\\
mod008 & (38\%) & (25\%) & (0\%) & (19\%) & (69\%) & (75\%)\\
supportcase16 & 210 & 636 & (94\%) & (88\%) & 21 & 26\\
f2gap40400 & 2188 & (78\%) & (12\%) & (6\%) & 49 & (22\%)\\
\bottomrule
\end{tabular}
\end{table}

\subsection{Floating-point arithmetic}\label{sec:float}
We also implemented both methods in double precision, with iterative refinement of every
solve, tolerances, and a dual simplex algorithm with a Harris ratio test and cost perturbation. On stein15, p0033, bm23, p0040, stein27, enigma, and sentoy, this
code needs numbers of cuts close to those obtained in exact arithmetic. On pipex, however, the coefficients of the cut
columns grow beyond $10^7$, and both methods fail: either a fractional part can no longer be
resolved and a cut is invisible to the linear program, or the basis becomes numerically
singular. These failures can be avoided by bounding the coefficients and taking the cut from
another fractional row, but that departs from Algorithm~\ref{alg:main}. With strengthened
cuts, the method stalls in double precision: once cut columns that are not integral enter
the basis, later cuts cannot be strengthened, and their violations shrink below the
tolerances. We note that Gomory mixed-integer cuts computed in floating-point arithmetic can
be made numerically safe, that is, valid for every feasible point, by directed rounding (see
\cite{CDFG}); this approach is also used for cutting planes in the exact framework of
\cite{EiflerGleixner}. But a safe cut is in general weaker than the exact one, and our
finiteness argument relies on the exact cut columns of Lemmas~\ref{lem:cut}
and~\ref{lem:gmi}, not merely on valid ones. The exact implementation has none of these
difficulties; on pipex, its largest cut coefficient has $10$ digits.

\subsection{Limitations}
Some instances are out of reach of both methods. On p0201, p0282, p0291, and p0548, the
cuts close only part of the gap within the time limit. The instances gen-ip002, gen-ip016,
gen-ip021, gen-ip036, and gen-ip054 of MIPLIB~2017 have general integer variables
and data with eight to ten decimal digits, so that the objective must be scaled by $10^8$ to
$10^{10}$. The first stack entry is the objective, and a cut from it forces the scaled objective
value only down to its floor, a decrease of less than~$1$, which is less than $10^{-8}$ in
the original units. In two hours, the adaptive stack made between $3255$ and $11192$ cuts on each of them; on
four of them, the bound moved by less than $2\cdot10^{-5}$, and on gen-ip054, by $0.45$. Any method that cuts from the objective first, including the standard fixed stack, has this
difficulty. On pb-market-split8-70-4, the LP value already equals the optimal value~$0$, and
no integral point was reached in two hours, with $96831$ cuts. The instance markshare\_4\_0
of MIPLIB~2017 is pure once four continuous variables, fixed by equations, are
recognized as integer. Its LP value is~$0$ and its optimal value~$1$. With Gomory fractional
cuts, both stacks raised the bound to~$1$ within two hours, but neither reached an integral
point, the adaptive stack after $506607$ cuts and the standard fixed stack after $2380109$;
with the strengthened GMI cuts, neither stack moved the bound.

\subsection{Summary}\label{sec:summary9}
At some risk of oversimplifying, we summarize. The numbers of cuts
depend on the LP rule, on the cuts, and on the path the simplex algorithm takes, for both
methods; changing only the starting basis can change them noticeably. Within these limits,
our experiments support the main point of this paper: a stack built as needed, which
stays well below the $m$ entries of the standard fixed stack, suffices to avoid stalling, and
it needed fewer cuts than the complete stack on most instances. With exact arithmetic
throughout, the adaptive stack solved $16$ of the $22$ instances within two hours and the
standard fixed stack $14$, and on each of the five instances that neither solved, the adaptive
stack closed more of the gap, on four of them much more. The advantage does not depend on the
LP rule: with the same entering rule, the adaptive stack needed fewer cuts in $54$ of $62$
comparisons, and in $46$ of $57$ with the $s$-monotone rules. With Bland's rule itself, the adaptive stack solved all $17$ instances that either stack solves with our
default rules. With the strengthened GMI cuts, the comparison is as with Gomory fractional
cuts. The choice of push matters a great deal: pushing in a direction in which the optimal
face is thin needed far fewer cuts than pushing the first fractional coordinate, and
size-reducing the push vectors helped further on some instances. The advantage of
the adaptive stack depends on pushes that are not free: free pushes, which keep the method
purely primal, needed many more cuts.

We do not have a proof of why the adaptive stack tends to need fewer cuts, but the finiteness
argument and the family of \S\ref{sec:example} suggest three reasons. First, every cut
must decrease the vector of stack values lexicographically, and with a long fixed stack, much
of this progress can be spent on low-priority coordinates: the method counts down the first
coordinate one integer at a time and re-optimizes the later ones in between, although most
of them play no role in reaching an integral optimal point. On the family of
\S\ref{sec:example}, this is exactly what happens: the standard fixed stack alternates
cuts on $y_1$ and $y_2\,$, for $2k$ cuts in all, while the adaptive stack needs at most two.
Second, when the optimal face is large, a fixed order sends the point to an extreme vertex
of that face in a direction chosen in advance, and the method must then cut the face down in
that direction. The adaptive stack adds an objective only at a freeze, and it takes the
objective from where the run is, so it does not first move the point to a distant vertex.
With the width rule, it takes an objective in which the face is thin, so that little is
lost below it; Table~\ref{tab:push} shows how much this choice matters.
Third, pops remove the later objectives as soon as the value of an earlier one changes, that is, as
soon as the face for which they were chosen has disappeared, while a fixed stack keeps
pursuing the same order. We emphasize that this advantage is not universal: on mod008 and supportcase16, the
standard fixed stack needed fewer cuts in Table~\ref{tab:big}, and only it solved
pipex within two hours.
Also, the saving is in cuts and in primal pivots, and not in total pivots or always in time:
the adaptive stack pays with dual pivots, after pushes that are not free and in the
width computations.

\section{Conclusions}\label{sec:conclusions}
We set out to find a finite Gomory cutting-plane method whose linear programs may be solved
with Bland's rule rather than with the lexicographic rule. We have given finite column-wise
Gomory cutting-plane methods for pure- and mixed-integer programming in which the
linear-programming layer is a black box. Any LP algorithm that finds an optimal
basis of each perturbed program will do, including the primal simplex algorithm with Bland's
rule. Our construction rests on three ingredients.
\begin{enumerate}[label=(\alph*)]
\item \emph{Selection and anti-cycling are separated.} A lexicographically optimal point is
  selected by a perturbation of the right-hand side. Finding an optimal basis of each
  perturbed program, despite degeneracy, is left to the LP algorithm.
  Section~\ref{sec:example} shows that the separation matters: there, every fixed order of
  the coordinates selects a fractional vertex of the optimal face, from which the standard fixed stack
  needs at least $k$ cuts.
\item \emph{The perturbation is adaptive.} A term is added only when the current objectives
  freeze, and removed when the face it was chosen for disappears. The terms may be taken
  from the tight constraints of the current vertex, and then a push never costs a pivot.
  The resulting order is local to that vertex. In \S\ref{sec:example}, it lets the
  adaptive stack finish with at most two cuts from that same fractional vertex, and with
  none with a standard push after the first tight constraint. With Bland's rule,
  these runs make five and four pivots, against $2k$ cuts and $4k+1$ pivots for the
  standard fixed stack with the order $(y_1\,,y_2\,,y_3)$ (Proposition~\ref{prop:bland}).
\item \emph{The perturbation is small.} It has only as many terms as the run needs, and
  never more than $m+1$, or $|\mathcal{I}|+1$ in the mixed-integer case. In the
  experiments of \S\ref{sec:comp}, its largest size was at most $85\%$ of the $m$
  entries of the standard fixed stack, and at most a quarter of them on $11$ of the $22$
  instances. With the same entering rule, the adaptive stack needed fewer cuts than the
  standard fixed stack in $54$ of the $62$ comparisons in which both finished. The adaptive
  stack solved $16$ of the $22$ instances within two hours, against $14$ for the standard
  fixed stack; with Bland's rule, it solved all $17$ instances that either stack
  solves with our default rules, against $14$ for the standard fixed stack with least-index
  entering and the lexicographic rule; and on enigma, lseu, and stein45, it needed from less than half to less than
  a fiftieth as many cuts. 
\end{enumerate}

In the mixed-integer case, we restrict the stack to integral objectives supported on the
integer variables, and cuts are GMI columns. Only
these objectives enter the lexicographic order, which is the adaptive form of Gomory's
requirement that the integer variables come first. Pushes may then cost pivots, but the
finiteness proof is otherwise unchanged, and $A$ and $c$ need not be integral, or even rational. On the family of
\S\ref{sec:example}, the method needs no cut when its second push is a standard one, and
at most three cuts when it pushes tight constraints and the cuts use the integrality of the
slacks, while every fixed order of the
coordinates needs at least $k/3$ GMI cuts, and at least
$\fl{\log_2(k+6)}-2$ with the strengthened cuts (Propositions~\ref{prop:mixedfamily}
and~\ref{prop:mixedfixed}). The counts with Bland's rule are as in the pure case, with three
cuts and six pivots in place of two cuts and five pivots (Proposition~\ref{prop:mixedbland}).

Our method does not dispense with lexicographic optimization. Selecting a lexicographically optimal point seems unavoidable for this style of proof, and perturbation is a natural way to obtain it. What changes is that the lexicographic order is
no longer fixed in advance or tied to the pivoting rule. On the family of
\S\ref{sec:example}, in the pure case and the mixed case with GMI cuts, the contrast is exponential in the encoding length.

The freedom in choosing what to push is worth exploiting. In our experiments, pushing a
coordinate in which the current optimal face is thinnest reduced the number of cuts
substantially on most instances (see Table~\ref{tab:push}), and size-reducing the push
vectors against the degenerate basic columns, a first use of the lattice structure of
Remark~\ref{rem:width}, helped further on some of them, for example halving the cuts on
mod008. Basis reduction of the projected lattice is a natural next step. Exact widths are not
cheap, however: on pipex, the warm-started width solves took about two thirds of the time,
and a faster way of estimating widths reliably remains to be developed. Bland-type rules
can also be slow on their own: on enigma, Bland's second rule needed about $25$ million
pivots to prove optimal a linear program with $100$ rows whose optimal value it had
reached after $5441$. A natural further setting is
branch-and-bound. A branching disjunction $y^{\top}g\le\fl{v}\ \vee\ y^{\top}g\ge\fl{v}+1$
uses an integral vector~$g$, the same kind of object that we push, so the stack can follow
the branching: each child pushes the branching direction, with the appropriate sign, and
starts from the basis of its parent, while backtracking pops. Inside branch-and-bound,
finiteness is already guaranteed by the enumeration, so the choice of pushes can be guided
entirely by their effect on the cuts.

Our experiments stay within the guard rails of exact arithmetic and of provably finite pivoting
rules, and they compare the adaptive stack only with the standard fixed one. We leave it for
future work to see whether any of our ideas can help state-of-the-art mixed-integer solvers, in
floating-point or in exact arithmetic.

\section{Postscript: network-design instances}\label{sec:dnndp}
This article is in tribute to Pietro Belotti, who
worked for a long time on mixed-integer nonlinear and global optimization. I first had the pleasure of working with Pietro, from 2006, in the context of the development of the global-optimization software Couenne (see
\cite{Couenne}). Like many of us in
this area, he started in mixed-integer linear optimization. Reaching back to some of Pietro's
early work, we find a nice model on which to test our ideas: a mixed-integer linear model that captures nonlinearity in costs and capacities, an indication that Pietro's interest in mixed-integer nonlinear optimization dates back to his earliest work. Belotti, Brunetta, and
Malucelli \cite{BBM} (see also \cite{Belotti4OR}) studied the design of multicommodity
networks in which the cost of a vertex is a step function of the capacity installed at it,
chosen from a discrete set of facilities. We use the following version of their model, and we report the results in
Table~\ref{tab:dnndp}.

\begin{table}[b]
\centering\small
\caption{Network-design instances, named by graph, number of commodities, convex (cvx) or
concave (ccv) vertex costs, and unsplit (u) or split (s) routing; $m$ is the number of
variables. Columns A and F are as in Table~\ref{tab:big}.}\label{tab:dnndp}
\begin{tabular}{l r rr rr}
\toprule
& & \multicolumn{2}{c}{A} & \multicolumn{2}{c}{F}\\
\cmidrule(lr){3-4}\cmidrule(lr){5-6}
Instance & $m$ & Cuts & Time & Cuts & Time\\
\midrule
polska-3-ccv-u & 162 & 379 & 94 & 85568 & (49\%)\\
polska-4-cvx-u & 198 & 325 & 125 & 61459 & (54\%)\\
polska-5-ccv-u & 234 & 1116 & 902 & 82421 & (27\%)\\
nobel-us-3-cvx-u & 189 & 265 & 18 & 183732 & (94\%)\\
nobel-us-4-ccv-u & 231 & 586 & 252 & 157429 & (83\%)\\
nobel-us-5-cvx-u & 273 & 385 & 171 & 3674 & 593\\
polska-3-ccv-s & 162 & 52 & (52\%) & 10024 & (27\%)\\
nobel-us-3-ccv-s & 189 & 49 & (55\%) & 6550 & (20\%)\\
\bottomrule
\end{tabular}
\end{table}

Let $(V,E)$ be an undirected graph, and let
$\mathcal{A}:=\{(i,j),(j,i):\{i,j\}\in E\}$ be its set of directed arcs, two for each edge. Each commodity $q\in Q$ has an origin
$s_q\,$, a destination $t_q\,$, and a demand $d_q\,$. Installing capacity on edge $e$ costs
$f_e$ per unit, and at most $U_H$ units can be installed. The facilities $h=1,\dots,H$ have
capacities $0=U_0<U_1<\dots<U_H$ and costs $0=\kappa_0<\kappa_1<\dots<\kappa_H\,$, and a vertex may have
one facility, whose capacity bounds the total capacity of the edges at that vertex. The
variable $\xi^q_{ij}$ indicates that commodity $q$ is routed on arc $(i,j)$, the
variable $x_e$ is the capacity installed on edge $e$, and $\omega_{vh}=1$ indicates that the
facility at vertex $v$ is $h$ or larger. The model is
\[\begin{aligned}
\min\ & \sum_{e\in E}f_e\,x_e+\sum_{v\in V}\sum_{h=1}^{H}(\kappa_h-\kappa_{h-1})\,\omega_{vh}\\
\text{s.t.}\ & \sum_{j:(v,j)\in\mathcal{A}}\xi^q_{vj}-\sum_{j:(j,v)\in\mathcal{A}}\xi^q_{jv}
  =\begin{cases}1,&v=s_q\,,\\-1,&v=t_q\,,\\0,&\text{otherwise},\end{cases}
  && \forall\, q\in Q,\ v\in V;\\
& \sum_{q\in Q}d_q\,(\xi^q_{ij}+\xi^q_{ji})\le x_e\,, && \forall\, e=\{i,j\}\in E;\\
& \sum_{e\in E:\,v\in e}x_e\le\sum_{h=1}^{H}(U_h-U_{h-1})\,\omega_{vh}\,, && \forall\, v\in V;\\
& \omega_{v,h+1}\le\omega_{vh}\,, && \forall\, v\in V,\ h=1,\dots,H-1;\\
& \xi^q_{ij}\in\{0,1\},\ x_e\in\{0,1,\dots,U_H\},\ \omega_{vh}\in\{0,1\}.
\end{aligned}\]
The routing is \emph{unsplit}, as written, or \emph{split}, with
$\xi^q_{ij}\in[0,1]$, so that each commodity may follow several paths. The instances are
pure-integer with unsplit routing and mixed-integer with split routing. As in the example of \cite[\S6]{BBM}, we take $H=3$
facilities, with capacities $16$, $20$, and $40$, and with convex costs $40$, $80$, and
$320$, or concave costs $40$, $60$, and $80$. The graphs are those of the SNDlib networks polska,
with $12$ vertices and $18$ edges, and nobel-us, with $14$ vertices and $21$ edges (see
\cite{SNDlib}). There are three to five commodities, between distinct random pairs of vertices, with
integer demands drawn uniformly from $1$ to $12$, and $f_e$ is the length of edge $e$ in units of $100$ km, rounded
up. With split routing, we use the strengthened GMI cuts of \S\ref{sec:further}. We
computed the optimal values with HiGHS (see \cite{HiGHS} and \url{https://highs.dev}). Our goal here is not to solve these problems efficiently,
which the branch-and-cut algorithm of \cite{BBM} does, but to compare the two stacks on a
family of instances of one model, in which the graph, the number of commodities, the vertex
costs, and the routing vary in a controlled way.

In Table~\ref{tab:dnndp}, with unsplit routing, the adaptive stack solved
all six instances, with at most $1116$ cuts and in at most $902$ seconds, and with cut
coefficients of at most six digits. The standard fixed stack solved one of them, with $3674$
cuts, and on the other five, it closed between $27\%$ and $94\%$ of the gap with between
$61459$ and $183732$ cuts, with coefficients of up to $18$ digits. With split routing, neither
stack solved an instance. The adaptive stack closed more than half of the gap on both, with
about $50$ cuts, and the standard fixed stack closed $27\%$ and $20\%$, with several thousand
cuts. Here, the largest GMI cut coefficients have $812$ and $1331$ digits with the adaptive stack,
and $12237$ and $3237$ with the standard fixed stack, so that each exact solve is slow. We can see that our adaptive method is a clear winner on these instances. Thanks, Pietro.

\FloatBarrier
\backmatter

\section*{Declarations}

\begin{itemize}
\item \textbf{Funding.} This work was supported in part by the U.S.\ Office of Naval Research under
grant N00014-24-1-2694.
\item \textbf{Competing interests.} The author has no competing interests to declare.
\item \textbf{Data availability.} The MIPLIB instances are available from the MIPLIB web
sites cited in \S\ref{sec:comp}; the network topologies are from SNDlib, and the network-design instances, with the program that generates them, will be released with the code.
\item \textbf{Code availability.} To be released on GitHub.
\item \textbf{Use of generative AI.} The author used Claude to assist in
developing and checking the work. The author takes full responsibility for all of the
content.
\end{itemize}

\bibliography{primal_gomory}

@article{BFZ,
  author  = {Balas, Egon and Fischetti, Matteo and Zanette, Arrigo},
  title   = {On the enumerative nature of {G}omory's dual cutting plane method},
  journal = {Mathematical Programming},
  volume  = {125},
  number  = {2},
  pages   = {325--351},
  year    = {2010},
  doi     = {10.1007/s10107-010-0392-4}
}

@article{BFZ12,
  author  = {Balas, Egon and Fischetti, Matteo and Zanette, Arrigo},
  title   = {A hard integer program made easy by lexicography},
  journal = {Mathematical Programming},
  volume  = {135},
  number  = {1--2},
  pages   = {509--514},
  year    = {2012},
  doi     = {10.1007/s10107-011-0450-6}
}

@article{Belotti4OR,
  author  = {Belotti, Pietro},
  title   = {Multicommodity network design with survivability constraints: some models and algorithms},
  journal = {4OR},
  volume  = {3},
  number  = {1},
  pages   = {79--81},
  year    = {2005},
  doi     = {10.1007/s10288-004-0047-5}
}

@article{BBM,
  author  = {Belotti, Pietro and Brunetta, Lorenzo and Malucelli, Federico},
  title   = {Multicommodity network design with discrete node costs},
  journal = {Networks},
  volume  = {49},
  number  = {1},
  pages   = {90--99},
  year    = {2007},
  doi     = {10.1002/net.20144}
}

@article{Couenne,
  author  = {Belotti, Pietro and Lee, Jon and Liberti, Leo and Margot, Fran{\c{c}}ois and W{\"a}chter, Andreas},
  title   = {Branching and bounds tightening techniques for non-convex {MINLP}},
  journal = {Optimization Methods \& Software},
  volume  = {24},
  number  = {4--5},
  pages   = {597--634},
  year    = {2009},
  doi     = {10.1080/10556780903087124}
}

@article{BCMS,
  author  = {Bixby, Robert E. and Ceria, Sebasti{\'a}n and McZeal, Cassandra M. and Savelsbergh, Martin W. P.},
  title   = {An updated mixed integer programming library: {MIPLIB} 3.0},
  journal = {Optima},
  volume  = {58},
  pages   = {12--15},
  year    = {1998},
  note    = {\url{https://mathopt.zib.de/Optima-Issues/optima58.pdf}}
}

@book{BLSWZ,
  author    = {Bj{\"o}rner, Anders and Las Vergnas, Michel and Sturmfels, Bernd and White, Neil and Ziegler, G{\"u}nter M.},
  title     = {Oriented Matroids},
  edition   = {Second},
  series    = {Encyclopedia of Mathematics and its Applications},
  volume    = {46},
  publisher = {Cambridge University Press},
  address   = {Cambridge},
  year      = {1999},
  doi       = {10.1017/CBO9780511586507}
}

@article{BlandOM,
  author  = {Bland, Robert G.},
  title   = {A combinatorial abstraction of linear programming},
  journal = {Journal of Combinatorial Theory, Series B},
  volume  = {23},
  number  = {1},
  pages   = {33--57},
  year    = {1977},
  doi     = {10.1016/0095-8956(77)90055-7}
}

@article{Bland,
  author  = {Bland, Robert G.},
  title   = {New finite pivoting rules for the simplex method},
  journal = {Mathematics of Operations Research},
  volume  = {2},
  pages   = {103--107},
  year    = {1977},
  doi     = {10.1287/moor.2.2.103}
}

@article{Charnes,
  author  = {Charnes, Abraham},
  title   = {Optimality and degeneracy in linear programming},
  journal = {Econometrica},
  volume  = {20},
  number  = {2},
  pages   = {160--170},
  year    = {1952},
  doi     = {10.2307/1907845}
}

@book{CCZ,
  author    = {Conforti, Michele and Cornu{\'e}jols, G{\'e}rard and Zambelli, Giacomo},
  title     = {Integer Programming},
  series    = {Graduate Texts in Mathematics},
  volume    = {271},
  publisher = {Springer},
  address   = {Cham},
  year      = {2014},
  doi       = {10.1007/978-3-319-11008-0}
}

@article{CDFG,
  author  = {Cook, William and Dash, Sanjeeb and Fukasawa, Ricardo and Goycoolea, Marcos},
  title   = {Numerically safe {G}omory mixed-integer cuts},
  journal = {INFORMS Journal on Computing},
  volume  = {21},
  number  = {4},
  pages   = {641--649},
  year    = {2009},
  doi     = {10.1287/ijoc.1090.0324}
}

@article{CIN,
  author  = {Csizmadia, Zsolt and Ill{\'e}s, Tibor and Nagy, Adrienn},
  title   = {The $s$-monotone index selection rules for pivot algorithms of linear programming},
  journal = {European Journal of Operational Research},
  volume  = {221},
  number  = {3},
  pages   = {491--500},
  year    = {2012},
  doi     = {10.1016/j.ejor.2012.02.008}
}

@book{Dantzig,
  author    = {Dantzig, George B.},
  title     = {Linear Programming and Extensions},
  publisher = {Princeton University Press},
  address   = {Princeton, NJ},
  year      = {1963},
  doi       = {10.1515/9781400884179}
}

@article{DOW,
  author  = {Dantzig, George B. and Orden, Alex and Wolfe, Philip},
  title   = {The generalized simplex method for minimizing a linear form under linear inequality restraints},
  journal = {Pacific Journal of Mathematics},
  volume  = {5},
  number  = {2},
  pages   = {183--195},
  year    = {1955},
  doi     = {10.2140/pjm.1955.5.183}
}

@article{Dixon82,
  author  = {Dixon, John D.},
  title   = {Exact solution of linear equations using $p$-adic expansions},
  journal = {Numerische Mathematik},
  volume  = {40},
  pages   = {137--141},
  year    = {1982},
  doi     = {10.1007/BF01459082}
}

@article{EiflerGleixner,
  author  = {Eifler, Leon and Gleixner, Ambros},
  title   = {A computational status update for exact rational mixed integer programming},
  journal = {Mathematical Programming},
  volume  = {197},
  pages   = {793--812},
  year    = {2023},
  doi     = {10.1007/s10107-021-01749-5}
}

@phdthesis{Fukuda,
  author  = {Fukuda, Komei},
  title   = {Oriented Matroid Programming},
  school  = {University of Waterloo},
  address = {Waterloo, ON},
  year    = {1982},
  url     = {https://www.proquest.com/dissertations-theses/oriented-matroid-programming/docview/303103720/se-2}
}

@article{FukudaTerlaky,
  author  = {Fukuda, Komei and Terlaky, Tam{\'a}s},
  title   = {Criss-cross methods: a fresh view on pivot algorithms},
  journal = {Mathematical Programming},
  volume  = {79},
  pages   = {369--395},
  year    = {1997},
  doi     = {10.1007/BF02614325}
}

@article{MIPLIB2017,
  author  = {Gleixner, Ambros and Hendel, Gregor and Gamrath, Gerald and Achterberg, Tobias and Bastubbe, Michael and Berthold, Timo and Christophel, Philipp and Jarck, Kati and Koch, Thorsten and Linderoth, Jeff and L{\"u}bbecke, Marco and Mittelmann, Hans D. and Ozyurt, Derya and Ralphs, Ted K. and Salvagnin, Domenico and Shinano, Yuji},
  title   = {{MIPLIB} 2017: data-driven compilation of the 6th mixed-integer programming library},
  journal = {Mathematical Programming Computation},
  volume  = {13},
  number  = {3},
  pages   = {443--490},
  year    = {2021},
  doi     = {10.1007/s12532-020-00194-3}
}

@article{GSW,
  author  = {Gleixner, Ambros M. and Steffy, Daniel E. and Wolter, Kati},
  title   = {Iterative refinement for linear programming},
  journal = {INFORMS Journal on Computing},
  volume  = {28},
  number  = {3},
  pages   = {449--464},
  year    = {2016},
  doi     = {10.1287/ijoc.2016.0692}
}

@techreport{GomoryMixed,
  author      = {Gomory, Ralph E.},
  title       = {An algorithm for the mixed integer problem},
  institution = {The RAND Corporation},
  type        = {RAND Research Memorandum},
  number      = {RM-2597},
  year        = {1960},
  note        = {Reprinted in: J{\"u}nger, M., et al.\ (eds.) 50 Years of Integer Programming 1958--2008, pp.~77--103, Springer (2010), \url{https://doi.org/10.1007/978-3-540-68279-0_4}}
}

@incollection{Gomory63,
  author    = {Gomory, Ralph E.},
  title     = {An algorithm for integer solutions to linear programs},
  booktitle = {Recent Advances in Mathematical Programming},
  editor    = {Graves, Robert L. and Wolfe, Philip},
  publisher = {McGraw-Hill},
  address   = {New York},
  pages     = {269--302},
  year      = {1963},
  note      = {Originally Princeton-IBM Mathematics Research Project Technical Report No.~1, November 17, 1958},
  url       = {https://ralphgomory.org/wp-content/uploads/2023/02/Algorithm_for_integer-1.pdf}
}

@article{HarrisDevex,
  author  = {Harris, Paula M. J.},
  title   = {Pivot selection methods of the {D}evex {LP} code},
  journal = {Mathematical Programming},
  volume  = {5},
  pages   = {1--28},
  year    = {1973},
  doi     = {10.1007/BF01580108}
}

@article{HeLee,
  author  = {He, Qi and Lee, Jon},
  title   = {Another pedagogy for pure-integer {G}omory},
  journal = {RAIRO -- Operations Research},
  volume  = {51},
  pages   = {189--197},
  year    = {2017},
  doi     = {10.1051/ro/2016013}
}

@article{HiGHS,
  author  = {Huangfu, Qi and Hall, J. A. Julian},
  title   = {Parallelizing the dual revised simplex method},
  journal = {Mathematical Programming Computation},
  volume  = {10},
  number  = {1},
  pages   = {119--142},
  year    = {2018},
  doi     = {10.1007/s12532-017-0130-5}
}

@article{IllesNagy,
  author  = {Ill{\'e}s, Tibor and Nagy, Adrienn},
  title   = {Computational aspects of simplex and {MBU}-simplex algorithms using different anti-cycling pivot rules},
  journal = {Optimization},
  volume  = {63},
  number  = {1},
  pages   = {49--66},
  year    = {2014},
  doi     = {10.1080/02331934.2013.811666}
}

@phdthesis{Jensen,
  author  = {Jensen, David L.},
  title   = {Coloring and Duality: Combinatorial Augmentation Methods},
  school  = {Cornell University},
  address = {Ithaca, NY},
  year    = {1985},
  url     = {https://www.proquest.com/dissertations-theses/coloring-duality-combinatorial-augmentation/docview/303358435/se-2}
}

@incollection{LasVergnas,
  author    = {Las Vergnas, Michel},
  title     = {Extensions ponctuelles d'une g{\'e}om{\'e}trie combinatoire orient{\'e}e},
  booktitle = {Probl{\`e}mes Combinatoires et Th{\'e}orie des Graphes (Orsay, 1976)},
  series    = {Colloques Internationaux du CNRS},
  volume    = {260},
  publisher = {CNRS},
  address   = {Paris},
  pages     = {265--270},
  year      = {1978},
  url       = {https://jon77lee.github.io/stuff/MLV.pdf}
}

@misc{LeeBook,
  author       = {Lee, Jon},
  title        = {A First Course in Linear Optimization},
  howpublished = {Fourth edition (v. 4.50), Reex Press},
  year         = {2013--2026},
  url          = {https://github.com/jon77lee/JLee_LinearOptimizationBook}
}

@article{LeeWiegele,
  author  = {Lee, Jon and Wiegele, Angelika},
  title   = {Another pedagogy for mixed-integer {G}omory},
  journal = {EURO Journal on Computational Optimization},
  volume  = {5},
  number  = {4},
  pages   = {455--466},
  year    = {2017},
  doi     = {10.1007/s13675-017-0085-3}
}

@article{Lemke,
  author  = {Lemke, Carlton E.},
  title   = {The dual method of solving the linear programming problem},
  journal = {Naval Research Logistics Quarterly},
  volume  = {1},
  number  = {1},
  pages   = {36--47},
  year    = {1954},
  doi     = {10.1002/nav.3800010107}
}

@article{Lenstra,
  author  = {Lenstra, Jr., Hendrik W.},
  title   = {Integer programming with a fixed number of variables},
  journal = {Mathematics of Operations Research},
  volume  = {8},
  number  = {4},
  pages   = {538--548},
  year    = {1983},
  doi     = {10.1287/moor.8.4.538}
}

@article{LovaszScarf,
  author  = {Lov{\'a}sz, L{\'a}szl{\'o} and Scarf, Herbert E.},
  title   = {The generalized basis reduction algorithm},
  journal = {Mathematics of Operations Research},
  volume  = {17},
  number  = {3},
  pages   = {751--764},
  year    = {1992},
  doi     = {10.1287/moor.17.3.751}
}

@phdthesis{Mandel,
  author  = {Mandel, Arnaldo},
  title   = {Topology of Oriented Matroids},
  school  = {University of Waterloo},
  address = {Waterloo, ON},
  year    = {1982},
  url     = {https://www.proquest.com/dissertations-theses/topology-oriented-matroids/docview/303277038/se-2}
}

@article{MarkowitzManne,
  author  = {Markowitz, Harry M. and Manne, Alan S.},
  title   = {On the solution of discrete programming problems},
  journal = {Econometrica},
  volume  = {25},
  number  = {1},
  pages   = {84--110},
  year    = {1957},
  doi     = {10.2307/1907744}
}

@article{Meyer,
  author  = {Meyer, Robert R.},
  title   = {On the existence of optimal solutions to integer and mixed-integer programming problems},
  journal = {Mathematical Programming},
  volume  = {7},
  pages   = {223--235},
  year    = {1974},
  doi     = {10.1007/BF01585518}
}

@article{SNDlib,
  author  = {Orlowski, Sebastian and Pi{\'o}ro, Micha{\l} and Tomaszewski, Artur and Wess{\"a}ly, Roland},
  title   = {{SNDlib} 1.0 --- {S}urvivable network design library},
  journal = {Networks},
  volume  = {55},
  number  = {3},
  pages   = {276--286},
  year    = {2010},
  doi     = {10.1002/net.20371}
}

@book{Schrijver,
  author    = {Schrijver, Alexander},
  title     = {Theory of Linear and Integer Programming},
  publisher = {John Wiley \& Sons},
  address   = {Chichester},
  year      = {1986},
  note      = {ISBN: 978-0-471-90854-8}
}

@article{Terlaky,
  author  = {Terlaky, Tam{\'a}s},
  title   = {A finite crisscross method for oriented matroids},
  journal = {Journal of Combinatorial Theory, Series B},
  volume  = {42},
  number  = {3},
  pages   = {319--327},
  year    = {1987},
  doi     = {10.1016/0095-8956(87)90049-9}
}

@misc{FLINT,
  author       = {{The FLINT team}},
  title        = {{FLINT}: {F}ast {L}ibrary for {N}umber {T}heory},
  note         = {Version 3.0.1},
  year         = {2023},
  url          = {https://flintlib.org}
}

@article{Todd84,
  author  = {Todd, Michael J.},
  title   = {Complementarity in oriented matroids},
  journal = {SIAM Journal on Algebraic and Discrete Methods},
  volume  = {5},
  number  = {4},
  pages   = {467--485},
  year    = {1984},
  doi     = {10.1137/0605046}
}

@article{Todd,
  author  = {Todd, Michael J.},
  title   = {Linear and quadratic programming in oriented matroids},
  journal = {Journal of Combinatorial Theory, Series B},
  volume  = {39},
  number  = {2},
  pages   = {105--133},
  year    = {1985},
  doi     = {10.1016/0095-8956(85)90042-5}
}

@article{Wolfe,
  author  = {Wolfe, Philip},
  title   = {A technique for resolving degeneracy in linear programming},
  journal = {Journal of the Society for Industrial and Applied Mathematics},
  volume  = {11},
  number  = {2},
  pages   = {205--211},
  year    = {1963},
  doi     = {10.1137/0111016}
}

@article{ZFB,
  author  = {Zanette, Arrigo and Fischetti, Matteo and Balas, Egon},
  title   = {Lexicography and degeneracy: can a pure cutting plane algorithm work?},
  journal = {Mathematical Programming},
  volume  = {130},
  number  = {1},
  pages   = {153--176},
  year    = {2011},
  doi     = {10.1007/s10107-009-0335-0}
}

\end{document}